\documentclass[11pt,a4paper]{amsart}
\usepackage{amsmath,amssymb,mathtools,booktabs,array,longtable,microtype,needspace,enumitem}
\usepackage[a4paper,margin=27mm]{geometry}
\usepackage[hidelinks]{hyperref}
\hypersetup{pdftitle={On Sums of Dense Subsets of Squares and Prime Squares},pdfauthor={Genheng Zhao}}
\numberwithin{equation}{section}
\newtheorem{theorem}{Theorem}[section]
\newtheorem{lemma}[theorem]{Lemma}
\newtheorem{proposition}[theorem]{Proposition}
\newtheorem{corollary}[theorem]{Corollary}
\theoremstyle{definition}

\newtheorem*{optimalnote}{Remark}

\newcommand{\T}{\mathbb T}
\newcommand{\Z}{\mathbb Z}
\newcommand{\E}{\mathbb E}
\newcommand{\R}{\mathbb R}
\newcommand{\PP}{\mathbb P}
\renewcommand{\pmod}[1]{\nobreak\mkern5mu(\mathrm{mod}\mkern3.5mu#1)}
\renewcommand{\bmod}{\mathord{\mkern3.5mu\mathrm{mod}\mkern3.5mu}}
\newcommand{\one}{\mathbf 1}
\DeclareMathOperator{\supp}{supp}
\title[Dense subsets of squares and prime squares]{On Sums of Dense Subsets of Squares and Prime Squares}
\author{Genheng Zhao}
\email{zhaogenheng@amss.ac.cn}
\thanks{Draft, December 7, 2026}
\begin{document}
\begin{abstract}
We prove that if $A$ is a set of primes with relative lower density at least $3/4$, then every sufficiently large integer $n\equiv5\pmod{24}$ is a sum of five squares of elements of $A$. For ordinary squares the sharp density threshold for representing all sufficiently large integers is $5/6$. We also show that the set of sums of three squares of elements of $A$ has lower density at least $\alpha^2/30$ for prime roots and $3\alpha^2/8$ for ordinary roots, where $\alpha$ is the lower density of $A$, relative to the primes in the former case.
\end{abstract}
\maketitle
\tableofcontents
\section{Introduction}\label{sec:intro}
Hua~\cite{Hua1938} showed that every sufficiently large integer $n\equiv5\pmod{24}$ can be represented as a sum of five prime squares. We consider the density version of this problem for sums of three and five squares, both for primes and for positive integers.

Write $\mathbb N=\{1,2,\ldots\}$, and let $\Z$ and $\PP$ denote the integers and the primes, respectively. For $A\subseteq\mathbb N$ put
\[
 \underline d(A)=\liminf_{X\to\infty}\frac{|A\cap[1,X]|}{X},\qquad
 \overline d(A)=\limsup_{X\to\infty}\frac{|A\cap[1,X]|}{X}.
\]
If the two densities coincide, we denote their common value by $d(A)$. For $A\subseteq\PP$ put
\[
 \underline d_{\PP}(A)=\liminf_{X\to\infty}\frac{|A\cap[1,X]|}{\pi(X)},
 \qquad \pi(X)=|\PP\cap[1,X]|.
\]
For subsets $A,B$ of an abelian group, write $A+B=\{a+b:a\in A,\ b\in B\}$ and let $kA$ denote the sum of $k$ copies of $A$, allowing repetitions. For $A\subseteq\mathbb N$ put $A^2=\{a^2:a\in A\}$.

\subsection{Main results}
For sums of $s$ prime squares, Gao~\cite[Theorem~1.1]{Gao2025}, Zhao~\cite[Theorem~1.1]{Zhao2025} and Lim~\cite[Theorem~1.4]{Lim2025} established density theorems for $s\ge44$, $s\ge8$ and $s\ge5$, respectively. For five subsets of the primes of relative lower densities $\alpha_1,\ldots,\alpha_5$, Tan~\cite[Theorem~1.1]{Tan} obtained the sufficient condition $\sum_{i=1}^5\alpha_i^2>4$, which reduces to $\alpha>2/\sqrt5$ when the five sets coincide. Hu~\cite{Hu2026} proved that $\alpha_1>0$ and $\alpha_2>1/\sqrt2$ suffice when the other three sets are the set of all primes.

Let $d_5$ denote the infimum of $d\in[0,1]$ such that $\underline d_{\PP}(A)>d$ implies that $5A^2$ contains every sufficiently large integer congruent to $5$ modulo $24$. Lacey, Mousavi, Rahimi and Vempati~\cite[Theorems~1.2 and~1.4]{LaceyEtAl2026} proved that
\[
 \frac7{10}\le d_5\le\frac{6+5\sqrt2}{16}.
\]
In this paper we prove that $d_5\le3/4$. We also determine the sharp density threshold for five ordinary squares.

\Needspace{4\baselineskip}
\begin{theorem}\label{thm:five-main}
\leavevmode
\begin{enumerate}[label=(\arabic*),ref=\thetheorem(\arabic*),leftmargin=*,itemsep=3pt,topsep=3pt]
\item\label{thm:five-prime-squares} Let $A\subseteq\PP$ with $\underline d_{\PP}(A)\ge3/4$. Then every sufficiently large integer $n\equiv5\pmod{24}$ belongs to $5A^2$.
\item\label{thm:five-ordinary-squares} Let $A\subseteq\mathbb N$ with $\underline d(A)>5/6$. Then every sufficiently large integer belongs to $5A^2$.
\end{enumerate}
\end{theorem}

We also prove the following density bounds for sums of three squares.

\Needspace{4\baselineskip}
\begin{theorem}\label{thm:three-main}
\leavevmode
\begin{enumerate}[label=(\arabic*),ref=\thetheorem(\arabic*),leftmargin=*,itemsep=3pt,topsep=3pt]
\item\label{thm:three-prime-squares} Let $A\subseteq\PP$ and $\alpha=\underline d_{\PP}(A)$. Then
\[
 \underline d(3A^2)\ge\frac{1}{30}\alpha^2.
\]
\item\label{thm:three-ordinary-squares} Let $A\subseteq\mathbb N$ and $\alpha=\underline d(A)$. Then
\[
 \underline d(3A^2)\ge\frac{3}{8}\alpha^2.
\]
\end{enumerate}
\end{theorem}

\subsection{Sharpness}
The proof of Theorem~\ref{thm:five-prime-squares} in Section~\ref{sec:analytic} applies to $\underline d_{\PP}(A)>299/399$. The example modulo $385$ in~\cite[Section~8]{LaceyEtAl2026}, reproduced in Section~\ref{sec:obstructions}, yields
\[
 \frac7{10}\le d_5\le\frac{299}{399}<\frac34.
\]

The threshold in Theorem~\ref{thm:five-ordinary-squares} is sharp. Take $A=\{a\in\mathbb N:6\nmid a\}$, so $d(A)=5/6$. If $\sum_{i=1}^5 a_i^2\equiv9\pmod{24}$ with $a_i\in A$, reduction modulo $8$ forces exactly one odd root, say $a_j$. The four even roots are prime to three, so
\[
 0\equiv\sum_{i=1}^5a_i^2\equiv4+a_j^2\not\equiv0\pmod3,
\]
a contradiction. Thus $5A^2$ omits the entire residue class $9$ modulo $24$. The example in Section~\ref{sec:obstructions} shows that no density threshold below one guarantees that $kA^2$ has density one for any $1\le k\le4$.

The coefficient in Theorem~\ref{thm:three-prime-squares} is optimal, and the coefficient in Theorem~\ref{thm:three-ordinary-squares} cannot be increased. For primes $p>5$, $p^2\bmod120\in\{1,49\}$. Sums of three such squares lie in the four classes $3,27,51,99$ modulo $120$. The exceptional primes contribute $O(\pi(\sqrt Y)^2)=o(Y)$ sums up to $Y$. Hence $\overline d(3\PP^2)\le1/30$, and Theorem~\ref{thm:three-prime-squares} gives $d(3\PP^2)=1/30$. For ordinary squares take $A=\{n\in\mathbb N:(n,6)=1\}$. Then $d(A)=1/3$ and $3A^2\subseteq3+24\Z$, so
\[
 \overline d(3A^2)\le\frac1{24}=\frac38 d(A)^2.
\]
Finally, $A=m\mathbb N$ gives $\overline d(3A^2)\le m^{-2}=d(A)^2$ for every $m\ge1$, so no exponent smaller than two can hold uniformly with a positive constant for ordinary squares.

\subsection{Methods}
We use the transference method of Green~\cite{Green2005}, Shao~\cite{Shao2014} and Salmensuu~\cite{Salmensuu}. To apply transference we need a mean estimate for three summands and an estimate at each admissible residue class for five summands. Prime squares are equidistributed on the reduced quadratic residues (the squares of units), whereas for ordinary squares the measure is proportional to the number of roots.

For three prime squares, we combine the compression argument of Matom\"aki~\cite[Lemma~4.5]{Matomaki2013} with the interval inequality of Gon\c{c}alves and Radchenko~\cite[Theorem~1]{GoncalvesRadchenko2026}. For ordinary squares we separate residues according to the divisibility of their roots by the prime and combine the resulting estimates. Different choices of summands can give intersecting sets of targets. For $p\ge11$ we obtain the required bound directly. For $p=5,7$ we use weights to account for the intersections and use concavity to reduce the norm inequalities to finite systems (Appendix~\ref{sec:root-numerical}).

For five prime squares, the induction in~\cite[Lemmas~4.5, 4.7 and~5.4]{LaceyEtAl2026} preserves the condition that the sum of five means exceeds four. At density $3/4$ this condition fails. We replace it by the inequality
\[
 \sum_{i=1}^5\min\Bigl(\beta_i-c,\frac53(\beta_i-c)\Bigr)>0,
 \qquad c=\frac{14}{19},
\]
where $\beta_i$ is the mean of the $i$th function after some of the prime coordinates have been fixed. We preserve this inequality at every prime $p\ge11$ and establish a separate estimate modulo $35$. This gives both a positive lower bound for each selected function value and a lower bound for a weighted sum of the five values. For ordinary squares, the results in~\cite[Theorems~1.1 and~1.3]{Lim2025} use uniform measure on the quadratic residues for moduli whose prime factors are sufficiently large. The five-summand selection theorem in~\cite[Theorem~1.6]{Lim2025} assumes a squarefree modulus coprime to $210$ and uses reduced quadratic residues. We work instead with the distribution induced by uniform measure on the roots. For moduli coprime to six, an affine line on the quadric $\sum_{i=1}^4x_i^2=t$ gives a distribution of representations with each of the four square coordinates having the required distribution. We handle the factors at two and three by a selection modulo $96$.

In Section~\ref{sec:comb} we prove some combinatorial inequalities and apply them to three and five squares in Sections~\ref{sec:mean} and~\ref{sec:pointwise}, respectively. The remaining finite problems amount to finding weights on intersecting sets or probability distributions on representations by solving systems of linear inequalities (see Schrijver~\cite{Schrijver1986,Schrijver2003} and Appendix~\ref{sec:integer}). In Section~\ref{sec:analytic} we prove the main theorems by transference, using the Fourier estimates of Section~\ref{sec:weights} and Appendix~\ref{sec:restriction}.

\section{Preliminaries}\label{sec:prelim}
\subsection{Notation}
For a positive integer $q$, write $\Z_q=\Z/q\Z$ and $U_q=\Z_q^\times$. We identify residue classes with their representatives in $\{0,\ldots,q-1\}$. For $q=1$ both groups are trivial. For a probability measure $\mu$, we write $\E_\mu f=\int f\,d\mu$. For a nonempty finite set $S$, write $\E_S f=|S|^{-1}\sum_{x\in S}f(x)$, also denoted by $\E_{x\in S}f(x)$. We omit the subscript when the measure is clear.

For $q\ge1$ put
\[
\begin{aligned}
R_q&=\{x^2:x\in\Z_q\},\qquad
R_q^\times=\{x^2:x\in U_q\},\\
N_q(s)&=|\{x\in\Z_q:x^2=s\}|,\qquad
\mu_q(s)=\frac{N_q(s)}{q}.
\end{aligned}
\]
$R_q$ consists of all quadratic residues, including zero and squares of nonunits. The elements of $R_q^\times$ are the reduced quadratic residues. For $b\in R_q$, the fibre over $b$ is $\{x\in\Z_q:x^2=b\}$. Squaring sends uniform measure on $\Z_q$ to the \emph{root measure} $\mu_q$, and uniform measure on $U_q$ to uniform measure on $R_q^\times$, since the map $x\mapsto x^2$ is a group homomorphism on $U_q$ and each nonempty inverse image has the same cardinality.

Throughout, $p$ denotes a prime. The symbols $O$, $\ll$, $\gg$ and $o$ have their usual meanings, with subscripts indicating permitted dependence. Moduli, lengths $N$ and numbers of summands $k$ are positive integers. Divisors are positive. Write $\R$, $\mathbb C$ and $\T=\R/\Z$ for the real numbers, the complex numbers and the circle group, respectively. For prime $p$, $\mathbb F_p=\Z_p$ denotes the field of $p$ elements. For $N\ge1$ and $t\in\R$ put
\[
 [N]=\{1,\ldots,N\},\qquad e(t)=e^{2\pi it},\qquad
 \|t\|_{\T}=\min_{m\in\Z}|t-m|.
\]
In sums and products a numerical range denotes integer indices. We put $[0]=\varnothing$. For a vector $(x_1,\ldots,x_k)$, an unqualified condition on $x_i$ holds for each $1\le i\le k$. Empty sums and products are $0$ and $1$, respectively.
Write $\varphi$ for Euler's totient, $v_p$ for the $p$-adic valuation with $v_p(0)=+\infty$, and $\delta_x$ for point mass at $x$. We write $F\asymp G$ when $F\ll G$ and $G\ll F$. The symbols $\Pr$ and $\mathcal L(X)$ denote probability and the distribution of a random variable $X$, respectively. For a map $\pi$ and a measure $\mu$, $\pi_*\mu$ is the pushforward measure, defined by $(\pi_*\mu)(A)=\mu(\pi^{-1}(A))$. For integers $j\ge1$, $\tau_j(n)$ counts ordered factorizations of $n$ into $j$ positive integers, and $\tau(n)=\tau_2(n)$.
\subsection{Norms and Fourier transforms}
On $\T$ we use normalized Haar measure. For $0<r<\infty$ put
\[
 \|f\|_{L^r(\mu)}=\bigl(\E_\mu|f|^r\bigr)^{1/r},\qquad
 \|f\|_{\ell^r(X)}=\Bigl(\sum_{x\in X}|f(x)|^r\Bigr)^{1/r}
 \quad(X\text{ countable}).
\]
For uniform probability on a nonempty finite set $E$ we write $L^r(E)$; for normalized Haar measure on $\T$ we write $L^r(\T)$. For $r=\infty$ we take the essential supremum for $L^\infty$ and the supremum for $\ell^\infty$. For $0<r<1$ we use the same notation, although the triangle inequality for a norm need not hold.

For finitely supported functions on a discrete abelian group $G$ and integrable functions on $\T$, respectively, put for $t\in G$ and $\theta\in\T$
\[
 (f*g)(t)=\sum_{x\in G}f(x)g(t-x),\qquad
 (f*g)(\theta)=\int_{\T}f(u)g(\theta-u)\,du.
\]
Write $g^\vee(\theta)=\overline{g(-\theta)}$ on $\T$. For $\theta\in\T$, $s\in\Z_q$ and $k\in\Z$ our Fourier transforms are
\[
 \begin{aligned}
 \widehat f(\theta)&=\sum_{n\in\Z}f(n)e(n\theta) &&(f\text{ on }\Z),\\
 \widehat f(s)&=\sum_{x\in\Z_q}f(x)e\Bigl(\frac{sx}{q}\Bigr) &&(f\text{ on }\Z_q),\\
 \widehat g(k)&=\int_{\T}g(\theta)e(-k\theta)\,d\theta &&(g\text{ on }\T).
 \end{aligned}
\]
On $\Z_q$ we use the unnormalized Fourier transform and the $L^r$ norm on the dual with respect to uniform probability.
For $f$ on $X$ write $\supp f=\{x\in X:f(x)\ne0\}$ and for $x\in\R$ write $x_+=\max(x,0)$. For any probability measure $\mu$, nonnegative function $u$ and $r>0$,
\[
 \|u^{1/k}\|_{L^{kr}(\mu)}=\|u\|_{L^r(\mu)}^{1/k}.
\]

\subsection{Standard inequalities}
For a measure space $(X,\mu)$, write $\|f\|_{L^r}= (\int_X |f|^r\,d\mu)^{1/r}$ for $0<r<\infty$, and take the essential supremum at $r=\infty$. We use H\"older's inequality in the form
\[
 \left\|\prod_{i=1}^k f_i\right\|_{L^r}
 \le\prod_{i=1}^k\|f_i\|_{L^{r_i}},
 \qquad 1\le r,r_i\le\infty,\quad \frac1r=\sum_{i=1}^k\frac1{r_i}.
\]
The same inequality holds for counting measure. In particular, the Cauchy--Schwarz inequality gives
\[
 \left|\int f\overline g\,d\mu\right|^2
 \le\int |f|^2\,d\mu\int |g|^2\,d\mu.
\]
For $1\le r\le2$, write $r'$ for the conjugate exponent, so $1/r+1/r'=1$. The Hausdorff--Young inequalities for the Fourier transforms defined above are
\[
 \|\widehat f\|_{L^{r'}(\T)}\le\|f\|_{\ell^r(\Z)},\qquad
 \|\widehat g\|_{\ell^{r'}(\Z)}\le\|g\|_{L^r(\T)}.
\]
Here $f\in\ell^r(\Z)$ and $g\in L^r(\T)$, and for $f$ not finitely supported the transform is defined by extension from finitely supported functions. At $r=2$ these are equalities (Plancherel's theorem). On $\Z_q$ our normalization gives Parseval's identity
\[
 \E_{s\in\Z_q}|\widehat f(s)|^2=\sum_{x\in\Z_q}|f(x)|^2.
\]

\subsection{Finite-modulus functionals}
For a set $S$, write $\one_S$ for its characteristic function and $\one_P$ for the indicator of a condition $P$. Functions on subsets of a group are extended by zero. We use bold letters for tuples: for a family $u_1,\ldots,u_k$ we write $\boldsymbol u=(u_1,\ldots,u_k)$, and for $u_1^*,\ldots,u_k^*$ we write $\boldsymbol u^*=(u_1^*,\ldots,u_k^*)$.

For nonnegative functions $f_i:\Z_q\to[0,\infty)$, take $x_i\in\Z_q$ and define
\[
 \Sigma_q(f_1,\ldots,f_k)=\E_{t\in\Z_q}
 \max_{\substack{x_1+\cdots+x_k=t\\ f_i(x_i)>0\ (1\le i\le k)}}\frac{1}{k}\sum_{i=1}^k f_i(x_i).
\]
If there are no $x_i$ satisfying the conditions in the maximum, its value is defined to be zero.

For nonnegative functions on a finite abelian group $G$, take $x_i\in G$ and put
\[
\begin{aligned}
 \mathcal M_G(v_1,\ldots,v_k)&=\E_{t\in G}\max_{\sum_{i=1}^{k} x_i=t}\prod_{i=1}^{k} v_i(x_i),\\
 \Pi_G(u_1,\ldots,u_k)&=\mathcal M_G(u_1^{1/k},\ldots,u_k^{1/k}).
\end{aligned}
\]
We abbreviate $\Pi_{\Z_q}$ to $\Pi_q$ and put
\[
 \Sigma_q^k(f)=\Sigma_q(f,\ldots,f),\qquad
 \Pi_q^k(f)=\Pi_q(f,\ldots,f).
\]
By the arithmetic--geometric mean inequality, $\Sigma_q(\boldsymbol f)\ge\Pi_q(\boldsymbol f)$.

\subsection{Additive inequalities}
For $n\ge1$ put $I_n=\{0,\ldots,n-1\}$. We shall use the following three inequalities.

The following lemma follows by induction from the Cauchy--Davenport theorem (see Nathanson~\cite{Nathanson1996}).
\begin{lemma}\label{lem:cauchy-davenport}
Let $p$ be prime and $A_1,\ldots,A_h$ nonempty subsets of $\Z_p$, where $h\ge2$. Then
\[
 |A_1+\cdots+A_h|\ge
 \min\left\{p,\sum_{i=1}^h|A_i|-h+1\right\}.
\]
\end{lemma}

The following lemma is the one-dimensional case of~\cite[Theorem~1]{GoncalvesRadchenko2026}.
\begin{lemma}\label{lem:GR}
Let $k\ge2$, $n_i\ge2$, and $v_i:I_{n_i}\to[0,\infty)$. Put
\[
 M=1+\sum_{i=1}^{k}(n_i-1),\qquad r_i=\frac{(M-1)\log n_i}{(n_i-1)\log M}.
\]
Then
\begin{equation}\label{eq:GR-unequal}
 \frac{1}{M}\sum_{t=0}^{M-1}\max_{\substack{x_i\in I_{n_i}\ (1\le i\le k)\\\sum_{i=1}^{k} x_i=t}}\prod_{i=1}^{k} v_i(x_i)
 \ge\prod_{i=1}^{k}\|v_i\|_{L^{r_i}(I_{n_i})}.
\end{equation}
\end{lemma}
\begin{proof}
Apply~\cite[Theorem~1 and (2)]{GoncalvesRadchenko2026} in dimension one with $m_i=n_i-1$, so the total parameter is $M-1$. Dividing the counting-norm bound by $\prod_{i=1}^k n_i^{1/r_i}=M$ gives~\eqref{eq:GR-unequal}.
\end{proof}

\Needspace{5\baselineskip}
For $G=\Z$ or $\Z_p$ with $p$ prime, write $m(\Z)=\infty$ and $m(\Z_p)=p$.
We use Pollard's inequality~\cite{Pollard1974} in the following form.
\begin{lemma}\label{lem:pollard}
For $G=\Z$ or $G=\Z_p$ with $p$ prime, nonempty finite sets $A,B\subseteq G$, and integers $1\le h\le\min(|A|,|B|)$, we have
\[
 \sum_{x\in G}\min(h,(\one_A*\one_B)(x))\ge h\min(m(G),|A|+|B|-h).
\]
\end{lemma}
\begin{proof}
For a group of prime order this is the inequality in~\cite{Pollard1974}. For $\Z$, embed the finite sets into a sufficiently large prime cyclic group, preserving the convolution on its support.
\end{proof}

\subsection{Arithmetic of quadratic residues}
For $d\mid q$, reduction $\pi:\Z_q\to\Z_d$ commutes with squaring, so $\pi_*\mu_q=\mu_d$. For $(q_1,q_2)=1$ the Chinese remainder theorem gives
\[
 N_{q_1q_2}(s)=N_{q_1}(s\bmod q_1)N_{q_2}(s\bmod q_2),
 \qquad \mu_{q_1q_2}=\mu_{q_1}\otimes\mu_{q_2}.
\]

For $d^2\mid q$ and integer $a$, every solution of $x^2\equiv d^2a\pmod q$ is divisible by $d$ (compare the valuations at each prime dividing $d$). Thus
\[
 x^2\equiv d^2a\pmod q
 \quad\Longleftrightarrow\quad
 x=dy,\qquad y^2\equiv a\pmod{\frac{q}{d^2}}.
\]
Each such $y$ has $d$ lifts modulo $q/d$, whence
\begin{equation}\label{eq:root-scale}
 N_q(d^2a)=dN_{q/d^2}(a).
\end{equation}
Next let $a\in R_{p^h}$ have $v_p(a)=2s<h\le j$. If $h\ge2s+1$ for odd $p$, or $h\ge2s+3$ for $p=2$, then
\begin{equation}\label{eq:root-flat-lift}
 N_{p^j}(a+p^hv)=N_{p^h}(a)\qquad(v\in\Z).
\end{equation}
By~\eqref{eq:root-scale}, division by $p^{2s}$ reduces the proof to $s=0$. For odd $p$ there are two roots modulo $p$. Each root $x$ of $b$ modulo $p^m$ lifts uniquely to $x+up^m$ modulo $p^{m+1}$, since
\[
 2xu\equiv \frac{b-x^2}{p^m}\pmod p.
\]
For $m\ge3$ and odd $x$, exactly one of $x-1,x+1$ is divisible by $4$, while the other has valuation one. Hence
\[
 x^2\equiv1\pmod{2^m}\iff x\equiv\pm1\pmod{2^{m-1}},
 \qquad |R_{2^m}^\times|=\frac{|U_{2^m}|}{4}=2^{m-3}.
\]
Thus the reduced quadratic residues are precisely the classes $1\bmod8$, each with four roots. For odd $p$ all unit lifts of a reduced quadratic residue are reduced quadratic residues with two roots; for $p=2$ all lifts of a class $1\pmod8$ have four roots. Together with~\eqref{eq:root-scale}, this proves~\eqref{eq:root-flat-lift}. In particular, conditional on reduction to $a$ modulo $p^h$, the root measure $\mu_{p^j}$ is uniform on the coset $a+p^h\Z_{p^j}$.

\subsection{Prime counting}
We recall the prime number theorem in arithmetic progressions.
\begin{lemma}\label{lem:pnt-ap}
Fix $m\ge1$ and $a\in\Z$ with $(a,m)=1$. Then
\[
 |\{p\le X:p\in\PP,\ p\equiv a\pmod m\}|
 =\frac{X}{\varphi(m)\log X}(1+o_m(1))
 \qquad(X\to\infty).
\]
For fixed $m$ the error is uniform over the reduced classes $a$ (see Davenport~\cite{Davenport2000}).
\end{lemma}
For a nonempty $D\subseteq U_m$, with $m$ fixed, write
\[
 \rho=\frac{|D|}{\varphi(m)},\qquad
 \lambda=\sum_{\substack{p\in\PP\\p\bmod m\in D}}(\log p)\delta_p.
\]
Partial summation gives, uniformly for $0\le t\le X$,
\begin{equation}\label{eq:common-prime-prefix}
 \lambda([0,t])=\rho t+o_m(X),\qquad
 \sum_{\substack{p\in\PP,\ p\le X\\p\bmod m\in D}}\log\Bigl(\frac{X}{p}\Bigr)=o_m(X).
\end{equation}
The first estimate follows by partial summation on $[\varepsilon X,X]$ and monotonicity below $\varepsilon X$, on letting $\varepsilon\downarrow0$. The second sum is $\log X$ times the prime count in $D$ minus $\lambda([0,X])$. By positivity it bounds the error in replacing $\log p$ by $\log X$ on any subset.

\subsection{Exponential sums over squares}
For nonintegral $w>5$, put
\[
 Q=\prod_{5\le p<w}p,\qquad W=24Q,\qquad V_W=|R_W^\times|.
\]
For a positive integer $N$ and $b\in R_W^\times$, define
\[
 \nu_{W,b}^{\PP}(n)=\begin{cases}
 \frac{V_W}{W}\,2p\log p,&Wn+b=p^2,\ p\in\PP,\ n\in[N],\\
 0,&\text{otherwise}.
 \end{cases}
\]

For $A\subseteq\PP$, let $f_{A,b}$ (with $W$ and $N$ suppressed) be the restriction of $\nu_{W,b}^{\PP}$ to points $Wn+b=p^2$ with $p\in A$.

The major- and minor-arc estimates for this weight are stated in Appendix~\ref{app:restriction-proof-4}.

The quadratic exponential sum estimate for ordinary squares is stated in Appendix~\ref{app:restriction-proof-5}.

\subsection{Measures on residue classes and square roots}\label{pr:A1}
\begin{lemma}\label{lem:reference-array}
Let $\mu$ be a probability measure of full support on a finite set $S$. Let $\lambda_X$ be probability measures on $\Omega$ and $P:\Omega\to S$ a measurable map such that, as $X\to\infty$,
\[
 \lambda_X(P^{-1}(b))=\mu(b)+o(1)\qquad(b\in S).
\]
For measurable $A\subseteq\Omega$ put
\[
 r_X(b)=\frac{\lambda_X(A\cap P^{-1}(b))}{\lambda_X(P^{-1}(b))},
\]
with value zero when the denominator vanishes. If $G\subseteq S$, $s\ge0$, and $r=r_X\one_G\one_{\{r_X\ge s\}}$, then
\[
 0\le r\le1,\qquad \E_\mu r\ge\lambda_X(A)-\mu(S\setminus G)-s-o(1).
\]
The error is uniform in $A$.
\end{lemma}
\begin{proof}
Decomposing the mass into fibres gives
\[
 \left|\E_\mu r_X-\lambda_X(A)\right|
 \le\sum_{b\in S}|\mu(b)-\lambda_X(P^{-1}(b))|=o(1).
\]
Since $0\le r_X\le1$, $\E_\mu(r_X-r)\le\mu(S\setminus G)+s$.
\end{proof}

\begin{lemma}\label{lem:first-moment}
Let $X,\rho>0$, $\varepsilon\ge0$ and let $\nu$ be a finite nonnegative measure on $[0,X]$ satisfying
\[
 |\nu([0,t])-\rho t|\le\varepsilon\rho X\qquad(0\le t\le X).
\]
\begin{enumerate}[label=(\arabic*),ref=\thetheorem(\arabic*),leftmargin=*,itemsep=3pt,topsep=3pt]
\item\label{lem:first-moment:part1} If $0\le\eta\le\nu$ and $r=\min(1,\eta([0,X])/(\rho X))$, then
\[
 \int_0^X 2t\,d\eta(t)\ge\rho X^2(r^2-2\varepsilon).
\]
\item\label{lem:first-moment:part2} We have
\[
 \int_0^X 2t\,d\nu(t)=\rho X^2+O(\varepsilon\rho X^2).
\]
\end{enumerate}
\end{lemma}
\begin{proof}
Since $\eta([0,X])\ge\rho rX$ and $\eta([0,t])\le\nu([0,t])\le\rho(t+\varepsilon X)$, we have $\eta((t,X])\ge\rho(rX-t-\varepsilon X)$. By Fubini's theorem,
\[
 \int_0^X2t\,d\eta(t)=2\int_0^X\eta((t,X])\,dt
 \ge2\rho\int_0^{rX}(rX-t-\varepsilon X)\,dt
 \ge\rho X^2(r^2-2\varepsilon).
\]
For the second assertion, use $\nu((t,X])=\rho(X-t)+O(\varepsilon\rho X)$ in the same integral.
\end{proof}

\section{Combinatorial inequalities}\label{sec:comb}
In this section we prove the inequalities needed in Sections~\ref{sec:mean} and~\ref{sec:pointwise}. For the former we use compression and conditional norms, and for the latter we construct probability distributions on representations.
\subsection{Compression and interval norm inequalities}
We use the following functional version of the compression argument in~\cite[Lemma~4.5]{Matomaki2013}.
\begin{lemma}\label{lem:rank-model}
Let $G$ be a finite abelian group, $k\ge2$, and let $S_i\subseteq G$ be nonempty with $n_i=|S_i|$ and $f_i:S_i\to[0,\infty)$ for $1\le i\le k$. Write
\[
 S_i=\{a_{i,1},\ldots,a_{i,n_i}\},\qquad
 f_i(a_{i,1})\ge\cdots\ge f_i(a_{i,n_i}).
\]
Fix such an ordering. For $1\le r\le n_i$ put
\[
 A_i(r)=\{a_{i,1},\ldots,a_{i,r}\},\qquad v_i(r)=f_i(a_{i,r}).
\]
For $\boldsymbol r=(r_1,\ldots,r_k)$ with $1\le r_i\le n_i$ put $C(\boldsymbol r)=A_1(r_1)+\cdots+A_k(r_k)$.

\begin{enumerate}[label=(\arabic*),ref=\thetheorem(\arabic*),leftmargin=*,itemsep=3pt,topsep=3pt]
\item\label{lem:rank-model:part1} If $t\in C(\boldsymbol r)$, there exist $x_i\in A_i(r_i)$ with $\sum_{i=1}^k x_i=t$ and $f_i(x_i)\ge v_i(r_i)$ for all $i$.
\item\label{lem:rank-model:part2} If $G=\Z_p$ with $p$ prime, define $f_i^*:\Z_p\to[0,\infty)$ by $f_i^*(j)=v_i(j+1)$ for $0\le j<n_i$ and $f_i^*(j)=0$ for $n_i\le j<p$. Then
\[
 \mathcal M_{\Z_p}(\boldsymbol f)\ge\mathcal M_{\Z_p}(\boldsymbol f^*).
\]
\end{enumerate}
\end{lemma}
With $v_i(n_i+1)=0$, the level-set decomposition takes the form
\[
 f_i(x)=\int_0^\infty\one_{\{f_i>u\}}(x)\,du
 =\sum_{r=1}^{n_i}(v_i(r)-v_i(r+1))\one_{A_i(r)}(x).
\]
To compare the maxima we shall estimate the sumsets of the $A_i(r)$.
\begin{proof}
By the definition of $A_i(r_i)$ we have (1). To prove (2), put
\[
 H_\ell=\max_{\substack{1\le r_i\le n_i\ (1\le i\le k)\\\sum_{i=1}^{k}(r_i-1)\ge\ell-1}}\prod_{i=1}^{k} v_i(r_i),\qquad 1\le\ell\le p,
\]
where an empty maximum is zero. By Lemma~\ref{lem:cauchy-davenport},
\[
 |C(\boldsymbol r)|\ge |I_{r_1}+\cdots+I_{r_k}|=d,\qquad
 d=\min\Bigl(p,1+\sum_{i=1}^k (r_i-1)\Bigr).
\]
Let $V(t)=\max_{x_1+\cdots+x_k=t}\prod_{i=1}^k f_i(x_i)$. For every tuple in the maximum defining $H_\ell$, at least $\ell$ elements of $G$ satisfy $V(t)\ge\prod_{i=1}^k v_i(r_i)$. Hence the $\ell$th largest value of $V$ is at least $H_\ell$. For $f_i^*$ the corresponding sumset is $I_{r_1}+\cdots+I_{r_k}=I_d$ modulo $p$. Thus the maximum at $\ell-1$ is $H_\ell$, whence
\[
 p\mathcal M_{\Z_p}(\boldsymbol f)\ge\sum_{\ell=1}^p H_\ell=p\mathcal M_{\Z_p}(\boldsymbol f^*).\qedhere
\]
\end{proof}

Let $p$ be prime and $v_i:\Z_p\to[0,\infty)$ with $|\supp v_i|\le n_i$ and $2\le n_i\le p$. By Lemma~\ref{lem:rank-model}, rearrange the functions in decreasing order and extend them by zero on $I_{n_i}$. Put
\[
 H(t)=\max_{\substack{x_i\in I_{n_i}\\\sum_{i=1}^k x_i=t}}\prod_{i=1}^{k} v_i^*(x_i)\quad(0\le t<M),\qquad M=1+\sum_{i=1}^{k}(n_i-1).
\]
Decreasing a positive coordinate in a maximizing representation for $H(t+1)$ shows that $H$ is decreasing. Thus the maximum of $H$ in each represented residue class modulo $p$ is attained at its least nonnegative representative. The sum of these maxima is $\sum_{0\le t<\min(p,M)}H(t)$, at least $\min(1,p/M)\sum_{0\le t<M}H(t)$. By Lemma~\ref{lem:GR},
\begin{equation}\label{eq:cyclic-GR-unequal}
 \mathcal M_{\Z_p}(\boldsymbol v)\ge\min(1,\frac{M}{p})\prod_{i=1}^{k}\|v_i^*\|_{L^{r_i}(I_{n_i})}.
\end{equation}

Taking equal support sizes in~\eqref{eq:cyclic-GR-unequal}, we obtain the following proposition.
\begin{proposition}\label{thm:cyclic-GR}
Let $p$ be prime, $k\ge2$ and $A\subseteq\Z_p$ with $|A|=m\ge2$. Put
\[
 M=k(m-1)+1,\qquad s=s_k(m)=\frac{\log m}{\log M}.
\]
For $u_1,\ldots,u_k:A\to[0,\infty)$ we have
\[
 \Pi_p(u_1,\ldots,u_k)
 \ge\min\left\{1,\frac{M}{p}\right\}
\left(\prod_{i=1}^k\|u_i\|_{L^s(A)}\right)^{1/k}.
\]
\end{proposition}
\begin{optimalnote}
Equality in the proposition holds for $A=I_m$ and $u_i=\one_A$. If $M\le p$, singleton indicators give $\Pi_p=1/p$ and $m^{-1/s}=1/M$, so $s$ cannot be increased.
\end{optimalnote}

\begin{proof}
Apply \eqref{eq:cyclic-GR-unequal} with $n_i=m$ and $v_i=u_i^{1/k}$. Then $r_i=ks_k(m)$ and rearrangement preserves the uniform norms.
\end{proof}

\subsection{Reduction to sets}\label{pr:B2}
By concavity we can reduce certain inequalities for functions to inequalities on finite sets.
\begin{lemma}\label{lem:finite-concave-comparison}
Let $k\ge1$ and let $K_i$ be the convex hull $\operatorname{conv}(V_i)$ of a finite set $V_i$. If $\mathcal J$ is concave in each variable with the other variables fixed on $\prod_{i=1}^{k} K_i$, then
\[
 \mathcal J(f_1,\ldots,f_k)\ge\min_{\substack{v_i\in V_i\ (1\le i\le k)}}\mathcal J(v_1,\ldots,v_k)\qquad(f_i\in K_i).
\]
In particular, let $0\le f_i\le\omega_i$ on a discrete set $X$, with $\omega_i$ finitely supported. If $\mathcal J$ is separately concave and coordinatewise nondecreasing on $\prod_{i=1}^k[0,\omega_i]$, there are sets $E_i\subseteq\supp\omega_i$ such that
\begin{align}
 \sum_{x\in E_i}\omega_i(x)&\ge\sum_{x\in\supp\omega_i} f_i(x)-\|\omega_i\|_{\ell^\infty(X)},\label{eq:clip-round-mass}\\
 \mathcal J(\omega_1\one_{E_1},\ldots,\omega_k\one_{E_k})&\le\mathcal J(\boldsymbol f).\label{eq:clip-round-conv}
\end{align}
For unit weights and integer masses there is no mass loss.
\end{lemma}
\begin{proof}
Write
\[
 f_i=\sum_{v\in V_i}\theta_i(v)v,\qquad
 \theta_i(v)\ge0,\qquad \sum_{v\in V_i}\theta_i(v)=1.
\]
Repeated use of concavity gives
\[
 \mathcal J(\boldsymbol f)\ge\sum_{\boldsymbol v\in V_1\times\cdots\times V_k}\prod_{i=1}^{k}\theta_i(v_i)\mathcal J(\boldsymbol v).
\]
Let $M_i=\sum_{x\in X} f_i(x)$ and let $V_i$ denote the vertices of
\[
 K_i=\{v:0\le v\le\omega_i,\ \textstyle\sum_{x\in X} v(x)=M_i\}.
\]
If $0<v(x)<\omega_i(x)$ at two points $a,b$, then
$v\pm\varepsilon(\one_{\{a\}}-\one_{\{b\}})\in K_i$ for small $\varepsilon>0$.
Thus a vertex has at most one such entry. Choose minimizing vertices $v_i$ as above and put $E_i=\{x\in X:v_i(x)=\omega_i(x)>0\}$. By monotonicity,
\[
 \sum_{x\in E_i}\omega_i(x)\ge M_i-\|\omega_i\|_{\ell^\infty(X)},\qquad
 \mathcal J(\omega_1\one_{E_1},\ldots,\omega_k\one_{E_k})\le\mathcal J(\boldsymbol v)\le\mathcal J(\boldsymbol f).
\]
For unit weights and integer masses an entry strictly between zero and one would equal $M_i-|E_i|\in(0,1)\cap\Z$, a contradiction.
\end{proof}
On a discrete abelian group $G$, for $H\ge0$ and the ordinary convolution $R=f_1*\cdots*f_k$, the functional $\sum_{t\in G}\min(H,R(t))$ is separately concave and pointwise nondecreasing in the nonnegative functions, so Lemma~\ref{lem:finite-concave-comparison} applies.

\subsection{Selection by probability inequalities}\label{sec:ranktransport}
To select a representation at a fixed target, let $S$ be a nonempty subset of $G=\Z_q$. Write $\mathcal C_k(S)$ for the set of tuples $\boldsymbol r=(r_1,\ldots,r_k)\in[|S|]^k$ satisfying
\[
 A_1+\cdots+A_k=G\quad\text{whenever }A_i\subseteq S,\ |A_i|=r_i\ (1\le i\le k).
\]
Thus, if $\boldsymbol r\in\mathcal C_k(S)$, then $A_1(r_1)+\cdots+A_k(r_k)=G$ for any orderings of $S$ and the sets $A_i(r_i)$ defined in Lemma~\ref{lem:rank-model}. Put $\mathcal C_k^\uparrow(S)=\{\boldsymbol r\in\mathcal C_k(S):r_1\le\cdots\le r_k\}$.
For $u\in\R$ and $\kappa\ge1$ put $h_\kappa(u)=\min\{u,\kappa u\}$. This function is increasing, and $h_\kappa(au)=a h_\kappa(u)$ for $a\ge0$. For $u,v\in\R$ we have
\[
 h_\kappa(u+v)\ge h_\kappa(u)+h_\kappa(v),\qquad h_\kappa(u)\le u.
\]
For $\boldsymbol z=(z_1,\ldots,z_k)\in\R^k$, the identity
\[
 \sum_{i=1}^k h_\kappa(z_i)=\min_{\boldsymbol\lambda\in\{1,\kappa\}^k}\sum_{i=1}^k \lambda_i z_i
 =\min_{\boldsymbol\lambda\in[1,\kappa]^k}\sum_{i=1}^k \lambda_i z_i
\]
shows that $K_\kappa=\{\boldsymbol z\in\R^k:\sum_{i=1}^k h_\kappa(z_i)\ge0\}$ is a closed convex cone. Its interior consists of the points satisfying the strict inequality: each linear form is positive there, while if their minimum is zero, subtracting any positive multiple of $\boldsymbol 1=(1,\ldots,1)$ leaves the cone.

Let $\mathcal R$ be a finite nonempty set, $a:\mathcal R\to\R^d$ and $b\in\R^d$. There is a probability distribution on $\mathcal R$ for which $\E a(r)\ge b$ (in every coordinate) if and only if
\[
 b\in\operatorname{conv}\{a(r):r\in\mathcal R\}-\R_{\ge0}^d
 \quad\Longleftrightarrow\quad
 y\cdot b\le\max_{r\in\mathcal R}y\cdot a(r)\quad(y\in\R_{\ge0}^d),
\]
by convex separation. The corresponding criterion for $\E a(r)\le b$ follows by replacing $a$ and $b$ by $-a$ and $-b$. In Appendix~\ref{sec:integer} we seek integer multiplicities with specified denominators.
\begin{lemma}\label{lem:weightedselection}\label{lem:weightedselection:part1}
Let $G$ be a finite abelian group, $S_i\subseteq G$ nonempty with $n_i=|S_i|$ ($1\le i\le k$), and fix $t\in G$, $\kappa\ge1$. For functions $g_i:S_i\to\R$ of mean zero, order $S_i=\{a_{i,1},\ldots,a_{i,n_i}\}$ so that $g_i(a_{i,1})\ge\cdots\ge g_i(a_{i,n_i})$, and put $A_i(r)=\{a_{i,1},\ldots,a_{i,r}\}$ for $r\in[n_i]$. Suppose that integer-valued random variables $J_i\in[n_i]$ satisfy
\[
 t\in A_1(J_1)+\cdots+A_k(J_k)\quad\text{with probability one}.
\]
If
\[
 \Pr(J_i\le r)\ge\frac{\kappa r}{n_i+(\kappa-1)r}\qquad(1\le r<n_i),
\]
then there are $x_i\in S_i$ with $\sum_{i=1}^{k} x_i=t$ such that $\sum_{i=1}^{k} h_\kappa(g_i(x_i))\ge0$.
\end{lemma}
\begin{proof}
Write $g_{i,j}$ for the $j$th largest value of $g_i$. Since $g_i$ has mean zero, for $1\le j\le n_i$ we have
\[
 g_{i,j}=\sum_{r=1}^{n_i-1}(g_{i,r}-g_{i,r+1})\Bigl(\one_{j\le r}-\frac{r}{n_i}\Bigr).
\]
By the hypothesis on $J_i$ we have, for $1\le r<n_i$,
\[
 \E h_\kappa(\one_{J_i\le r}-\frac{r}{n_i})
 =\bigl(1+\frac{(\kappa-1)r}{n_i}\bigr)\Pr(J_i\le r)-\kappa \frac{r}{n_i}\ge0.
\]
By superadditivity and positive homogeneity,
\[
 \E h_\kappa(g_{i,J_i})\ge
 \sum_{r=1}^{n_i-1}(g_{i,r}-g_{i,r+1})\,
 \E h_\kappa\Bigl(\one_{J_i\le r}-\frac{r}{n_i}\Bigr)\ge0.
\]

There is thus a choice of $J_1,\ldots,J_k$ for which $\sum_{i=1}^k h_\kappa(g_{i,J_i})\ge0$. Since $h_\kappa$ is increasing, the required inequality holds for any representation with $x_i\in A_i(J_i)$.
\end{proof}
\begin{optimalnote}
If $S_i=S$ for all $i$, the hypotheses follow from a solution of the linear system
\[
 p_{\boldsymbol r}\ge0,\qquad
 \sum_{\boldsymbol r\in\mathcal C_k(S)}p_{\boldsymbol r}=1,\qquad
 \sum_{\substack{\boldsymbol r\in\mathcal C_k(S)\\r_i\le j}}p_{\boldsymbol r}
 \ge\frac{\kappa j}{|S|+(\kappa-1)j}\quad(i\in[k],\ 1\le j<|S|).
\]
Here $p_{\boldsymbol r}$ is the probability of choosing $\boldsymbol r$. The coordinates cannot in general be chosen independently, since their tuple must belong to $\mathcal C_k(S)$. Proposition~\ref{prop:coup} constructs such a distribution for $p\ge31$; Appendix~\ref{sec:local-integer} treats $11\le p<31$.
\end{optimalnote}

\subsection{Conditional norms and product groups}\label{pr:A2}
Let $\pi:G\to G_0$ be a surjective homomorphism of finite abelian groups, and let $K=\ker\pi$. For $a\in G_0$ the set $\pi^{-1}(a)$ is called the fibre over $a$. For $1\le i\le k$ let $f_i:G\to[0,\infty)$ and let $\mu_i$ be a probability measure on $G$. For $a\in G_0$, put $\bar\mu_i(a)=\sum_{x\in\pi^{-1}(a)}\mu_i(x)$. If $\bar\mu_i(a)>0$, define a probability measure on $\pi^{-1}(a)$ by $\mu_{i,a}(x)=\mu_i(x)/\bar\mu_i(a)$. For $r_i>0$, define the conditional norm by
\[
 F_i(a)=C_{\pi,r_i}f_i(a)=\left(\E_{\mu_{i,a}}f_i^{r_i}\right)^{1/r_i},
\]
and put $F_i(a)=0$ on the other fibres. Then $\E_{\bar\mu_i}F_i^{r_i}=\E_{\mu_i}f_i^{r_i}$.
For $\boldsymbol a=(a_1,\ldots,a_k)\in G_0^k$ and $b\in G_0$ with $\sum_{i=1}^k a_i=b$, choose lifts $x_i^0$ of $a_i$ and identify the fibres of the summands with $K$ by subtracting $x_i^0$ and the target fibre by subtracting $\sum_{i=1}^k x_i^0$. For $w:G_0^k\to[0,\infty)$ suppose that each quotient representation satisfies
\[
 \E_{t\in\pi^{-1}(b)}\max_{\substack{\sum_{i=1}^{k} x_i=t\\\pi(x_i)=a_i}}\prod_{i=1}^{k} f_i(x_i)
 \ge w(\boldsymbol a)\prod_{i=1}^{k} F_i(a_i).
\]
The unrestricted maximum is at least each restricted maximum. Maximizing the lower bounds for each $b\in G_0$ and averaging over the $|G_0|$ fibres of size $|K|$ gives
\begin{equation}\label{eq:conditional-average}
 \mathcal M_G(\boldsymbol f)\ge\E_{b\in G_0}\max_{\sum_{i=1}^{k} a_i=b}w(\boldsymbol a)\prod_{i=1}^{k} F_i(a_i).
\end{equation}

\Needspace{7\baselineskip}
From~\eqref{eq:conditional-average} we derive the following lemma on product groups.
\begin{lemma}\label{lem:general-crt-tensor}
Let $G_1,G_2$ be finite abelian groups, $G=G_1\times G_2$ and $C_1,C_2\ge0$. For $1\le i\le k$ let $r_i>0$ and let $\mu_{i,j}$ be a probability measure on $G_j$ for $j=1,2$. If for all nonnegative $h_i$ supported on $\supp\mu_{i,j}$ we have
\[
 \mathcal M_{G_j}(\boldsymbol h)\ge C_j\prod_{i=1}^{k}\|h_i\|_{L^{r_i}(\mu_{i,j})}\quad(j=1,2),
\]
then for nonnegative $f_i$ supported on $\supp(\mu_{i,1}\otimes\mu_{i,2})$ we have
\[
 \mathcal M_G(\boldsymbol f)\ge C_1C_2\prod_{i=1}^{k}\|f_i\|_{L^{r_i}(\mu_{i,1}\otimes\mu_{i,2})}.
\]
\end{lemma}
\begin{proof}
On every positive-measure fibre of $G\to G_1$ the conditional measure is $\mu_{i,2}$. Apply the estimate on $G_2$ with $w=C_2$ for every quotient representation. By \eqref{eq:conditional-average} and the estimate on $G_1$,
\[
 \mathcal M_G(\boldsymbol f)\ge C_2\mathcal M_{G_1}(\boldsymbol F)\ge C_1C_2\prod_{i=1}^{k}\|F_i\|_{L^{r_i}(\mu_{i,1})}.
\]
By the definition of $F_i$ we have
\[
 \|F_i\|_{L^{r_i}(\mu_{i,1})}=\|f_i\|_{L^{r_i}(\mu_{i,1}\otimes\mu_{i,2})}.
\]
By induction the same argument applies to any finite number of factors.
\end{proof}
\begin{optimalnote}
By Lemma~\ref{lem:general-crt-tensor}, it suffices to establish the mean estimates of Theorems~\ref{thm:three-squares} and~\ref{thm:root-all} for prime powers. For the pointwise estimates we need a condition on the means which is preserved under restriction.
\end{optimalnote}

For uniform measure on a finite group we have the following inequality.
\begin{lemma}\label{lem:group-holder}
Let $G$ be a finite abelian group, $k\ge2$, $v_i:G\to[0,\infty)$ and $r_i>0$. If $\sum_{i=1}^{k}1/r_i\ge1$, then
\[
 \mathcal M_G(v_1,\ldots,v_k)\ge\prod_{i=1}^{k}\|v_i\|_{L^{r_i}(G)}.
\]
When the sum is one, the inequality has an equivalent counting-norm formulation. In particular $v_i=u_i^{1/k}$ and $r_i=k$ give
\[
 \Pi_G(\boldsymbol u)\ge\prod_{i=1}^{k}\|u_i\|_{L^1(G)}^{1/k} .
\]
\end{lemma}
\begin{optimalnote}
For $|G|>1$ take $v_i=\one_{\{a_i\}}$. Necessarily
\[
 |G|^{-1}=\mathcal M_G(\boldsymbol v)\ge |G|^{-\sum_{i=1}^k 1/r_i},
 \qquad\text{so}\quad \sum_{i=1}^k \frac{1}{r_i}\ge1.
\]
\end{optimalnote}
\begin{proof}
If any function vanishes identically, the inequality is immediate. Suppose otherwise. Put $M_i=\|v_i\|_{L^\infty(G)}$. Fixing maximizing points in all but the $i$th function gives $\mathcal M_G(\boldsymbol v)\ge(\E_G v_i)\prod_{j\in[k]\setminus\{i\}}M_j$. Since $\sum_{i=1}^k\min(1,1/r_i)\ge1$, we may take $b_i=\min(1,1/r_i)/\sum_{j=1}^k\min(1,1/r_j)$. Thus $0\le b_i\le\min(1,1/r_i)$ and $\sum_{i=1}^k b_i=1$. Then
\[
 \mathcal M_G(\boldsymbol v)\ge\prod_{i=1}^{k}(\E_G v_i)^{b_i}M_i^{1-b_i}
 \ge\prod_{i=1}^{k}\|v_i\|_{L^{1/b_i}(G)}\ge\prod_{i=1}^{k}\|v_i\|_{L^{r_i}(G)}.
\]
For $b_i=0$ use the supremum norm. The second inequality follows from
\[
 \E v_i^{1/b_i}\le M_i^{1/b_i-1}\E v_i\qquad(b_i>0).\qedhere
\]
\end{proof}

\subsection{Induction and conditional selection}\label{pr:C3}
We first show how an estimate for positive values of $f$ yields a lower bound for those values by considering $(f-\theta)_+/(1-\theta)$.
\begin{lemma}\label{lem:affine-cutoff}
Fix $k\ge1$. Let $S$ be a nonempty subset of a finite abelian group $G$, $\mu$ a probability measure on $S$, and $\mathcal D:[0,\infty)^k\to[0,\infty)$ positively homogeneous. Fix $t\in G$, $0<c<1$ and $B>0$. Suppose every $g:S\to[0,1]$ with $\E_\mu g>c$ admits $x_1,\ldots,x_k\in S$ with
\[
 \sum_{i=1}^{k}x_i=t,\qquad
 g(x_i)>0\quad(1\le i\le k),\qquad
 \mathcal D(1-g(x_1),\ldots,1-g(x_k))<B.
\]
Then every $f:S\to[0,1]$ with $\alpha=\E_\mu f>c$ admits $x_i\in S$ with $\sum_{i=1}^{k} x_i=t$ such that
\[
 \min_{1\le i\le k} f(x_i)\ge\frac{\alpha-c}{1-c},\qquad
 \mathcal D(1-f(x_1),\ldots,1-f(x_k))\le\frac{B}{1-c}(1-\alpha).
\]
\end{lemma}
\begin{proof}
For $0\le\theta<(\alpha-c)/(1-c)$, set
\[
 g=\frac{(f-\theta)_+}{1-\theta},\qquad
 \E_\mu g\ge\frac{\alpha-\theta}{1-\theta}>c.
\]
By hypothesis and homogeneity there is a representation with
\[
 f(x_i)>\theta\qquad(1\le i\le k),
\]
\[
 \begin{aligned}
 \mathcal D(1-f(x_1),\ldots,1-f(x_k))
 &=(1-\theta)\mathcal D(1-g(x_1),\ldots,1-g(x_k))\\
 &<B(1-\theta).
 \end{aligned}
\]
Let $\theta\uparrow\theta_*=(\alpha-c)/(1-c)$ along a sequence. Some representation recurs infinitely often, whence
\[
 \min_{1\le i\le k} f(x_i)\ge\theta_*,\qquad
 \mathcal D(1-f(x_1),\ldots,1-f(x_k))\le B(1-\theta_*)=\frac{B(1-\alpha)}{1-c}.\qedhere
\]
\end{proof}

We next prove a lemma which allows us to apply the pointwise estimates on product groups.
\begin{lemma}\label{cor:terminal-global}
Fix $k\ge1$ and let $r\ge0$ be an integer. Let $G_0,\ldots,G_r$ be finite abelian groups, $G=G_0\times\cdots\times G_r$, $S_j\subseteq G_j$ nonempty for $0\le j\le r$, and $S=\prod_{j=0}^{r} S_j$ with uniform measure. Fix $0<c<1$, $B>0$, and a positively homogeneous function $\mathcal D:[0,\infty)^k\to[0,\infty)$. Let $K\subseteq\R^k$ be a closed convex cone with $\boldsymbol 1\in\operatorname{int}K$. Assume the following two conditions.
\begin{enumerate}[label=(\arabic*),ref=\thetheorem(\arabic*),leftmargin=*,itemsep=3pt,topsep=3pt]
\item\label{cor:terminal-global:part1} For every $1\le j\le r$, every $t_j\in G_j$, and all zero-mean functions $g_i:S_j\to\R$ $(1\le i\le k)$, there is a representation $\sum_{i=1}^{k} x_i=t_j$ with $x_i\in S_j$ and $(g_1(x_1),\ldots,g_k(x_k))\in K$.
\item\label{cor:terminal-global:part2} For any $k$ functions $f_i:S_0\to[0,1]$ with means $\beta_i=\E_{S_0}f_i$ satisfying $(\beta_1-c,\ldots,\beta_k-c)\in\operatorname{int}K$, for every $t_0\in G_0$ there exist $x_i\in S_0$ with $\sum_{i=1}^k x_i=t_0$, $f_i(x_i)>0$ for all $i$, and $\mathcal D(1-f_1(x_1),\ldots,1-f_k(x_k))<B$.
\end{enumerate}
Then for every $f:S\to[0,1]$ with $\alpha=\E_S f>c$ and every $t\in G$ there are $x_1,\ldots,x_k\in S$ with $\sum_{i=1}^k x_i=t$ and
\[
 \min_{1\le i\le k} f(x_i)\ge\frac{\alpha-c}{1-c},\qquad
 \mathcal D(1-f(x_1),\ldots,1-f(x_k))\le\frac{B}{1-c}(1-\alpha).
\]
\end{lemma}
\begin{proof}
We average over the remaining coordinates as in~\cite[Lemma~4.7]{LaceyEtAl2026}. Initially $f_i=f$ and $\beta_i=\alpha$ for $1\le i\le k$, so $(\beta_1-c,\ldots,\beta_k-c)=(\alpha-c)\boldsymbol 1\in\operatorname{int}K$. For $j=r,\ldots,1$, write the domain of the restricted functions as $S_j\times T$, where $T=\prod_{\ell=0}^{j-1}S_\ell$. For $i\in[k]$ and $x\in S_j$ put
\[
 f_i'(x)=\E_{y\in T}f_i(x,y),\qquad
 \beta_i=\E_{x\in S_j}f_i'(x),\qquad g_i(x)=f_i'(x)-\beta_i.
\]
By (1), choose $x_1,\ldots,x_k\in S_j$ with $\sum_{i=1}^k x_i=t_j$ and $(g_1(x_1),\ldots,g_k(x_k))\in K$. The restrictions $f_i(x_i,\cdot)$ have means $\beta_i'=f_i'(x_i)$, whence
\[
 (\beta_1'-c,\ldots,\beta_k'-c)
 =(\beta_1-c,\ldots,\beta_k-c)+(g_1(x_1),\ldots,g_k(x_k))
 \in\operatorname{int}K+K\subseteq\operatorname{int}K.
\]
Continue with these restrictions until only $S_0$ remains. By (2) choose the last coordinates. Combining the coordinates gives a representation of $t$ in $G$ with all $f(x_i)>0$ and $\mathcal D(1-f(x_1),\ldots,1-f(x_k))<B$. This holds for every $f$ of mean greater than $c$, so Lemma~\ref{lem:affine-cutoff} gives the conclusion.
\end{proof}

We apply this lemma with $K=K_\kappa$ from Section~\ref{sec:ranktransport}, for which $\boldsymbol 1\in\operatorname{int}K_\kappa$.

We also need a distribution on representations with the summands in prescribed cosets. Let $k\ge2$ and let $H$ be a subgroup of a finite abelian group $G$. Suppose the fibres are $a_i+H$, $t\in\sum_{i=1}^{k} a_i+H$, and the first two conditional measures are uniform on their respective cosets. Choose independent random variables $Y_3,\ldots,Y_k$ with their prescribed distributions and put $Z=\sum_{i=3}^kY_i$. Independently take $Y_1$ uniform on $a_1+H$ and put $Y_2=t-Z-Y_1$. Then $\sum_{i=1}^k Y_i=t$ and $t-Z-(a_1+H)=a_2+H$. For $y\in a_2+H$,
\[
 \Pr(Y_2=y\mid Z)=\Pr(Y_1=t-Z-y\mid Z)=|H|^{-1}.
\]
Thus $Y_2$ has the required uniform marginal and the other marginals are unchanged.

\section{Mean estimates on quadratic residues}\label{sec:mean}
\subsection{Reduced quadratic residues}
We first estimate $\Pi_q$ on the reduced quadratic residues.
\Needspace{4\baselineskip}
\begin{theorem}\label{thm:three-squares}
\leavevmode
\begin{enumerate}[label=(\arabic*),ref=\thetheorem(\arabic*),leftmargin=*,itemsep=3pt,topsep=3pt]
\item\label{thm:three-squares:part1} Let $q\ge1$ and $f_1,f_2,f_3:R_q^\times\to[0,\infty)$. Then
\[
 \Pi_q(f_1,f_2,f_3)\ge C_q\prod_{i=1}^3\|f_i\|_{L^{1/2}(R_q^\times)}^{1/3},\qquad
 C_q=\frac{|3R_q^\times|}{q}=\frac{\gamma_q}{(q,24)},
\]
where $\gamma_q=4/5$ if $5\mid q$ and $1$ otherwise.
\item\label{thm:three-squares:part2} For squarefree $Q$ with $(Q,6)=1$ and $f:R_Q^\times\to[0,\infty)$,
\[
 \Pi_Q^3(f)\ge\gamma_Q\|f\|_{L^{1/2}(R_Q^\times)}.
\]
\end{enumerate}
\end{theorem}
\begin{optimalnote}
The functions $f_i=\one_{R_q^\times}$ attain $C_q$. At $q=5$ singleton indicators show that the exponent $1/2$ cannot be increased.
\end{optimalnote}
\begin{proof}
The assertion is trivial if $q\in\{1,2,3,4,8\}$, since $R_q^\times$ consists of just one element. For $p\ge5$ prime put $m=(p-1)/2$, $M=3m-2$. Then
\[
 m^2-M=(m-1)(m-2)\ge0,\qquad
 s_3(m)=\frac{\log m}{\log M}\ge\frac12,\qquad
 \min\Bigl(1,\frac{M}{p}\Bigr)=\gamma_p.
\]
By Proposition~\ref{thm:cyclic-GR} and monotonicity of the norms, we obtain the required estimate modulo $p$.

Let $d=2^{\min(v_2(q),3)}\prod_{p\mid q,\ p>2}p$ and let $\pi:\Z_q\to\Z_d$ be reduction. Apply~\eqref{eq:root-flat-lift} with $s=0$, $h=1$ at odd primes and $h=3$ at $2$ when $8\mid q$. By the Chinese remainder theorem,
\[
 R_q^\times=\pi^{-1}(R_d^\times),\qquad
 |\pi^{-1}(a)|=\frac{q}{d}\quad(a\in R_d^\times).
\]
Thus both the marginal and the conditional measures are uniform.

Put $v_i=f_i^{1/3}$ and $V_i=C_{\pi,3/2}v_i$. For each representation with $a_i\in R_d^\times$, apply Lemma~\ref{lem:group-holder} on the kernel with all exponents equal to $3/2$. For any other tuple the product of the conditional norms vanishes. Hence~\eqref{eq:conditional-average} gives
\[
 \Pi_q(\boldsymbol f)\ge\Pi_d(V_1^3,V_2^3,V_3^3),\qquad
 \|V_i\|_{L^{3/2}(R_d^\times)}=\|f_i\|_{L^{1/2}(R_q^\times)}^{1/3}.
\]
By Lemma~\ref{lem:general-crt-tensor} the factors of $d$ contribute $\gamma_p$ for $p\ge5$ and the reciprocal of the modulus at $2$ and $3$. Their product is $\gamma_q/(q,24)$.

Lift two summands arbitrarily and take the third by subtraction. Thus
\[
 3R_q^\times=\pi^{-1}(3R_d^\times),\qquad
 3R_p^\times=\begin{cases}
 \Z_p & (p\ge7)\quad\text{by Lemma~\ref{lem:cauchy-davenport}},\\
 \{1,2,3,4\} & (p=5).
 \end{cases}
\]
Counting by the Chinese remainder theorem gives the assertion.
\end{proof}

\subsection{Quadratic residues with the root measure}\label{sec:root-measure}
We now use the root measure $\mu_q$. By Lemma~\ref{lem:general-crt-tensor} it suffices to prove for $q=p^\ell$ and $u_1,u_2,u_3:R_q\to[0,\infty)$ that
\begin{equation}\label{eq:root-goal}
 \Pi_q(u_1,u_2,u_3)
 \ge C\prod_{i=1}^3\|u_i\|_{L^{1/2}(\mu_q)}^{1/3}.
\end{equation}

Let $q=p^\ell$, $\ell\ge1$, and put
\[
 q'=p^{\max(\ell-2,0)},\qquad H=p^2\Z_q,\qquad
 d=[\Z_q:H]=p^{\min(\ell,2)}.
\]
The squares of nonunits lie in $H$ and have total root mass $1/p$. If $\ell\ge2$, \eqref{eq:root-scale} gives
\begin{equation}\label{eq:root-recursion}
 N_{p^\ell}(p^2s)=pN_{p^{\ell-2}}(s),\qquad
 \mu_{p^\ell}(p^2s)=p^{-1}\mu_{p^{\ell-2}}(s).
\end{equation}
For $\ell=1$ the only square of a nonunit is zero, again of mass $1/p$. Thus, under $H\simeq\Z_{q'}$, the normalized nonunit measure is $\mu_{q'}$.

Two unit fibres suffice for Lemma~\ref{lem:group-holder}, using exponent $2$ on each. With one unit fibre we use the $L^{3/2}$ norm on that fibre. For the other two functions, say $g$ and $h$, we use the $L^3$ norm of the function $t\mapsto\max_{x+y=t}g(x)h(y)$. The following estimate will be used to bound this norm.
\begin{lemma}\label{lem:energy}
Put $E_q=q\sum_{t\bmod q}(\mu_q*\mu_q)(t)^2$. Then $E_1=1$, and for $\ell\ge1$,
\[
 E_{p^\ell}\le e_p,\qquad e_2=2,\quad e_p=1+\frac{1}{p}\quad(p\text{ odd prime}).
\]
\end{lemma}
\begin{proof}
By Parseval,
\[
 E_q=\sum_{a\bmod q}|S_q(a)|^4,\qquad
 S_q(a)=\frac{1}{q}\sum_{x\bmod q}e\Bigl(\frac{ax^2}{q}\Bigr).
\]
Differencing once gives
\[
 |S_q(a)|^2=\frac{1}{q}\sum_{\substack{h\bmod q\\q\mid 2ah}}e\Bigl(\frac{ah^2}{q}\Bigr).
\]
Thus if $q=p^j$ and $p\nmid a$, then $|S_q(a)|^2\le\gcd(2,p^j)/p^j$. Grouping $a/q$ by its reduced denominator, for odd $p$ we obtain
\[
 E_{p^\ell}\le1+\sum_{j=1}^\infty\frac{\varphi(p^j)}{p^{2j}}=1+\frac{1}{p}.
\]
For $p=2$ use $S_2(1)=0$ to obtain $E_{2^\ell}\le1+4\sum_{j=2}^\infty\varphi(2^j)/2^{2j}=2$.
\end{proof}

Fix $r=3/2$. For $v_i=u_i^{1/3}$ we have
\[
 \|v_i\|_{L^r(\mu)}=\|u_i\|_{L^{1/2}(\mu)}^{1/3}.
\]

Let $K$ be a finite abelian group. Suppose the functions supported on unit fibres are measured with respect to uniform probability measures on cosets of $H\le K$, and the functions on nonunit fibres with respect to a probability measure $\nu$ on a subgroup $L\le K$. Write $\mu_i$ for the conditional probability measure of the $i$th function. Put
\[
 d_1=[K:H],\qquad d_0=[K:L],\qquad E=|L|\sum_{t\in L}(\nu*\nu)(t)^2.
\]
Suppose the ternary norm estimate on $L$ has coefficient $c$. When exactly $j$ functions are supported on unit fibres, $\mathcal M_K(\boldsymbol v)$ is bounded below by the product of the three conditional $L^r$ norms times the coefficient in the following table:
\begin{equation}\label{eq:root-branch-common}
 \begin{array}{c|ccc}
 j&0&1&2,3\\\hline
 \text{coefficient}&\frac{c}{d_0}&d_1^{-2/3}(d_0 E)^{-1/3}&\frac{1}{d_1}
 \end{array}
\end{equation}

Write $A_i=\|v_i\|_{L^r(\mu_i)}$ for the conditional norms; for the three functions denoted by $v,g,h$ we write $A_v,A_g,A_h$ for the same quantities. When $j=0$ all three functions are supported on $L$, so their product vanishes for every representation of $t\notin L$. Hence
\[
 \mathcal M_K(\boldsymbol v)=\frac{|L|}{|K|}\mathcal M_L(\boldsymbol v)\ge\frac{c}{d_0}\prod_{i=1}^{3} A_i.
\]
Write $I\subseteq[3]$ for the indices of unit fibres. When $j=2,3$, fix points at which the functions on nonunit fibres attain their maxima. On the translate of the sum of the unit cosets apply Lemma~\ref{lem:group-holder} with exponent $2$ for each function on a unit fibre. Since $j/2\ge1$,
\[
 \mathcal M_K(\boldsymbol v)\ge\frac{1}{d_1}\prod_{i\in I}\|v_i\|_{L^2(\mu_i)}
 \prod_{i\in[3]\setminus I}\|v_i\|_{L^\infty(\mu_i)}
 \ge\frac{1}{d_1}\prod_{i=1}^{3} A_i.
\]
For $j=1$ let $v$ be the function on the units and $g,h$ the other two. For $t,y,z\in K$ put $V(t)=\max_{y+z=t}g(y)h(z)$. Since $2r=3$, Cauchy--Schwarz gives
\begin{align*}
 (A_gA_h)^r&\le\sum_{t\in K}(\nu*\nu)(t)V(t)^r\\
 &\le\left(\frac E{|L|}\right)^{1/2}
       \left(|K|\E_{t\in K}V(t)^3\right)^{1/2}
 =(d_0E)^{1/2}\|V\|_{L^3(K)}^r.
\end{align*}
By Lemma~\ref{lem:group-holder} with exponents $3/2,3$,
\begin{align*}
 \mathcal M_K(v,g,h)=\mathcal M_K(v,V)
 &\ge d_1^{-2/3}A_v\|V\|_{L^3(K)}\\
 &\ge d_1^{-2/3}(d_0E)^{-1/3}A_vA_gA_h.
\end{align*}

For a function on a unit fibre put
\[
 \lambda_i=\frac{\|v_i\|_{L^2(\mu_i)}}{\|v_i\|_{L^r(\mu_i)}}\ge1
\]
and set it to $1$ when the norm is zero. For $j\ge2$ the last coefficient in the table can be multiplied by $\prod_{i\in I}\lambda_i$. For $j=1$, fix points at which the other two functions attain their maxima and use
\[
 \|v_i\|_{L^r(\mu_i)}
 \le\|v_i\|_{L^1(\mu_i)}^{1/3}\|v_i\|_{L^2(\mu_i)}^{2/3}
\]
to get the alternative coefficient $d_1^{-1}\lambda_i^{-2}$. If the unit and nonunit parts of the measure have masses $\tau$ and $1-\tau$ in the original measure, multiply each coefficient by $\tau^{-2j/3}(1-\tau)^{-2(3-j)/3}$ to express the estimate in the original norms.

\subsubsection{\texorpdfstring{$q=2^\ell$ and $q=3^\ell$}{q = 2^l and q = 3^l}}
\begin{lemma}\label{lem:root-two-three}
Let $\ell\ge1$. Then \eqref{eq:root-goal} holds with the following constants.
\begin{enumerate}[label=(\arabic*),ref=\thetheorem(\arabic*),leftmargin=*,itemsep=3pt,topsep=3pt]
\item\label{lem:root-two-three:part1} $C=1/2$ for $q=2^\ell$.
\item\label{lem:root-two-three:part2} $C=3/4$ for $q=3^\ell$.
\end{enumerate}
\end{lemma}
\begin{optimalnote}
For $f_i=\one_{\{1\}}$ the masses modulo $8$ and $3$ are $1/2$ and $2/3$, respectively, and the sumset is a singleton. The constants $2^2/8=1/2$ and $3^2/(3\cdot2^2)=3/4$ are therefore sharp.
\end{optimalnote}
\begin{proof}
If one norm vanishes, the inequality is immediate. Otherwise normalize all $\|u_i\|_{L^{1/2}(\mu_q)}$ to one and put
\[
 a_i=\int_{R_q^\times}\sqrt{u_i}\,d\mu_q,\qquad b_i=1-a_i.
\]
Then $a_i^{2/3}$ and $b_i^{2/3}$ are the $L^{3/2}(\mu_q)$ norms of $v_i=u_i^{1/3}$ restricted to the unit and nonunit parts. Relabel the functions so that $a_1\ge a_2\ge a_3$, and write
\[
 X_j=\left(\prod_{i=1}^{j}a_i\prod_{i=j+1}^{3}b_i\right)^{2/3}
 \quad(0\le j\le3),\qquad \Phi=\Pi_q(\boldsymbol u).
\]
Since $a_i b_k\ge a_k b_i$ for $i<k$, $X_j$ is the largest norm product with $j$ unit summands. Apply the counting form of~\eqref{eq:GR-unequal} to $(b_i^{2/3},a_i^{2/3})$, with $M=4$ and $r_i=3/2$. This gives
\[
 \sum_{j=0}^3 X_j\ge\prod_{i=1}^3(a_i+b_i)^{2/3}=1.
\]
For $a_i b_i>0$ the ratios $X_j/X_{j-1}=(a_j/b_j)^{2/3}$ decrease. Thus $X_1,X_2\ge\min(X_0,X_3)$, also by continuity at the endpoints. Since $2(2^{2/3}-1)>1$,
\[
 \max(X_0,X_3)+2^{2/3}(X_1+X_2)\ge\sum_{j=0}^3 X_j\ge1.
\]

Modulo $1$ the coefficient is one. For $q=2$, the root measure is uniform and Lemma~\ref{lem:group-holder} applies. For $q=4$ the residues $0,1$ have mass $1/2$ each. A sum with $j$ unit summands is $j$ modulo $4$, and the product of the three point values divided by four is the product of the restricted norms. Thus $\Phi=\sum_{j=0}^3 X_j$.

It remains to consider $p=2$ with $\ell\ge3$, or $p=3$ with $\ell\ge1$. In \eqref{eq:root-branch-common} use $K=\Z_q$, $L=p^2\Z_q$, and $H=8\Z_q$ at $2$ or $H=3\Z_q$ at $3$. The unit measure is uniform on $1+H$ by \eqref{eq:root-flat-lift}, with $h=3$ at two and $h=1$ at $3$. The nonunit measure is the root measure at $p^{\max(\ell-2,0)}$ by \eqref{eq:root-recursion} and its modulus-one case. Thus the ternary estimate on $L$ holds by strong induction. Lemma~\ref{lem:energy} and the conversion factor $\tau^{-2j/3}(1-\tau)^{-2(3-j)/3}$ give the following coefficient bounds in the original measure, according to the number of unit summands:
\[
\begin{array}{c|cccc|cccc}
 p&d_1&d_0\le& E\le&\tau&j=0&j=1&j=2&j=3\\\hline
 2&8&4&2&\frac{1}{2}&\frac{1}{2}&\frac{1}{2}&\frac{1}{2}&\frac{1}{2}\\
 3&3&9&\frac{4}{3}&\frac{2}{3}&\frac{3}{4}&\frac{3}{2^{4/3}}&\frac{3}{2^{4/3}}&\frac{3}{4}
\end{array}
\]
The sum is congruent to $j$ modulo $4$ for $p=2$ and modulo $3$ for $p=3$. Only in the latter case do two bounds overlap, namely those for $j=0,3$. Hence
\[
 \Phi\ge\frac{1}{2}\sum_{j=0}^{3} X_j\quad(p=2),\qquad
 \Phi\ge\frac{3}{4}\bigl(\max(X_0,X_3)+2^{2/3}(X_1+X_2)\bigr)\quad(p=3).\qedhere
\]
\end{proof}

\subsubsection{\texorpdfstring{$q=p^\ell$, $p\ge5$}{q = p^l, p >= 5}}
For $p\ge5$ representations with different numbers of unit summands need not give disjoint sets of target classes. For example, $R_7^\times=\{1,2,4\}$ and $R_7^\times+R_7^\times=U_7$. We therefore apply \eqref{eq:conditional-average} with the coefficients in \eqref{eq:root-branch-common} to reduce the estimate to $R_p$.
\begin{lemma}\label{lem:root-fibre-sharp}
Let $p\ge5$ be prime and $q=p^\ell$ with $\ell\ge1$. Suppose \eqref{eq:root-goal} holds at modulus $p^{\max(\ell-2,0)}$ with $C=1$. For $v_i:R_q\to[0,\infty)$ $(1\le i\le3)$ put
\[
 F_i(a)=\left(\frac{1}{\mu_p(a)}\sum_{\substack{s\in R_q\\s\equiv a\,(p)}}\mu_q(s)v_i(s)^r\right)^{1/r},\qquad r=\frac{3}{2},
\]
for $a\in R_p$. Then $\|F_i\|_{L^r(\mu_p)}=\|v_i\|_{L^r(\mu_q)}$. The following estimates hold.
\begin{enumerate}[label=(\arabic*),ref=\thetheorem(\arabic*),leftmargin=*,itemsep=3pt,topsep=3pt]
\item\label{lem:root-fibre-sharp:part1} We have
\begin{equation}\label{eq:sharp-fibre-model}
 \begin{aligned}
 \mathcal M_{\Z_q}(v_1,v_2,v_3)&\ge T_p(\boldsymbol F):=\frac{1}{p}\sum_{t\in\Z_p}\max_{\substack{a_1+a_2+a_3=t\\a_i\in R_p}}w_j\prod_{i=1}^{3} F_i(a_i),\\
 (w_0,w_1,w_2,w_3)&=(\frac{1}{p},(p+1)^{-1/3},1,1),
 \end{aligned}
\end{equation}
where $j=|\{i\in[3]:a_i\ne0\}|$.
\item\label{lem:root-fibre-sharp:part2} For $a\in R_p$, write $\mu_q(\cdot\mid a)$ for the conditional measure on $\{s\in R_q:s\equiv a\pmod p\}$, namely $\mu_q(s)/\mu_p(a)$ on this set and zero elsewhere. For $1\le i\le3$ and $a\in R_p^\times$ put
\[
 \lambda_i(a)=\frac{\|v_i\|_{L^2(\mu_q(\cdot\mid a))}}{F_i(a)}\ge1,
\]
with $\lambda_i(a)=1$ when $F_i(a)=0$. Write $\lambda$ for the family of these numbers. Then \eqref{eq:sharp-fibre-model} remains valid with $T_p$ replaced by $T_p^\sharp$, obtained by replacing $w_j$ by
\begin{equation}\label{eq:sharp-fibre-weights}
 w^\sharp(\boldsymbol a)=\begin{cases}
 \frac{1}{p},&j=0,\\
 \max\{(p+1)^{-1/3},\lambda_i(a_i)^{-2}\},&j=1,\ a_i\ne0,\\
 \prod_{i\in[3]:a_i\ne0}\lambda_i(a_i),&j\ge2.
 \end{cases}
\end{equation}
\end{enumerate}
\end{lemma}
\begin{proof}
Reduction $\pi:\Z_q\to\Z_p$ gives $\pi_*\mu_q=\mu_p$, so $F_i=C_{\pi,r}v_i$ and the norm identity follows. Put $K=p\Z_q$, $L=p^2\Z_q$ and $h=\max(\ell-2,0)$. By~\eqref{eq:root-flat-lift} and~\eqref{eq:root-recursion},
\[
 \mu_q(\cdot\mid a)=
 \begin{cases}
 \text{uniform measure on }a+K,&a\in R_p^\times,\\
 (s\mapsto p^2s)_*\mu_{p^h},&a=0.
 \end{cases}
\]

The second measure is supported on $L$ and is $\delta_0$ for $\ell\le2$. The induction hypothesis on $L$ and Lemma~\ref{lem:energy} allow us to take
\[
 H=K,\quad c=d_1=1,\quad d_0=[K:L]\le p,\quad
 d_0E\le p\Bigl(1+\frac{1}{p}\Bigr)=p+1.
\]
Equation~\eqref{eq:root-branch-common} gives $w_j$. For $w^\sharp$ retain the norm ratios for $j\ge2$ and take the larger bound for $j=1$. Both assertions follow from~\eqref{eq:conditional-average}.
\end{proof}

\subsubsection{\texorpdfstring{$q=p$, $p\ge5$}{q = p, p >= 5}}
\begin{lemma}\label{lem:root-local}
Let $p\ge5$ be prime, $F_1,F_2,F_3:R_p\to[0,\infty)$ and $r=3/2$. Then the following hold.
\begin{enumerate}[label=(\arabic*),ref=\thetheorem(\arabic*),leftmargin=*,itemsep=3pt,topsep=3pt]
\item\label{lem:root-large-sharp} If $p\ge11$, then
\[
 T_p(\boldsymbol F)\ge\prod_{i=1}^3\|F_i\|_{L^r(\mu_p)}.
\]
\item\label{lem:root-small-sharp} At $p=5$, for all $\lambda_i(a)\ge1$ ($i\in[3]$, $a\in R_5^\times$),
\[
 T_5^\sharp(\boldsymbol F,\lambda)\ge\prod_{i=1}^3\|F_i\|_{L^r(\mu_5)}.
\]
At $p=7$,
\[
 T_7(\boldsymbol F)\ge\prod_{i=1}^3\|F_i\|_{L^r(\mu_7)}.
\]
\end{enumerate}
\end{lemma}
\begin{proof}
\emph{(1).} If any function vanishes identically, the inequality is immediate. Suppose otherwise. Normalize $\|F_i\|_{L^{3/2}(\mu_p)}=1$ and arrange the zero-class masses $p^{-1}F_i(0)^{3/2}$ in decreasing order $x\ge y\ge z$. Write $m=(p-1)/2$, $\Phi=T_p(\boldsymbol F)$ and $a=(p/(p-1))^3$.

We first restrict the functions to three choices of domains. On $(R_p^\times)^3$ apply Theorem~\ref{thm:three-squares} to $F_i^3\one_{R_p^\times}$, and on $\{0\}\times(R_p^\times)^2$ apply~\eqref{eq:cyclic-GR-unequal} with $n_1=n_2=m$. On $\{0\}^2\times R_p$ the zero- and one-unit contributions have disjoint supports, so we add them, using $\|\cdot\|_{\ell^1}\ge\|\cdot\|_{\ell^{3/2}}$ on the units. Thus, respectively,
\begin{align*}
 \Phi^{3/2}&\ge a(1-x)(1-y)(1-z),\\
 \Phi&\ge B_p[x(1-y)(1-z)]^{2/3},\\
 \Phi&\ge (xy)^{2/3}\bigl[z^{2/3}+D_p(1-z)^{2/3}\bigr],
\end{align*}
where
\[
 B_p=\min\left(\frac{p}{2^{4/3}},\frac{p(p-2)}{(p-1)^{4/3}}\right)>4,\qquad D_p=\left(\frac{p^3}{4(p+1)}\right)^{1/3}>3.
\]
Indeed $p^3>1024$, $(p-2)/p^{1/3}\ge9/11^{1/3}>4$ and $p^3>108(p+1)$. To see the two choices in $B_p$, put $M=2m-1=p-2$ and $\sigma=2\log m/\log M$. For $G=F_2|_{R_p^\times}$, monotonicity of counting and probability norms gives, respectively,
\[
 \begin{cases}
 \|G\|_{\ell^\sigma}\ge\|G\|_{\ell^{3/2}}=\left(\frac{p(1-y)}{2}\right)^{2/3},&\sigma\le\frac{3}{2},\\
 \|G\|_{L^\sigma}\ge\|G\|_{L^{3/2}}=\left(\frac{p(1-y)}{p-1}\right)^{2/3},&\sigma>\frac{3}{2}.
 \end{cases}
\]
For $F_3$ replace $y$ by $z$. The factors are $1/p$ in the counting form and $M/p$ in the probability form of~\eqref{eq:cyclic-GR-unequal}.

At $p=11$ and $x=y=z=1/10$, none of the three bounds gives $\Phi\ge1$, since
\[
 \left(\frac{99}{100}\right)^3<1,\qquad
 B_{11}\left(\frac{81}{1000}\right)^{2/3}<1,\qquad
 (1+D_{11})\left(\frac{1}{100}\right)^{2/3}<1.
\]
To include both zero and unit classes, retain zero and the two largest unit values of the first function, and all $m$ unit positions of the other two. The lengths $3,m,m$ give $M=p$.
In \eqref{eq:cyclic-GR-unequal}, with $(n_1,n_2,n_3)=(3,m,m)$, the conditions that the three exponents be at least $3/2$ are equivalent to
\[
 3^{2m}\ge(2m+1)^3,\qquad m^{4m}\ge(2m+1)^{3(m-1)}.
\]
The first follows from $2^m\ge2m+1$ and $3^{2/3}>2$. For the second, use
\[
 \begin{aligned}
  2m+1&\le m^{3/2} &&(5\le m\le9),\\
  2m+1&\le m^{4/3} &&(m\ge10).
 \end{aligned}
\]
The first of these follows from $2+1/m\le11/5<\sqrt5$, and the second from $(2+1/m)^3\le(21/10)^3<10$. All selected representations have weight one. The sum of the $3/2$ powers of the two largest values of the first function on the reduced quadratic residues is at least $p(1-x)/m$. Hence
\[
 \Phi^{3/2}\ge\frac{1}{3}a(2+(p-3)x)(1-y)(1-z).
\]

If $y\le1/2$, combining these estimates yields
\[
 \Phi^{3/2}\ge\max(1-x,\frac{1}{2})^2
 \max\left\{a(1-x),\frac{1}{3}a(2+(p-3)x),8x\right\}.
\]
For $0\le x\le1/2$, convexity of $(1-x)^{-2}$ reduces
\[
 (1-x)^{-2}\le
 \begin{cases}
 a(1-x),&0\le x\le\frac{1}{p},\\
 \frac{a(2+(p-3)x)}{3},&\frac{1}{p}\le x\le\frac{1}{5},\\
 8x,&\frac{1}{5}\le x\le\frac{1}{2}
 \end{cases}
\]
to the endpoints. At $0$ use $a>1$. At $1/p$, both expressions equal $a(1-1/p)=(1-1/p)^{-2}$; at $1/2$, $8x=4$. At $1/5$ we need $25/16\le\min\{a(p+7)/15,8/5\}$. For $p=11$ and $13$ the first expression equals $3993/2500$ and $2197/1296$, respectively, both greater than $25/16$. For $p\ge17$ use $(p+7)/15\ge8/5>25/16$. For $x\ge1/2$ use $8x\ge4$.

If $y>1/2$, the zero- and one-unit terms give
\[
 \Phi\ge\max(z,\frac{1}{2})^{4/3}\bigl[z^{2/3}+3(1-z)^{2/3}\bigr].
\]
The expression in brackets is concave, whereas $\max(z,1/2)^{-4/3}$ is convex on each of $[0,1/2]$ and $[1/2,1]$. At $z=0$ the comparison is $3>2^{4/3}$, and at $z=1/2,1$ it is an equality. Hence $\Phi\ge1$.

\emph{(2).} At $p=5$ the weights $w_j$ of~\eqref{eq:sharp-fibre-model} do not give the required norm inequality. Take all three functions equal to $F(0)=1+\varepsilon$, $F(1)=F(4)=1$. The two-unit sums are $0,2,3$ and the three-unit sums are $1,2,3,4$. For sufficiently small $\varepsilon>0$ the terms with at most one unit summand have value less than one. Thus
\begin{align*}
 T_5(F,F,F)&=1+\frac{3}{5}\varepsilon,\\
 \|F\|_{L^{3/2}(\mu_5)}^3&=\left(\frac{4+(1+\varepsilon)^{3/2}}{5}\right)^2
 =1+\frac{3}{5}\varepsilon+\frac{6}{25}\varepsilon^2+O(\varepsilon^3).
\end{align*}
We use the strengthened weights \eqref{eq:sharp-fibre-weights} at $5$ and the original weights at $7$.

The remaining argument is given in Appendix~\ref{sec:root-numerical}.
\end{proof}

\subsubsection{\texorpdfstring{General $q$}{General q}}
We now use the estimates for prime powers to prove the mean inequality for general $q$.
\Needspace{6\baselineskip}
\begin{theorem}\label{thm:root-all}
\leavevmode
\begin{enumerate}[label=(\arabic*),ref=\thetheorem(\arabic*),leftmargin=*,itemsep=3pt,topsep=3pt]
\item\label{thm:prime-powers} Let $p$ be prime and $\ell\ge1$. Then \eqref{eq:root-goal} holds for $q=p^\ell$ with $C=c_p$, where
\[
 c_p=\begin{cases}\frac{1}{2},&p=2,\\\frac{3}{4},&p=3,\\1,&p\ge5.\end{cases}
\]
\item\label{thm:general-root} Let $q\ge1$ and $f:R_q\to[0,\infty)$. Then
\[
 \Sigma_q^3(f)\ge\Pi_q^3(f)\ge\frac{3}{8}\|f\|_{L^{1/2}(\mu_q)}.
\]
\end{enumerate}
\end{theorem}
\begin{optimalnote}
The constants in (1) are sharp uniformly in the powers of each prime: take $f_i=\one_{R_{p^\ell}}$ for $p\ge5$, and use the examples following Lemma~\ref{lem:root-two-three} for $p=2,3$. In (2), take $q=24$ and $f=\one_{\{1\}}$. Since $\mu_{24}(1)=1/3$ and the sumset is $\{3\}$, the ratio for both functionals is $3^2/24=3/8$.
\end{optimalnote}

\begin{proof}
\emph{(1).} Lemma~\ref{lem:root-two-three} gives the result for $p=2,3$. For $p\ge5$ induct on $\ell$, starting at modulus one. Since $\max(\ell-2,0)<\ell$, Lemma~\ref{lem:root-fibre-sharp} applies. With $r=3/2$ and $v_i=u_i^{1/3}$, Lemma~\ref{lem:root-local} gives
\[
 \mathcal M_{\Z_q}(\boldsymbol v)\ge
 \begin{cases}
 T_5^\sharp(\boldsymbol F,\lambda),&p=5,\\
 T_p(\boldsymbol F),&p\ge7
 \end{cases}
 \ \ge\prod_{i=1}^3 \|F_i\|_{L^r(\mu_p)}
 =\prod_{i=1}^3 \|v_i\|_{L^r(\mu_q)}.
\]

\emph{(2).} Write $q=\prod_{p^\ell\parallel q}p^\ell$. By the Chinese remainder theorem, $\mu_q$ is the product of the root measures on these factors. Part (1) gives the inequality on each factor for three separate functions with the same exponent $3/2$ on $v_i=u_i^{1/3}$. Lemma~\ref{lem:general-crt-tensor} therefore gives coefficient $\prod_{p\mid q}c_p\ge3/8$, since the factors at $2,3$ are $1/2,3/4$ and the others are one. The empty product is one. Take all three functions equal and apply the arithmetic--geometric mean inequality.
\end{proof}

\section{Pointwise selection on quadratic residues}\label{sec:pointwise}
In this section we prove the pointwise estimates for five squares. We first consider reduced quadratic residues and then use the root measure for ordinary squares.
\subsection{Five reduced quadratic residues}\label{app:terminal}
In the proof of Lemma~\ref{cor:terminal-global}, write $\beta_i$ for the mean of the $i$th function after some coordinates have been fixed, and $\beta_i'$ for its mean after one further coordinate $x_i$ has been fixed. Thus $g_i(x_i)=\beta_i'-\beta_i$. For three primes the condition in~\cite[Propositions~3.1 and~3.2]{Shao2014} takes the form
\[
 \beta_1\beta_2+\beta_2\beta_3+\beta_3\beta_1
 >\frac{5}{8}(\beta_1+\beta_2+\beta_3).
\]
Indeed, on the eight units modulo $15$ the sums in~\cite{Shao2014} are $F_i=8\beta_i$, so dividing (16) of that paper by $8^2$ gives this inequality. For five prime squares the induction in~\cite[Lemmas~4.5, 4.7 and~5.4]{LaceyEtAl2026} preserves $\sum_{i=1}^5 \beta_i>4$ at primes $p\ge7$. At $5$ the same condition yields five positive values with sum exceeding $17/5$.

At density $3/4$ the initial sum is $15/4<4$. We take $c<3/4$ and require
\[
 \sum_{i=1}^5\lambda_i(\beta_i-c)>0
 \qquad(\boldsymbol\lambda\in\{1,\kappa\}^5).
\]
Minimizing over $\boldsymbol\lambda$ gives $\sum_{i=1}^5 h_\kappa(\beta_i-c)>0$. At each step we seek a representation for which all these linear forms are nondecreasing. The required condition is
\[
 \sum_{i=1}^5 \lambda_i(\beta_i'-c)-\sum_{i=1}^5 \lambda_i(\beta_i-c)
 =\sum_{i=1}^5 \lambda_i g_i(x_i)\ge0.
\]
Modulo $5$, the sum of two singleton subsets of $R_5^\times$ and three copies of $R_5^\times$ has at most four elements. The five means are $1/2,1/2,1,1,1$. Pulling these sets back from $R_5^\times$ to $R_{35}^\times$ preserves the means and leaves a target uncovered. Thus for $1/2<c<1$ condition (2) of Lemma~\ref{cor:terminal-global} requires
\[
 3(1-c)-2\kappa(c-\frac{1}{2})\le0,
 \qquad c\ge\frac{3+\kappa}{3+2\kappa}.
\]

To apply Lemma~\ref{lem:weightedtrim} at density $3/4$ after the truncation in Lemma~\ref{lem:affine-cutoff}, we require a lower bound greater than $1/21$ on the selected values. With the obstruction at $5$ this gives
\[
 \frac{3-4c}{4(1-c)}>\frac1{21},\qquad
 \frac{3+\kappa}{3+2\kappa}\le c<\frac{59}{80},
 \qquad \kappa>\frac{63}{38}.
\]
The lower bound for $\Pr(J_i\le r)$ in Lemma~\ref{lem:weightedselection} increases with $\kappa$. The covering argument below establishes the required probability inequalities for $\kappa=5/3$. We take the least admissible $c$ and apply the estimate modulo $35$ in Lemma~\ref{lem:terminal-small}. Thus
\[
 c=\frac{3+\kappa}{3+2\kappa}=\frac{14}{19},\qquad
 \frac{3-4c}{4(1-c)}=\frac1{20}>\frac1{21}.
\]

To determine the constant in the bound for $\sum_{i=1}^5(1-f(x_i))$, take $f(1)=1$, $f(4)=2\alpha-1$ modulo $5$, with $1/2<\alpha<1$. For target $2$, the number $j$ of entries equal to $4$ satisfies $5+3j\equiv2\pmod5$, so $j=4$. Thus for $w\ge0$ and $d_i=1-f(x_i)$ any uniform bound must satisfy
\[
 8(1-\alpha)=\sum_{i=1}^{5}d_i+w\min_{1\le i\le 5} d_i\le C(1-\alpha),
 \qquad C\ge8.
\]
The bound with $C=8$ gives
\[
 \sum_{i=1}^{5} f(x_i)+w\max_{1\le i\le 5} f(x_i)\ge8\alpha-3+w.
\]
With the weight $w=3/2$ in Lemma~\ref{lem:weightedtrim}, the bound at $\alpha=3/4$ is $9/2>94/21$. To obtain the coefficient $8$ in the bound for $\sum_{i=1}^5 d_i+(3/2)\min_{1\le i\le5}d_i$ after applying Lemma~\ref{lem:affine-cutoff}, take $B=8(1-c)=40/19$.
\subsubsection{\texorpdfstring{$p\ge11$}{p >= 11}}
For condition (1) of Lemma~\ref{cor:terminal-global}, we construct random tuples $\boldsymbol J\in\mathcal C_5(R_p^\times)$ satisfying the probability inequalities in Lemma~\ref{lem:weightedselection}.
\begin{lemma}\label{lem:quantile-rank}
Let $n\ge1$, $k\ge2$ be integers and $\kappa\ge1$. Put $\mathcal Q_\kappa(u)=u/(\kappa-(\kappa-1)u)$ for $0\le u\le1$. Take $U$ uniform on $(0,1/k)$ and put
\[
 U_i=U+\frac{i-1}{k}\ (1\le i<k),\qquad U_k=1-U,\qquad J_i=1+\lfloor n\mathcal Q_{\kappa}(U_i)\rfloor.
\]
After an independent uniform permutation of the coordinates, for $1\le i\le k$ and integers $0\le r\le n$ we have
\[
 \Pr(J_i\le r)=\frac{\kappa r}{n+(\kappa-1)r}.
\]
\end{lemma}
\begin{proof}
Apply the same permutation to $(U_1,\ldots,U_k)$ and $(J_1,\ldots,J_k)$. Each permuted $U_i$ is uniform on $(0,1)$, since it is an equal mixture of the uniform distributions on the $k$ intervals $((j-1)/k,j/k)$, $j\in[k]$. Hence
\[
 \Pr(J_i\le r)=\Pr\Bigl(\mathcal Q_\kappa(U_i)<\frac{r}{n}\Bigr)
 =\mathcal Q_\kappa^{-1}\Bigl(\frac{r}{n}\Bigr)=\frac{\kappa r}{n+(\kappa-1)r}.\qedhere
\]
\end{proof}

For the sum of five sets we need, in addition to Lemma~\ref{lem:cauchy-davenport}, the following estimate for intersections of two translates.
\begin{lemma}\label{lem:square-overlap}
Let $p$ be an odd prime, $n=(p-1)/2$ and $D=\lfloor n/2\rfloor$.
\begin{enumerate}[label=(\arabic*),ref=\thetheorem(\arabic*),leftmargin=*,itemsep=3pt,topsep=3pt]
\item\label{lem:square-overlap:part1} For $d\in U_p$, $|R_p^\times\cap(R_p^\times+d)|\le D$.
\item\label{lem:square-overlap:part2} If $A,B\subseteq R_p^\times$ and $|B|\ge2$, then $|A+B|\ge2|A|-D$.
\end{enumerate}
\end{lemma}
\begin{proof}
Let $\chi$ denote the quadratic character modulo $p$, with $\chi(0)=0$. The equation $x(x-d)=z^2$ is equivalent to $(2x-d-2z)(2x-d+2z)=d^2$.
For each nonzero value of the first factor the second is uniquely determined, and the change of variables is invertible. Thus there are $p-1$ solutions. Counting instead by $x$ gives $p+\sum_{x\in\Z_p}\chi(x(x-d))=p-1$. Expanding the indicators and excluding $x=0,d$ yields
\[
 |R_p^\times\cap(R_p^\times+d)|=\frac{p-3-\chi(d)-\chi(-d)}{4}\le D.
\]
Choose two distinct elements of $B$ and use inclusion--exclusion for the corresponding translates of $A$.
\end{proof}

We can now prove the following proposition.
\begin{proposition}\label{prop:coup}
Let $p\ge11$ be prime and let $g_1,\ldots,g_5:R_p^\times\to\R$ have mean zero. For every $t\in\Z_p$ there are $x_1,\ldots,x_5\in R_p^\times$ such that
\[
 \sum_{i=1}^{5}x_i=t,\qquad \sum_{i=1}^{5}h_{5/3}(g_i(x_i))\ge0.
\]
\end{proposition}
\begin{proof}
Put $n=(p-1)/2$ and take $k=5$, $\kappa=5/3$ in Lemma~\ref{lem:quantile-rank}. We first give two sufficient conditions for $(r_1,\ldots,r_5)\in\mathcal C_5(R_p^\times)$, assuming $1\le r_1\le\cdots\le r_5\le n$.
\begin{equation}\label{eq:quantile-cover}
 \sum_{i=1}^{5} r_i\ge2n+5,\quad\text{or}\quad
 r_2\ge2,\quad r_1+r_3+r_4+2r_5\ge2n+\lfloor \frac{1}{2}n\rfloor+4.
\end{equation}
The first follows from Lemma~\ref{lem:cauchy-davenport}, since $p=2n+1$. For the second, take arbitrary $A_i\subseteq R_p^\times$ with $|A_i|=r_i$. If $r_2\ge2$, Lemma~\ref{lem:square-overlap} and Lemma~\ref{lem:cauchy-davenport} give
\begin{align*}
 |A_2+A_5|&\ge2r_5-\lfloor \frac{1}{2}n\rfloor,\\
 |A_1+\cdots+A_5|&\ge\min\{p,\,
 r_1+r_3+r_4+2r_5-\lfloor \frac{1}{2}n\rfloor-3\}.
\end{align*}

Use the random variables of Lemma~\ref{lem:quantile-rank}, with $u$ denoting a value of $U$. Before permutation $J_1\le\cdots\le J_5$ for $0<u<1/5$. The first condition in~\eqref{eq:quantile-cover} can fail. For $u>0$ sufficiently small, $J_5=n$ and
\[
 \sum_{i=1}^5 J_i=n+4+\sum_{i=0}^3\Bigl\lfloor n\mathcal Q_{5/3}\Bigl(\frac{i}{5}\Bigr)\Bigr\rfloor
 \le n\Bigl(1+\frac{3}{23}+\frac{2}{7}+\frac{9}{19}\Bigr)+4<2n+5.
\]
We therefore use the second condition for $p\ge31$, when $J_2\ge1+\lfloor3n/23\rfloor\ge2$.
Put
\[
 G(u)=\mathcal Q_{5/3}(u)+\mathcal Q_{5/3}(u+\frac{2}{5})+\mathcal Q_{5/3}(u+\frac{3}{5})+2\mathcal Q_{5/3}(1-u).
\]
Write $\mathcal Q_{5/3}(v)=(15/2)(5-2v)^{-1}-3/2$. Applying $1/x\ge2a-a^2x$ with $a=1/5,1/4,2/7,3/10$, respectively, gives
\[
 G(u)\ge\frac83+\frac{559+1458u}{23520}>\frac83.
\]
Since $J_i>n\mathcal Q_{5/3}(U_i)$ and $n=15$ or $n\ge18$,
\begingroup\postdisplaypenalty=10000
\[
 J_1+J_3+J_4+2J_5>nG(u)\ge\frac{8}{3}n\ge2n+\Bigl\lfloor\frac{n}{2}\Bigr\rfloor+3.
\]
\endgroup Integrality gives~\eqref{eq:quantile-cover}.

After permutation, Lemma~\ref{lem:quantile-rank} gives
\[
 \Pr(J_i\le r)\ge\frac{5r}{3n+2r}\qquad(1\le r<n).
\]
The assertion for $p\ge31$ now follows from Lemma~\ref{lem:weightedselection}. For $11\le p<31$ the lower bound $8n/3$ does not reach $2n+\lfloor n/2\rfloor+3$. Appendix~\ref{sec:local-integer} reduces these six cases to integer systems.
\end{proof}

\subsubsection{\texorpdfstring{$q=35$}{q = 35}}
At $5$ and $7$ the zero-mean assertion fails even when all the functions coincide. At $5$ take all functions equal to $g(1)=1$, $g(4)=-1$. For target $2$ exactly four entries are $4$, so
\[
 \sum_{i=1}^{5} h_{5/3}(g(x_i))=1-4\cdot\frac{5}{3}<0.
\]
At $7$ take $g(1)=2$, $g(2)=g(4)=-1$ and target $3$. Since $0\notin2R_7^\times$, every representation contains at most two entries equal to $1$, and
\[
 \sum_{i=1}^{5} h_{5/3}(g(x_i))\le4-3\cdot\frac{5}{3}=-1<0.
\]

It remains to establish condition (2) of Lemma~\ref{cor:terminal-global} modulo $35$.
\begin{lemma}\label{lem:terminal-small}
Let $S=R_{35}^\times$ and let $f_i:S\to[0,1]$ have means $\beta_i=\E_S f_i$ for $1\le i\le5$. For $d_1,\ldots,d_5\ge0$ put
\[
 \mathcal D(d_1,\ldots,d_5)=\sum_{i=1}^5 d_i+\frac32\min_{1\le i\le5}d_i.
\]
Suppose
\[
 \sum_{i=1}^{5}h_{5/3}\Bigl(\beta_i-\frac{14}{19}\Bigr)>0.
\]
Then for every $t\in\Z_{35}$ there exist $x_i\in S$ with $f_i(x_i)>0$ for $1\le i\le5$ such that
\[
 \sum_{i=1}^{5}x_i=t,\qquad
 \mathcal D(1-f_1(x_1),\ldots,1-f_5(x_5))<\frac{40}{19}.
\]
\end{lemma}
Appendix~\ref{sec:terminal-integer} reduces the lemma to $27$ integer systems.

\subsubsection{\texorpdfstring{Squarefree $Q$, $(Q,6)=1$}{Squarefree Q, (Q,6) = 1}}
From Proposition~\ref{prop:coup} and Lemma~\ref{lem:terminal-small} we obtain the following theorem.
\begin{theorem}\label{prop:weightedlocal}
Let $Q$ be squarefree, $(Q,6)=1$, and $f:R_Q^\times\to[0,1]$ have mean $\alpha>14/19$. Then for every $t\in\Z_Q$ there exist $x_1,\ldots,x_5\in R_Q^\times$ with $\sum_{i=1}^{5} x_i=t$ and
\[
 \min_{1\le i\le 5} f(x_i)\ge\frac{19\alpha-14}{5},\qquad
 \sum_{i=1}^{5} f(x_i)+\frac{3}{2}\max_{1\le i\le 5} f(x_i)\ge8\alpha-\frac{3}{2}.
\]
\end{theorem}
\begin{optimalnote}
The example modulo $5$ with target $2$ attains the weighted bound.
\end{optimalnote}

\begin{proof}
Put $Q'=\operatorname{lcm}(Q,35)$ and let $\pi$ denote reduction modulo $Q$. Since $Q$ is squarefree and $(Q,6)=1$,
\[
 R_{Q'}^\times\simeq R_{35}^\times\times
 \prod_{\substack{p\mid Q\\p\ge11}}R_p^\times,
 \qquad \E_{R_{Q'}^\times}(f\circ\pi)=\E_{R_Q^\times}f=\alpha.
\]
For any lift of $t$, Proposition~\ref{prop:coup} at $p\ge11$ and Lemma~\ref{lem:terminal-small} at $35$ give (1) and (2) of Lemma~\ref{cor:terminal-global}, respectively, with $\mathcal D$ as in Lemma~\ref{lem:terminal-small} and
\[
 K=K_\kappa,\qquad \kappa=\frac53,\qquad c=\frac{14}{19},\qquad B=8(1-c)=\frac{40}{19}.
\]
The resulting representation satisfies
\[
\begin{aligned}
 \min_{1\le i\le 5} f(x_i)&\ge\frac{\alpha-\frac{14}{19}}{1-\frac{14}{19}}=\frac{19\alpha-14}{5},\\
 \frac{13}{2}-\sum_{i=1}^{5} f(x_i)-\frac{3}{2}\max_{1\le i\le 5} f(x_i)
 &=\mathcal D(1-f(x_1),\ldots,1-f(x_5))\le8(1-\alpha).
\end{aligned}
\]
Reduce the representation modulo $Q$.
\end{proof}
\Needspace{6\baselineskip}
\subsection{Five quadratic residues with the root measure}\label{chap:ordinary-five}
We fix the fifth summand and choose the other four with prescribed sum.
\subsubsection{\texorpdfstring{$(q,6)=1$}{(q,6) = 1}}
We first show that each of the four summands can be chosen with distribution $\mu_q$.
\begin{lemma}\label{lem:five-ordinary-line}
Let $(q,6)=1$. For every $t\in\Z_q$ there are jointly distributed $R_q$-valued random variables $Y_1,\ldots,Y_4$ such that
\[
 \sum_{i=1}^4Y_i=t\ \text{almost surely},\qquad \mathcal L(Y_i)=\mu_q\quad(1\le i\le4).
\]
\end{lemma}
\begin{proof}
The assertion is trivial for $q=1$. By the Chinese remainder theorem it suffices to prove it for $q=p^k$ with $p\ge5$ and $k\ge1$. Put
\[
 \mathfrak q(x)=\sum_{i=1}^4x_i^2,\qquad
 x\cdot y=\sum_{i=1}^{4}x_i y_i.
\]
We seek a line $w+zv$ on $\mathfrak q=t$ with every $v_i$ a unit. Since $|4R_p^\times|\ge\min(p,2p-5)=p$ by Lemma~\ref{lem:cauchy-davenport}, there is a solution to $\mathfrak q(v)=0$ modulo $p$ with all coordinates units. Lift to $\Z_{p^k}$ by varying $v_1$: if $\mathfrak q(v)\equiv0\pmod{p^j}$, choose $c\bmod p$ with $2v_1c\equiv-\mathfrak q(v)/p^j\pmod p$ and replace $v_1$ by $v_1+p^jc$. All coordinates remain units. Over $\Z_{p^k}$ choose $u\cdot v=1$ and put
\[
 u'=u-\frac12\mathfrak q(u)v,\qquad
 \mathfrak q(u')=0,\qquad u'\cdot v=1.
\]
The plane $P=\langle u',v\rangle$ has Gram matrix $\left(\begin{smallmatrix}0&1\\1&0\end{smallmatrix}\right)$. Its determinant is a unit. Hence the map $x\mapsto x-(x\cdot v)u'-(x\cdot u')v$ projects onto $P^\perp$. Extend the reductions of $u',v$ modulo $p$ to a basis and lift the two remaining basis vectors, then apply this projection to them. The resulting four vectors form a basis over $\Z_{p^k}$, so the complement is free of rank two and nondegenerate. Modulo $p$ diagonalize the complement as $aX^2+bY^2$, with $ab\ne0$. The original Gram determinant is $1$, whereas in this basis it is $-ab$, which differs from $1$ by a nonzero square. Thus
\[
 -ab\in(\mathbb F_p^\times)^2,\qquad -\frac{b}{a}=-\frac{ab}{a^2}\in(\mathbb F_p^\times)^2.
\]
Hence $P^\perp$ contains a nonzero vector on which $\mathfrak q$ vanishes modulo $p$. Nondegeneracy and $p\ne2$ imply that at least one partial derivative is nonzero modulo $p$. Lifting one coordinate at a time gives a vector $e\in P^\perp$ with $\mathfrak q(e)=0$. More explicitly, at each stage modulo $p^j$ one adds $p^j$ times a scalar in a coordinate with unit derivative, choosing the scalar to cancel the error modulo $p^{j+1}$. Choose $f_0\in P^\perp$ with $e\cdot f_0=1$ and set $f=f_0-\frac12\mathfrak q(f_0)e$. Since $e\cdot f=1$ and $\mathfrak q(f)=0$, we have
\[
 w=e+\frac12 tf,\qquad w\cdot v=0,\qquad \mathfrak q(w)=t.
\]

Let $z$ be uniform on $\Z_{p^k}$. Since $\mathfrak q(v)=w\cdot v=0$,
\[
 \mathfrak q(w+zv)=\mathfrak q(w)+2z(w\cdot v)+z^2\mathfrak q(v)=t.
\]
Each $v_i$ is a unit, so $z\mapsto w_i+zv_i$ is a bijection. For $Y_i=(w_i+zv_i)^2$ and $s\in R_{p^k}$,
\[
 \Pr(Y_i=s)=p^{-k}|\{x\bmod p^k:x^2=s\}|=\mu_{p^k}(s).
\]
Take the local vectors independently at the prime powers and combine by the Chinese remainder theorem. Then
\[
 \sum_{i=1}^4Y_i=t,\qquad
 \Pr(Y_i=s)=\prod_{p^k\parallel q}\mu_{p^k}(s\bmod p^k)=\mu_q(s).\qedhere
\]
\end{proof}

\subsubsection{\texorpdfstring{$q=2^k3^\ell m$, $(m,6)=1$}{q = 2^k 3^l m, (m,6) = 1}}
At $2$ and $3$ the prescribed marginals do not exist for every target. Modulo $8$ with target zero,
\[
 \sum_{i=1}^4 x_i^2\equiv0\pmod8\ \Longrightarrow\ 2\mid x_i\quad(1\le i\le4),
\]
whereas $\mu_8$ gives the odd squares mass $1/2$. Modulo $3$ with target $2$ the number of nonzero coordinates is $2$, whereas its expectation under the prescribed marginals is $4\cdot2/3=8/3$.

We therefore condition at both primes. To apply the conditional selection in Section~\ref{pr:C3}, we need two uniform cosets among the first four coordinates at each prime. By~\eqref{eq:root-flat-lift}, a square of valuation two at $2$ gives a uniform coset modulo $2^{2+3}$, and an odd square already does so modulo $2^3$. At $3$ a unit square suffices. This is the reason for the choice of modulus $2^5\cdot3=96$ in Appendix~\ref{sec:ordinary-five-check}.

For each $t\in\Z_{96}$, let $\mathcal A_t$ be the set of tuples $\boldsymbol a=(a_1,\ldots,a_5)\in R_{96}^5$ satisfying
\[
 \sum_{i=1}^{5}a_i=t,\qquad
 |\{i\in[4]:a_i\text{ odd or }a_i\equiv4\pmod{32}\}|\ge2,\qquad
 |\{i\in[4]:3\nmid a_i\}|\ge2.
\]
The finite selection required at this modulus is the following.
\begin{lemma}\label{lem:selection96}
Let $g:R_{96}\to[0,1]$ have mean $\alpha=\E_{\mu_{96}}g>5/6$. For each $t\in\Z_{96}$ there is a tuple $\boldsymbol a\in\mathcal A_t$ with
\[
 g(a_i)>0\quad(i\in[5]),\qquad \sum_{i=1}^4(1-g(a_i))\le6(1-\alpha).
\]
\end{lemma}

\begin{theorem}\label{prop:ordinary-five-sym}
Let $q\ge1$, $f:R_q\to[0,1]$ and $\alpha=\E_{\mu_q}f>5/6$. For every $t\in\Z_q$, there exist $x_1,\ldots,x_5\in R_q$ satisfying
\[
 \sum_{i=1}^5 x_i=t,\qquad
 \min_{1\le i\le 5} f(x_i)\ge6\alpha-5,\qquad
 \sum_{i=1}^4 f(x_i)\ge6\alpha-2.
\]
\end{theorem}
\begin{optimalnote}
Take $q=24$, $S=\{1,4,9,16\}$ and $f=1$ on $S$, $f=6\alpha-5$ on $R_{24}\setminus S$, where $5/6\le\alpha\le1$. Then $\E_{\mu_{24}}f=\alpha$ since $\mu_{24}(S)=5/6$. As $9\notin5S$, every representation of $9$ contains an entry outside $S$. Thus both the threshold $5/6$ and the bound $6\alpha-5$ are sharp.
\end{optimalnote}

\begin{proof}
Replace $q$ by $\operatorname{lcm}(96,q)$, lift $t$ arbitrarily and pull $f$ back by reduction. The root measure projects to the original root measure, so the mean is preserved. Write $q=2^k3^\ell m$, with $k\ge5$, $\ell\ge1$ and $(m,6)=1$, and put
\[
 g(a)=\frac{1}{\mu_{96}(a)}\sum_{\substack{s\in R_q\\s\equiv a\pmod{96}}}\mu_q(s)f(s)\qquad(a\in R_{96}).
\]

By the definition of $g$ we have $\E_{\mu_{96}}g=\alpha$. By Lemma~\ref{lem:selection96}, there is a representation $\sum_{i=1}^5 a_i\equiv t\pmod{96}$ with
\[
 g(a_i)>0\quad(i\in[5]),\qquad \sum_{i=1}^4(1-g(a_i))\le6(1-\alpha)<1,
\]
\[
 |\{i\in[4]:a_i\text{ odd or }a_i\equiv4\pmod{32}\}|\ge2,\qquad |\{i\in[4]:3\nmid a_i\}|\ge2.
\]
Fix $s_5\equiv a_5\pmod{96}$ with $f(s_5)>0$.
By~\eqref{eq:root-flat-lift}, at each of $2^k$ and $3^\ell$ we may relabel the first four coordinates so that two uniform cosets come first. The pairs may differ at the two primes. Since $\sum_{i=1}^4a_i\equiv t-s_5\pmod{96}$, the coupling of Section~\ref{pr:C3} applies at both powers. Restore the original order and take the product with the distribution of Lemma~\ref{lem:five-ordinary-line} modulo $m$, always with target $t-s_5$. By the Chinese remainder theorem we obtain random variables $Y_1,\ldots,Y_4$ in $R_q$ satisfying
\[
 \sum_{i=1}^4Y_i=t-s_5,\qquad
 \mathcal L(Y_i)=\mu_q(\,\cdot\mid s\equiv a_i\pmod{96}).
\]
Choose a realization $(s_1,\ldots,s_4)$ of $(Y_1,\ldots,Y_4)$ with
\[
 \sum_{i=1}^4(1-f(s_i))\le\E\sum_{i=1}^4(1-f(Y_i))
 =\sum_{i=1}^4(1-g(a_i))\le6(1-\alpha)<1.
\]
Since the right-hand side is less than one, we have $f(s_i)>0$ for $1\le i\le4$ and, by the choice of $s_5$, also for $i=5$. Apply Lemma~\ref{lem:affine-cutoff} with $k=5$, $c=5/6$, $B=1$ and $\mathcal D(d_1,\ldots,d_5)=d_1+\cdots+d_4$, and reduce modulo the original modulus.
\end{proof}
In particular, if $S\subseteq R_q$ and $\mu_q(S)>5/6$, then $5S=\Z_q$.

The expected-count bound in Appendix~\ref{sec:ordinary-five-check} cannot hold with all five coordinates in place of the first four. For an admissible tuple with target $1\bmod96$, reduction modulo $8$ forces one odd square. Modulo $3$ the number of unit squares is congruent to one and is at least two among the first four entries by the conditions in that appendix, so it is four. Hence for $E=\{4,16,64\}$,
\[
 \#\{i\in[5]:a_i\in E\}\ge4-1=3>2=6\mu_{96}(E).
\]

\section{Transference and proofs of the main theorems}\label{sec:analytic}
We now prove the main theorems using the inequalities of Sections~\ref{sec:mean} and~\ref{sec:pointwise} and the Fourier estimates to be established in Section~\ref{sec:weights} and Appendix~\ref{sec:restriction}.
For integers $W,N\ge1$ and $0\le b<W$, put
\begin{equation}\label{eq:square-count-weight}
 h_{W,N,b}(u)=\frac{\sqrt N}{2\sqrt{u+\frac{b}{W}}},\quad
 \omega_N(u)=\sqrt N(\sqrt u-\sqrt{u-1})\quad(u\in[N]).
\end{equation}
Extend both weights by zero outside $[N]$.
\subsection{Dense models and convolution estimates}
For three squares we need a lower bound for the size of the support of a convolution, and for five squares a lower bound for its value at a given integer. In both cases we first approximate our functions in Fourier norm, with a reference weight $\omega$ on $[N]$. We use convex separation and polynomial approximation as in Gowers~\cite{Gowers2010} and Reingold, Trevisan, Tulsiani and Vadhan~\cite{ReingoldTrevisanTulsianiVadhan2008}.

\begin{lemma}\label{lem:fourier-model}
Let $0\le f\le\nu$ and $\omega\ge0$ be supported on $[N]$, with
\[
 \sum_{n=1}^{N}\omega(n)=N,\qquad
 \|\widehat\nu-\widehat\omega\|_{L^\infty(\T)}\le\eta N
 \qquad(0<\eta\le\frac12).
\]
There is a function $0\le g\le\omega$ such that
\[
 \|\widehat f-\widehat g\|_{L^\infty(\T)}\le\varepsilon_\eta N,\qquad
 \varepsilon_\eta=\frac{C_{\rm dm}}{\sqrt{\log\frac{1}{\eta}}},
\]
where $C_{\rm dm}$ is absolute.
\end{lemma}
\begin{proof}
On $\R^N$ use the norm and pairing
\[
 \|h\|_{\mathcal F}=\|\widehat h\|_{L^\infty(\T)},\qquad
 \langle h,\phi\rangle=\sum_{n=1}^{N}h(n)\phi(n).
\]
Put $K=\{g\in\R^N:0\le g\le\omega\}$ and $B_{\mathcal F}=\{h\in\R^N:\|h\|_{\mathcal F}\le1\}$. If $f\notin K+\varepsilon_\eta N B_{\mathcal F}$, separation from this compact convex set gives a real vector $\phi$ of dual norm one satisfying
\[
 \langle f,\phi\rangle>\sup_{g\in K}\langle g,\phi\rangle+\varepsilon_\eta N
 =\langle\omega,\phi_+\rangle+\varepsilon_\eta N.
\]
Since $0\le f\le\nu$, this implies
\begin{equation}\label{eq:dense-model-separation}
 \langle\nu-\omega,\phi_+\rangle>\varepsilon_\eta N.
\end{equation}

Write $c_{\theta,\gamma}(n)=\Re e(\theta n+\gamma)$. The compact convex hull of these vectors is the dual unit ball, since its support function is
\[
 \sup_{\theta,\gamma\in\T}\langle h,c_{\theta,\gamma}\rangle
 =\sup_{\theta\in\T}|\widehat h(\theta)|=\|h\|_{\mathcal F}.
\]
Extend the same convex combination for $\phi$ to $\Z$. For a finite set $\Theta\subseteq\T$ and $P(n)=\sum_{\theta\in\Theta} a_\theta e(\theta n)$ with $a_\theta\in\mathbb C$, put $\|P\|_{\mathcal A}=\sum_{\theta\in\Theta}|a_\theta|$. Then
\[
 \|\phi\|_\infty\le\|\phi\|_{\mathcal A}\le1,\quad
 \|PQ\|_{\mathcal A}\le\|P\|_{\mathcal A}\|Q\|_{\mathcal A},\quad
 |\langle\nu-\omega,P\rangle|\le\eta N\|P\|_{\mathcal A}.
\]

For $m\ge1$, use the Bernstein polynomial
\[
 P_m(t)=\sum_{j=0}^{m}\Big(\frac{2j}{m}-1\Big)_+
       \binom{m}{j}\Big(\frac{1+t}{2}\Big)^j
                     \Big(\frac{1-t}{2}\Big)^{m-j}.
\]
For $|t|\le1$ let $J$ have the binomial distribution with parameters $m$ and $(1+t)/2$, and put $Z=2J/m-1$. Then
\[
 |P_m(t)-t_+|=|\E Z_+-t_+|\le\E|Z-t|
 \le\sqrt{\frac{1-t^2}{m}}.
\]
Since $\|(1\pm\phi)/2\|_{\mathcal A}\le1$, the binomial sum gives $\|P_m(\phi)\|_{\mathcal A}\le2^m$. Using the Fourier bound at zero,
\begin{align*}
 \langle\nu-\omega,\phi_+\rangle
 &\le\eta N\|P_m(\phi)\|_{\mathcal A}
 +m^{-1/2}\bigl(\widehat\nu(0)+\widehat\omega(0)\bigr)\\
 &\le (2^m\eta+3m^{-1/2})N.
\end{align*}
For $\eta\le1/4$ bound the Fourier term by $\sqrt\eta$ by taking
\[
 m=\Bigl\lfloor\frac12\log_2\frac{1}{\eta}\Bigr\rfloor\ge1,\qquad
 2^m\eta+3m^{-1/2}\ll\Bigl(\log\frac{1}{\eta}\Bigr)^{-1/2}.
\]
This contradicts~\eqref{eq:dense-model-separation} for $C_{\rm dm}$ sufficiently large. For $1/4<\eta\le1/2$ take $g=0$, since $\|f\|_{\ell^1(\Z)}\le(1+\eta)N$. Taking $\theta=0$ in the asserted Fourier inequality gives $|\sum_{n=1}^N(f(n)-g(n))|\le\varepsilon_\eta N$.
\end{proof}

The Hausdorff--Young inequality gives the following bounds for the two reference weights.
\Needspace{4\baselineskip}
\begin{lemma}\label{lem:model-hausdorff-young}
\leavevmode
\begin{enumerate}[label=(\arabic*),ref=\thetheorem(\arabic*),leftmargin=*,itemsep=3pt,topsep=3pt]
\item\label{lem:model-hausdorff-young:part1} If $0\le g\le\one_{[N]}$, then
\[
 \|\widehat g\|_{L^r(\T)}\le N^{1-1/r}\qquad(2\le r\le\infty).
\]
\item\label{lem:model-hausdorff-young:part2} If $0\le g\le\omega_N$, where $\omega_N$ is the counting reference weight in~\eqref{eq:square-count-weight}, then
\[
 \|\widehat g\|_{L^r(\T)}
 \le \Bigl(1-\frac{r'}{2}\Bigr)^{-1/r'}N^{1-1/r}
 \qquad(2<r\le\infty,\quad \frac{1}{r}+\frac{1}{r'}=1).
\]
Here and below the conjugate exponent of $\infty$ is $1$.
\end{enumerate}
\end{lemma}
\begin{proof}
Hausdorff--Young gives $\|\widehat g\|_{L^r(\T)}\le\|g\|_{\ell^{r'}(\Z)}$. For the flat reference weight the latter is at most $N^{1/r'}$. For the counting reference weight,
\[
 \omega_N(n)=\frac{\sqrt N}{\sqrt n+\sqrt{n-1}}\le\sqrt{\frac{N}{n}}
 \qquad(n\in[N]).
\]
Since $r'<2$,
\[
 \|g\|_{\ell^{r'}(\Z)}^{r'}
 \le N^{r'/2}\sum_{n=1}^N n^{-r'/2}
 \le N^{r'/2}\int_0^N x^{-r'/2}\,dx
 =\frac{2N}{2-r'}.\qedhere
\]
\end{proof}

To use the approximation we need the following bounds for the difference of two convolutions.
\begin{lemma}\label{lem:convolution-stability}
Let $k\ge2$, $2\le q\le\infty$, $1/q+1/s=1$ and $(k-1)s<r<ks$. Suppose that for some $C,\varepsilon\ge0$ the finitely supported functions $f_i,g_i:\Z\to\mathbb C$ satisfy
\[
 \|\widehat f_i-\widehat g_i\|_{L^\infty(\T)}\le\varepsilon N,\qquad
 \max\{\|\widehat f_i\|_{L^r(\T)},\|\widehat g_i\|_{L^r(\T)}\}
 \le C N^{1-1/r}\qquad(1\le i\le k).
\]
Then
\[
 \|f_1*\cdots*f_k-g_1*\cdots*g_k\|_{\ell^q(\Z)}
 \le k\,2^{1-k+r/s} C^{r/s}\varepsilon^{k-r/s} N^{k-1/s}.
\]
\end{lemma}
\begin{proof}
Expand $\prod_{i=1}^k \widehat f_i-\prod_{i=1}^k \widehat g_i$ into $k$ terms of the form $D\prod_{j=1}^{k-1}U_j$, where $D=\widehat f_i-\widehat g_i$ and each $U_j$ is a remaining Fourier factor. Put $a=ks-r\in(0,s)$. By H\"older's inequality, using $(s-a)+(k-1)s=r$,
\[
 \left\|D\prod_{j=1}^{k-1}U_j\right\|_{L^s(\T)}^s
 \le\|D\|_{L^\infty(\T)}^a\|D\|_{L^r(\T)}^{s-a}
       \prod_{j=1}^{k-1}\|U_j\|_{L^r(\T)}^s
 \le 2^{s-a}C^r\varepsilon^a N^{ks-1}.
\]
Take $s$th roots, sum the terms, and apply Hausdorff--Young to the inverse transform.
\end{proof}

\subsection{Truncated convolution inequalities}
We extend Lemma~\ref{lem:pollard} to convolutions of several functions with values in $[0,1]$.
\begin{lemma}\label{lem:multi-clip}
Let $G=\Z$ or $\Z_p$ with $p$ prime, and let $u_1,\ldots,u_k:G\to[0,1]$ have finite support, where $k\ge2$. Put $a_i=\lfloor\sum_{x\in G}u_i(x)\rfloor$. For every integer $1\le h\le\min_{1\le i\le k}a_i$,
\[
 \sum_{x\in G}\min(1,\frac{(u_1*\cdots*u_k)(x)}{h^{k-1}})\ge\min\left(m(G),\sum_{i=1}^{k} a_i-(k-1)h\right).
\]
\end{lemma}
\begin{proof}
For $0\le u,v\le1$, first decrease their masses to their integer parts $a,b$. The truncated functional is separately concave and increasing. Lemma~\ref{lem:finite-concave-comparison} and Lemma~\ref{lem:pollard} then give
\[
 \sum_{x\in G}\min(1,\frac{(u*v)(x)}{h})\ge\min(m(G),a+b-h),
\]
where $h\le\min(a,b)$. For $R_j=u_1*\cdots*u_j$ put
\[
 V_j=\min\Bigl(1,\frac{R_j}{h^{j-1}}\Bigr),\qquad
 L_j=\min\Bigl(m(G),\sum_{i=1}^j a_i-(j-1)h\Bigr).
\]
Since $R_j\ge h^{j-1}V_j$, we have $V_{j+1}\ge\min(1,(V_j*u_{j+1})/h)$.
Since $L_j\ge h$ is integral and $\sum_{x\in G} V_1(x)\ge L_1$, induction gives
\[
\begin{aligned}
 \sum_{x\in G} V_{j+1}(x)&\ge\min(m(G),\lfloor\sum_{x\in G} V_j(x)\rfloor+a_{j+1}-h)\\
 &\ge\min(m(G),L_j+a_{j+1}-h)=L_{j+1}.
\end{aligned}
\]
The last equality uses $a_{j+1}\ge h$. Take $j=k$.
\end{proof}

\subsection{Convolution on unequal intervals}\label{pr:D2}
We shall use intervals of different lengths so as to take a smaller modulus in the convolution estimate.
\begin{lemma}\label{lem:unequal}
Fix $k\ge2$ and $a,\Delta>0$. Let $m\in\Z$ and $E_i\subseteq[L_i]\subseteq[N]$ with $|E_i|\ge aN$ for $1\le i\le k$. If
\[
 \sum_{i=1}^{k} |E_i|\ge\max\{m,\sum_{i=1}^{k} L_i-m,N\}+\Delta N,
\]
then for $N$ sufficiently large in terms of $a,\Delta,k$,
\[
 (\one_{E_1}*\cdots*\one_{E_k})(m)\gg_{a,\Delta,k}N^{k-1}.
\]
\end{lemma}
\begin{proof}
Write $M=\max\{m,\sum_{i=1}^k L_i-m,N\}$. The cardinality hypothesis implies $N\le M\le kN$, so the prime number theorem gives a prime $\ell$ with $M+\Delta N/4<\ell<M+\Delta N/2$. Embed the sets into $\Z_\ell$, which is injective on $[N]$. Take $\delta=\min(a,\Delta/2)$ and $h=\lfloor\delta N/(k-1)\rfloor$. Then $h$ is positive for large $N$, $h\le aN$, and
\[
 \sum_{i=1}^k|E_i|-(k-1)h\ge M+\frac12\Delta N>\ell.
\]
For the cyclic convolution $R=\one_{E_1}*\cdots*\one_{E_k}$, Lemma~\ref{lem:multi-clip} gives
\[
 \ell\le\sum_{t\in\Z_\ell}\min\Bigl(1,\frac{R(t)}{h^{k-1}}\Bigr)\le\ell,
 \qquad R(m\bmod\ell)\ge h^{k-1}\gg_{a,\Delta,k}N^{k-1}.
\]
For the cyclic estimate see also~\cite[Lemma~3.2]{Salmensuu}. The choice $\ell>\max(m,\sum_{i=1}^k L_i-m)$ ensures
\[
 [k,\textstyle\sum_{i=1}^k L_i]\cap(m+\ell\Z)\subseteq\{m\}.
\]
Thus the cyclic and integer counts at $m$ agree.
\end{proof}

\subsection{Mean estimates for uniform weights}
To estimate the size of the support we use a truncated convolution and the $\ell^2$ bound in Lemma~\ref{lem:convolution-stability}.
\begin{proposition}\label{prop:finite-transfer}
Let $N,W,k\ge2$, $0<\delta\le1/2$ and $\eta\in(0,1/2]$. For $i=1,\ldots,k$ and $b\in\Z_W$, let $f_{i,b},\nu_{i,b}$ be supported on $[N]$ and satisfy
\begin{equation}\label{eq:fib-hyp}
 0\le f_{i,b}\le\nu_{i,b},\qquad
 \|\widehat\nu_{i,b}-\widehat{\one_{[N]}}\|_{L^\infty(\T)}
 \le\eta N,\qquad
 \|\widehat f_{i,b}\|_{L^{2k-1}(\T)}^{2k-1}
 \le M N^{2k-2}\quad(M\ge1).
\end{equation}
Write
\[
 \alpha_i(b)=\frac{1}{N}\sum_{n=1}^N f_{i,b}(n),\qquad
 f_i(Wn+b)=f_{i,b}(n)\quad(n\in[N],\ 0\le b<W).
\]
Extend $f_i$ by zero and put $F=f_1*\cdots*f_k$. For each $\varepsilon>0$ there are $\eta_0>0$ and $N_0$, depending only on $\delta,k,\varepsilon,M$, such that if $\eta\le\eta_0$ and $N\ge N_0$, then the following hold.
\begin{enumerate}[label=(\arabic*),ref=\thetheorem(\arabic*),leftmargin=*,itemsep=3pt,topsep=3pt]
\item\label{prop:finite-transfer:part1} For every $t\in\Z_W$,
\begin{equation}\label{eq:transfer-fibre}
 \frac{|\supp F\cap(t+W\Z)|}{kN}
 \ge \max_{\substack{\sum_{i=1}^{k} b_i=t\ \text{in }\Z_W\\\alpha_i(b_i)\ge\delta\ (1\le i\le k)}}\frac{1}{k}\sum_{i=1}^{k}\alpha_i(b_i)
       -\varepsilon,
\end{equation}
where an empty maximum is zero.
\item\label{prop:finite-transfer:part2} We have
\begin{equation}\label{eq:transfer-global}
 \frac{|\supp F|}{kNW}
 \ge \Sigma_W(\alpha_1\one_{\{\alpha_1\ge\delta\}},\ldots,
             \alpha_k\one_{\{\alpha_k\ge\delta\}})
       -\varepsilon.
\end{equation}
\end{enumerate}
\end{proposition}

\begin{proof}
Use Lemma~\ref{lem:fourier-model} with $\omega=\one_{[N]}$ to choose models $g_{i,b}$, and put $\eta_1=\varepsilon_\eta$. By Lemma~\ref{lem:model-hausdorff-young} and the zero-frequency estimate,
\begin{equation}\label{eq:zero-frequency}
 \|\widehat g_{i,b}\|_{L^{2k-1}(\T)}^{2k-1}\le N^{2k-2},\qquad
 \left|\sum_{n=1}^{N}g_{i,b}(n)-N\alpha_i(b)\right|\le\eta_1 N.
\end{equation}
Fix a representation $\boldsymbol b=(b_1,\ldots,b_k)$ with $\alpha_i(b_i)\ge\delta$. Write $\alpha_i=\alpha_i(b_i)$ locally and put
\[
 F_{\boldsymbol b}=f_{1,b_1}*\cdots*f_{k,b_k},\qquad G_{\boldsymbol b}=g_{1,b_1}*\cdots*g_{k,b_k}.
\]
At height $H=h_0^{k-1}$ with $h_0\asymp\delta_1N$, the normalized truncation error is $O_k(\delta_1)$, while the Fourier error estimated below is $O_{k,M}(\eta_1^{1/2}\delta_1^{1-k})$. To balance these errors and account for rounding, take
\[
 \delta_1=\max\Bigl(\eta_1^{1/(2k)},\frac{2}{N}\Bigr),
 \qquad h_0=\lfloor\delta_1N\rfloor\ge\frac12\delta_1N.
\]
Assume $\delta_1\le\delta/(4k)$, as ensured by~\eqref{eq:analytic-eta-choice} below. By~\eqref{eq:zero-frequency},
\[
 \Bigl\lfloor\sum_{n=1}^{N}g_{i,b_i}(n)\Bigr\rfloor
 \ge(\delta-\eta_1)N-1
 \ge\Bigl(\delta-\frac32\delta_1\Bigr)N\ge h_0.
\]
For $I=[k,kN]$, Lemma~\ref{lem:multi-clip} gives
\[
 \sum_{t\in I}\min(1,\frac{G_{\boldsymbol b}(t)}{H})\ge N\sum_{i=1}^{k}\alpha_i-k\eta_1 N-k-(k-1)\delta_1 N.
\]
Apply Lemma~\ref{lem:convolution-stability} with $q=s=2$, $r=2k-1$ and $C=M^{1/r}$ to obtain
\[
 \|F_{\boldsymbol b}-G_{\boldsymbol b}\|_{\ell^2(\Z)}
 \le k\sqrt{2M}\,\eta_1^{1/2}N^{k-1/2}.
\]
The map $x\mapsto\min(1,x/H)$ has Lipschitz constant $1/H$, so Cauchy--Schwarz gives
\[
 |\supp F_{\boldsymbol b}|\ge\sum_{t\in I}\min(1,\frac{G_{\boldsymbol b}(t)}{H})-H^{-1}|I|^{1/2}\|F_{\boldsymbol b}-G_{\boldsymbol b}\|_{\ell^2(\Z)}.
\]
Using $H\ge(\delta_1 N/2)^{k-1}$,
\begin{align*}
 \frac{|\supp F_{\boldsymbol b}|}{N}&\ge\sum_{i=1}^{k}\alpha_i-k\eta_1-\frac{k}{N}-(k-1)\delta_1\\
 &\quad-2^{k-1}k\sqrt{2kM}\,\eta_1^{1/2}\delta_1^{1-k}.
\end{align*}
Since $\delta_1\ge\eta_1^{1/(2k)}$, we have $\eta_1^{1/2}\delta_1^{1-k}\le\delta_1$. Also $N^{-1}\le\delta_1/2$. With $K_{k,M}=3k+2^{k-1}k\sqrt{2kM}$ we obtain
\begin{equation}\label{eq:quant-fibre-support}
 \frac{|\supp F_{\boldsymbol b}|}{N}\ge\sum_{i=1}^{k}\alpha_i-K_{k,M}\delta_1.
\end{equation}
Set $\delta_*=\min(\delta/(4k),k\varepsilon/K_{k,M})$. Sufficient conditions are
\begin{equation}\label{eq:analytic-eta-choice}
 \log\Bigl(\frac{1}{\eta}\Bigr)\ge C_{\rm dm}^2\delta_*^{-4k},\qquad N\ge\frac{2}{\delta_*}.
\end{equation}
These choices give $\delta_1\le\delta_*$ uniformly in $W$. For each $t$ with an admissible tuple choose one attaining the maximum in~\eqref{eq:transfer-fibre}. Then
\[
 W\supp F_{\boldsymbol b}+\sum_{i=1}^k b_i\subseteq\supp F\cap(t+W\Z).
\]
Divide~\eqref{eq:quant-fibre-support} by $k$ and use $K_{k,M}\delta_1/k\le\varepsilon$ to obtain~\eqref{eq:transfer-fibre}. Averaging over $t\in\Z_W$ gives~\eqref{eq:transfer-global}.
\end{proof}

\subsection{Pointwise transference for reference weights}
To show that the convolution is positive at a given integer we use the $\ell^\infty$ bound in Lemma~\ref{lem:convolution-stability}.
\begin{proposition}\label{lem:reference-point-transfer}
Fix $k\ge3$, $k-1<r<k$, $C\ge1$ and $c_0>0$. For $1\le i\le k$ let $\omega_{i,N}$ be weights on $[N]$ satisfying
\begin{gather*}
 \sum_{n=1}^{N}\omega_{i,N}(n)=N,\qquad \omega_{i,N}(n)\ge c_0\quad(n\in[N]),\\
 \max_{1\le i\le k}\|\omega_{i,N}\|_{\ell^\infty(\Z)}=o(N),\qquad
 \|\omega_{i,N}\|_{\ell^{r'}(\Z)}\le C N^{1-1/r},
\end{gather*}
where $r'=r/(r-1)$. Fix $m\in\Z$ and $H_1,\ldots,H_k\in\R$. Let $0\le f_i\le\nu_i$ be supported on $[N]$, with
\[
 \|\widehat\nu_i-\widehat\omega_{i,N}\|_{L^\infty(\T)}\le\eta N,\qquad
 \|\widehat f_i\|_{L^r(\T)}\le C N^{1-1/r},\qquad
 \frac{1}{N}\sum_{n=1}^{N}f_i(n)\ge H_i.
\]
Fix $\xi,c>0$. Suppose that for all $E_i\subseteq[N]$,
\[
 \frac1N\sum_{n\in E_i}\omega_{i,N}(n)\ge H_i-\xi\quad(1\le i\le k)
 \quad\Longrightarrow\quad
 (\one_{E_1}*\cdots*\one_{E_k})(m)\ge cN^{k-1}.
\]
Then for $0<\eta\le\eta_0$ and $N\ge N_0$,
\[
 (f_1*\cdots*f_k)(m)\ge \frac{1}{2}c_0^kcN^{k-1}.
\]
Here $\eta_0>0$ depends only on $k,r,C,c_0,\xi,c$. The threshold $N_0$ also depends on the rate in the $o(N)$ bound. Both are independent of $m$ and the $H_i$.
\end{proposition}
\begin{proof}
For $0<\eta\le1/2$ choose $0\le g_i\le\omega_{i,N}$ by Lemma~\ref{lem:fourier-model}. Since $r>k-1\ge2$, Hausdorff--Young and Lemma~\ref{lem:convolution-stability} with $(q,s)=(\infty,1)$ give
\begin{align*}
 \|\widehat g_i\|_{L^r(\T)}&\le\|\omega_{i,N}\|_{\ell^{r'}(\Z)}\le CN^{1-1/r},\\
 \|f_1*\cdots*f_k-g_1*\cdots*g_k\|_{\ell^\infty(\Z)}
 &\le K\varepsilon_\eta^{k-r}N^{k-1},\qquad K=k2^{1-k+r}C^r.
\end{align*}

Apply~\eqref{eq:clip-round-mass} and~\eqref{eq:clip-round-conv} to convolution at $m$, which is separately linear and nondecreasing on nonnegative functions. The resulting $E_i\subseteq[N]$ satisfy
\[
 \frac1N\sum_{n\in E_i}\omega_{i,N}(n)
 \ge\frac{\sum_{n=1}^N g_i(n)-\|\omega_{i,N}\|_{\ell^\infty}}{N}
 \ge H_i-\varepsilon_\eta-\frac{\|\omega_{i,N}\|_{\ell^\infty}}{N}.
\]
We now choose $\eta$ so that
\[
 \varepsilon_\eta\le\min\left\{\frac{\xi}{2},\left(\frac{c_0^kc}{2K}\right)^{1/(k-r)}\right\}.
\]
Take $N$ large enough that $N^{-1}\max_{1\le i\le k}\|\omega_{i,N}\|_{\ell^\infty(\Z)}\le\xi/2$. Then the sets have mass at least $H_i-\xi$ and we have
\[
 \begin{aligned}[b]
 (f_1*\cdots*f_k)(m)
 &\ge (g_1*\cdots*g_k)(m)-K\varepsilon_\eta^{k-r}N^{k-1}\\
 &\ge ((\omega_{1,N}\one_{E_1})*\cdots*(\omega_{k,N}\one_{E_k}))(m)-K\varepsilon_\eta^{k-r}N^{k-1}\\
 &\ge (c_0^kc-K\varepsilon_\eta^{k-r})N^{k-1}
 \ge \frac12 c_0^kcN^{k-1}.
 \end{aligned}\qedhere
\]
\end{proof}

\subsection{Mean density of three squares}\label{pr:F1}
\begin{corollary}\label{cor:transfer-density}
Fix $k,W\ge2$, $M\ge1$ and $\tau,\varepsilon>0$. Choose $0<\delta\le\min(\tau/2,1/2)$ and take $\eta_0$ from Proposition~\ref{prop:finite-transfer}. Let $L=L(X)$ increase continuously and strictly to infinity, and put $N=\lfloor L/W\rfloor-1$.

For all sufficiently large $X$, suppose~\eqref{eq:fib-hyp} holds with $f_{i,b}=f_b$, $\nu_{i,b}=\nu_b$ and $\eta\le\eta_0$. Let $F$ be the convolution in that proposition and $S\subseteq\mathbb N$ a fixed set with $\supp F\subseteq S\cap[1,kL]$. Put $a_X(b)=N^{-1}\sum_{n=1}^N f_b(n)$. If $u_X:\Z_W\to\{0\}\cup[\tau,\infty)$ satisfies $u_X\le a_X+o(1)$ uniformly on $\supp u_X$, then
\begin{equation}\label{eq:diagonal-transfer}
 \underline d(S)\ge\liminf_{X\to\infty}\Sigma_W^k(u_X)-\varepsilon.
\end{equation}
\end{corollary}
\begin{proof}
For sufficiently large $X$, $N$ exceeds the threshold in Proposition~\ref{prop:finite-transfer} and $a_X\ge\delta$ on $\supp u_X$. Hence
\[
 \Sigma_W^k(a_X\one_{\{a_X\ge\delta\}})\ge\Sigma_W^k(u_X)-o(1).
\]
Proposition~\ref{prop:finite-transfer} gives
\[
 \frac{|S\cap[1,kL]|}{kL}\ge\frac{WN}{L}\bigl(\Sigma_W^k(u_X)-\varepsilon-o(1)\bigr).
\]
Since $WN/L\to1$ and $L$ is continuous, strictly increasing and unbounded, taking the lower limit proves the assertion.
\end{proof}

We apply Corollary~\ref{cor:transfer-density} to both parts of Theorem~\ref{thm:three-main}. Write $\alpha$ for the lower density of $A$, relative to the primes in part (1). The case $\alpha=0$ is immediate, so suppose $\alpha>0$. Fix $0<\delta_0<\alpha$ and $\varepsilon>0$. Take $k=3$ and $\delta=\delta_0^2/2$ in Proposition~\ref{prop:finite-transfer}. By the fifth-moment estimate of Section~\ref{sec:weights}, we can choose $M$ and hence $\eta_0$ independently of $W$. For fixed $W$ let $X\to\infty$ with $N=\lfloor X^2/W\rfloor-1$.

Let $\mu$ be uniform on $R_W^\times$ for prime squares and let $\mu=\mu_W$ for ordinary squares. Take $G\subseteq\supp\mu$ on which~\eqref{eq:fib-hyp} holds, with $\mu(\supp\mu\setminus G)\le\xi$. On $G$ take $r(b)=r_{A,b}$ or $r_b$ as in Lemmas~\ref{lem:prime-square-mass} and~\ref{lem:square-mass}, respectively. If $b\notin G$ or $r(b)<\delta_0$, put $r(b)=0$, $f_b=0$ and $\nu_b=\one_{[N]}$. In both cases
\[
 \Sigma_W^3(r^2)\ge\Pi_W^3(r^2)\ge C(\E_\mu r)^2.
\]
For prime squares take $W=24Q$ with $Q$ squarefree, $5\mid Q$ and $(Q,6)=1$. Then Theorem~\ref{thm:three-squares} gives $C=(4/5)/24=1/30$. For ordinary squares, Theorem~\ref{thm:general-root} gives $C=3/8$.

For any such choice of fibres satisfying the Fourier and restriction hypotheses, the embedding in Proposition~\ref{prop:finite-transfer} identifies the convolution support with a subset of $3A^2\cap[1,3X^2]$. It suffices to verify
\[
 \E_\mu r\ge\alpha-\delta_0-\xi-o_W(1),\qquad
 a_X(b)\ge r(b)^2-o_W(1)\quad(b\in\supp r).
\]
Taking $L=X^2$, $u_X=r^2$ and $\tau=\delta_0^2$ in~\eqref{eq:diagonal-transfer} then gives
\begin{equation}\label{eq:square-array-transfer}
 \underline d(3A^2)\ge C(\alpha-\delta_0-\xi)_+^2-\varepsilon.
\end{equation}

\begin{proof}[Proof of Theorem~\ref{thm:three-main}]
\emph{(1).}
Choose $w$ in Proposition~\ref{prop:prime-square-restriction} so that the Fourier discrepancy is at most $\eta_0 N$ for large $N$, and keep the resulting $W=24Q$ fixed as $X$ increases. With $G=R_W^\times$, take $r(b)=r_{A,b}$ and $f_b=f_{A,b}$ on the retained classes, with $\nu_b=\nu_{W,b}^{\PP}$. Lemma~\ref{lem:prime-square-mass} gives after truncation
\[
 \E_{R_W^\times}r\ge\alpha-\delta_0-o_W(1),
\]
and $a_X(b)\ge r(b)^2-o_W(1)$ on the positive support. Apply~\eqref{eq:square-array-transfer} with $\xi=0$, $C=1/30$, and let $\delta_0,\varepsilon\downarrow0$.
\emph{(2).}
Fix $0<\xi<1$. Proposition~\ref{prop:deep-usable} with $r=5$ and $\eta=\min(\eta_0,1/2)$ gives $W$ and $G\subseteq R_W$ with $\mu_W(G^c)\le\xi$. For $b\in R_W$, periodicity gives $X\mu_W(b)+O_W(1)$ roots up to $X$. The restriction $1\le(m^2-b)/W\le N$ omits $O_W(1)$ of them. Thus $r_b$ differs from the conditional proportion in Lemma~\ref{lem:reference-array} by $o_W(1)$ uniformly in $b$. The classes outside $G$ contribute at most $\xi$ to the mean, and truncation on $G$ decreases it by at most $\delta_0$. Hence
\[
 \E_{\mu_W}r\ge\alpha-\xi-\delta_0-o_W(1),
\]
and Lemma~\ref{lem:square-mass} gives $a_X(b)\ge r(b)^2-o_W(1)$ on the positive support. Apply~\eqref{eq:square-array-transfer} with $\mu=\mu_W$, $C=3/8$, and let $\xi,\delta_0,\varepsilon\downarrow0$.
\end{proof}

\subsection{Five-square representation theorems}
We apply the pointwise estimates of Section~\ref{sec:pointwise} with the weight $\omega_N$ of~\eqref{eq:square-count-weight}. For $E\subseteq[N]$ write
\[
 \lambda_N(E)=\frac{1}{N}\sum_{u\in E}\omega_N(u),\qquad
 \lambda_N([L])=\sqrt{\frac{L}{N}}\quad(0\le L\le N,\ L\in\Z).
\]
Telescoping gives the second identity. Since $\omega_N$ decreases, $\lambda_N(E)\le\lambda_N([|E|])=\sqrt{|E|/N}$. The restriction estimate requires $r>4$ and pointwise stability requires $r<5$, so take $r=9/2$. By Lemma~\ref{lem:model-hausdorff-young} and its proof,
\[
 \min_{u\in[N]}\omega_N(u)>\frac12,\qquad \|\omega_N\|_{\ell^\infty}=\sqrt N=o(N),
 \qquad \|\omega_N\|_{\ell^{r'}}\ll_r N^{1-1/r}.
\]
Let $f_i$ ($1\le i\le5$) satisfy the hypotheses of Proposition~\ref{lem:reference-point-transfer}. Put $H_i=\min(1,N^{-1}\sum_{u=1}^N f_i(u))$. Take $k=5$ and $c_0=1/2$ in that lemma. For sufficiently small Fourier error, it gives the following implication at $m=\rho N+O(1)$, provided the premise holds for every choice of $E_i\subseteq[N]$ with $\lambda_N(E_i)\ge H_i-\xi$.
\[
 (\one_{E_1}*\cdots*\one_{E_5})(m)\ge cN^4
 \quad\Longrightarrow\quad (f_1*\cdots*f_5)(m)\ge\frac{c}{64}N^4.
\]

For an integer target $n$ and fixed $W\ge2$, $\rho>0$, put $N=\lfloor n/(\rho W)\rfloor$. Let $G$ be the set of retained classes. For $b\in G$ let $f_b$ be the counting weight restricted to roots in $A$, as defined in Propositions~\ref{prop:prime-count-weight} and~\ref{lem:ordinary-five-nu}. Put $f_b=0$ elsewhere and write
\[
 F(b)=\min\bigl(1,N^{-1}\sum_{u=1}^{N}f_b(u)\bigr)\one_G(b).
\]
For fixed $W$ the majorants have mean $1+o(1)$, so truncation at one changes the normalized mass by $o(1)$. The loss outside $G$ is bounded by Lemma~\ref{lem:reference-array}. For the required integer representation it suffices to choose $0\le b_i<W$ with
\[
 \sum_{i=1}^{5} b_i\equiv n\pmod W,\qquad H_i=F(b_i)>0,
\]
such that the model sets of masses at least $H_i-\xi$ satisfy the convolution bound above. By the definition of $N$,
\[
 m=\frac{n-\sum_{i=1}^{5} b_i}{W}=\rho N+O(1),\qquad |m-\rho N|\le\rho+5.
\]
Positivity of the convolution at $m$ gives integers $u_i$ with
\[
 f_{b_i}(u_i)>0,\qquad \sum_{i=1}^{5} (Wu_i+b_i)=n.
\]
In each application we first fix $\rho$ and the lower bounds for the masses. These determine $c$. The uniform restriction bound and Proposition~\ref{lem:reference-point-transfer} permit the choice of $\eta$ before $W$.

By the preceding cardinality bound, Lemma~\ref{lem:unequal} with $L_i=N$ suffices if, for fixed $a,\Delta>0$,
\[
 \sum_{i=1}^{5} \alpha_i^2\ge\max\{\rho,5-\rho,1\}+\Delta,\qquad \alpha_i=\lambda_N(E_i)\ge a.
\]
For $\rho=5/2$ and $\alpha_i\ge a$, Cauchy--Schwarz shows that $\sum_{i=1}^5 \alpha_i\ge5/\sqrt2+\zeta$ suffices for fixed $\zeta>0$, as in~\cite[Lemma~6.18, (6.19)--(6.20)]{LaceyEtAl2026}. The bounds of Theorem~\ref{prop:weightedlocal} are consistent with $\boldsymbol\alpha=(1,1/2,1/2,1/2,1/2)$ at density $3/4$. For this vector,
\[
 \min_{1\le i\le 5} \alpha_i=\frac{1}{2},\qquad
 \sum_{i=1}^{5} \alpha_i+\frac{3}{2}\max_{1\le i\le 5} \alpha_i=\frac{9}{2},\qquad
 \sum_{i=1}^{5} \alpha_i^2=2<\frac{5}{2}\le\max(\rho,5-\rho).
\]
We therefore shorten the intervals to lengths $\ell_iN+O(1)$, reducing the cardinality sum required by Lemma~\ref{lem:unequal}.

\subsubsection{Five prime squares}
The bounds $1/20$ and $9/2$ from Theorem~\ref{prop:weightedlocal} at density $3/4$ are strictly greater than the corresponding thresholds in the following lemma.
\begin{lemma}\label{lem:weightedtrim}
For $E_i\subseteq[N]$ $(1\le i\le5)$ put $\alpha_i=\lambda_N(E_i)$ and define
\[
 \mathcal B(\alpha_1,\ldots,\alpha_5)=\sum_{i=1}^{5}\alpha_i+\frac{3}{2}\max_{1\le i\le 5} \alpha_i.
\]
Fix $\delta_0>1/21$, $\xi>0$ and $D\ge0$. Suppose $\alpha_i\ge\delta_0$ for $1\le i\le5$ and $\mathcal B(\boldsymbol\alpha)\ge94/21+\xi$. Then for every integer $m$ with $|m-27N/14|\le D$,
\[
 (\one_{E_1}*\cdots*\one_{E_5})(m)\gg_{\delta_0,\xi} N^4,
\]
provided $N$ is sufficiently large in terms of $\delta_0,\xi,D$.
\end{lemma}
The proof is given in Appendix~\ref{sec:trim-integer}.

\begin{proof}[Proof of Theorem~\ref{thm:five-prime-squares}]
Write $\alpha=\underline d_{\PP}(A)$. To apply Lemma~\ref{lem:weightedtrim} with the lower bounds of Theorem~\ref{prop:weightedlocal} at a mean $a$, it suffices that
\[
 a>\max\left\{\frac{14+\frac{5}{21}}{19},\frac{\frac{94}{21}+\frac{3}{2}}{8}\right\}
 =\max\left\{\frac{299}{399},\frac{251}{336}\right\}=\frac{299}{399}.
\]
We prove the result for $\alpha>299/399$. Fix $299/399<a<\alpha$ and put
\[
 \delta_0=\frac{19a-14}{5}>\frac{1}{21},\qquad
 \mathcal B_0=8a-\frac{3}{2}>\frac{94}{21}.
\]
To preserve both inequalities after a loss $\xi$ in each coordinate, choose
\[
 0<\xi<\min\left\{\delta_0-\frac1{21},\ \frac{2}{13}\left(\mathcal B_0-\frac{94}{21}\right)\right\}.
\]
If $\min_{1\le i\le 5} H_i\ge\delta_0$, $\mathcal B(\boldsymbol H)\ge\mathcal B_0$ and $\lambda_N(E_i)\ge H_i-\xi$ for $1\le i\le5$, then
\[
 \begin{aligned}
 \min_{1\le i\le 5}\lambda_N(E_i)&\ge \delta_0-\xi>\frac{1}{21},\\
 \mathcal B(\lambda_N(E_1),\ldots,\lambda_N(E_5))&\ge \mathcal B_0-\frac{13}{2}\xi>\frac{94}{21}.
 \end{aligned}
\]
Thus Lemma~\ref{lem:weightedtrim} applies with $\rho=27/14$ and $D=\rho+5$.

We now choose $\eta$ as in Proposition~\ref{lem:reference-point-transfer}, using the above convolution bound and $\xi$. In Proposition~\ref{prop:prime-count-weight} choose nonintegral $w$ so that the $O(w^{-1/4})$ term in the normalized Fourier discrepancy is at most $\eta/2$. Fix $W=24Q$ and then take $N$ large enough to absorb $o_W(1)$. For $G=R_W^\times$ and the weights $\widetilde f_{A,b}$ this gives
\[
 \E_{R_W^\times}F\ge\alpha-o_W(1)\ge a.
\]
For $n\equiv5\pmod{24}$, the projection $R_W^\times\to R_Q^\times$ is bijective since $R_{24}^\times=\{1\}$. Apply Theorem~\ref{prop:weightedlocal} to $F$ under this identification. The lifts of the five summands add to $5$ modulo $24$, hence by the Chinese remainder theorem we obtain $b_i$ with $H_i=F(b_i)$ and
\[
 \sum_{i=1}^5 b_i\equiv n\pmod W,\qquad \min_{1\le i\le 5} H_i\ge \delta_0,\qquad \mathcal B(\boldsymbol H)\ge \mathcal B_0.
\]
By Proposition~\ref{lem:reference-point-transfer} the convolution at $m$ is positive. Hence $n\in5A^2$ by the choice of the $b_i$.
\end{proof}

\subsubsection{Five ordinary squares}
By Theorem~\ref{prop:ordinary-five-sym}, the selected residue classes give lower bounds for the model masses which imply $\sum_{i=1}^4\alpha_i>3$ and $\alpha_5>0$, where $\alpha_i=\lambda_N(E_i)$. We choose $m=9N/4+O(1)$ since
\[
 \frac1N\sum_{i=1}^4|E_i|\ge\sum_{i=1}^4\alpha_i^2
 \ge\frac14\Bigl(\sum_{i=1}^4\alpha_i\Bigr)^2>\frac94.
\]
As $s$ runs through $[N]$, $(m-s)/N$ ranges from $5/4$ to $9/4$ up to $O(N^{-1})$. At the lower endpoint the available mass bound does not imply the sufficient condition for equal lengths. Indeed, for $\alpha_1=\cdots=\alpha_4=4/5$,
\[
 \sum_{i=1}^4\alpha_i=\frac{16}{5}>3,\qquad
 \sum_{i=1}^4\alpha_i^2=\frac{64}{25}<4-\frac54.
\]
We use $\sum_{i=1}^4(1-\alpha_i)<1$ to shorten the intervals.
\begin{lemma}\label{lem:ordinary-four-position}
Fix $\delta>0$ and $D\ge0$. Let $E_1,\ldots,E_4\subseteq[N]$ satisfy $\sum_{i=1}^4\lambda_N(E_i)\ge3+\delta$. For every integer $m$ with $5N/4-D\le m\le9N/4+D$,
\[
 (\one_{E_1}*\cdots*\one_{E_4})(m)\gg_\delta N^3,
\]
provided $N$ is sufficiently large in terms of $\delta,D$.
\end{lemma}
\begin{proof}
Put $d_i=1-\lambda_N(E_i)$, so $\sum_{i=1}^4 d_i\le1-\delta$. For $1\le i\le4$, $0\le\ell_i\le1$ and $L=\lfloor\ell_iN\rfloor$ we have
\[
 \sqrt{\frac{|E_i\cap[L]|}{N}}\ge\lambda_N(E_i\cap[L])
 \ge\lambda_N([L])-d_i=\sqrt{\ell_i}-d_i-o(1).
\]
Add the same nonnegative number to each $d_i$ and relabel the indices so that
\[
 e_i=d_i+\frac{1-\sum_{j=1}^4d_j}{4}\ge d_i+\frac\delta4,\qquad
 e_1\le\cdots\le e_4,\qquad \sum_{i=1}^4 e_i=1.
\]
It suffices, for $\rho\in[5/4,9/4]$, to construct $\ell_i\in[e_i^2,1]$ with
\[
 \sum_{i=1}^4 \ell_i\le2\rho,\qquad \sum_{i=1}^{4}(\sqrt{\ell_i}-e_i)^2\ge\rho.
\]
Indeed, for $L_i=\lfloor\ell_i N\rfloor$ and $m=\rho N+O(1)$,
\begin{align*}
 \max\Bigl(m,\sum_{i=1}^4 L_i-m,N\Bigr)&\le\rho N+O(1),\\
 N^{-1}|E_i\cap[L_i]|&\ge\Bigl(\sqrt{\ell_i}-e_i+\frac{\delta}{4}\Bigr)^2-o(1)\\
 &\ge(\sqrt{\ell_i}-e_i)^2+\frac{\delta^2}{16}-o(1).
\end{align*}
Summing gives $\rho+\delta^2/4-o(1)$ as a lower bound for the normalized total. Apply Lemma~\ref{lem:unequal} with $a=\delta^2/32$ and $\Delta=\delta^2/8$.

If $\rho\ge2$, take $\ell_i=1$. Then $\sum_{i=1}^4 \ell_i=4\le2\rho$ and Cauchy--Schwarz gives $\sum_{i=1}^4 (1-e_i)^2\ge9/4\ge\rho$.

For $5/4\le\rho\le2$ we shorten the intervals to meet the length constraint. If $e_4\le1/2$, shorten the intervals for $e_3,e_4$, taking
\[
 \ell_1=\ell_2=1,\qquad \ell_3=\ell_4=\rho-1=u^2.
\]
Here $\sum_{i=1}^4 \ell_i=2\rho$ and $u\in[1/2,1]$, so $\ell_i\ge e_i^2$. Since $e_1+e_2\le1/2$ and $\sum_{i=1}^4 e_i^2\ge1/4$,
\begin{align*}
 \sum_{i=1}^{4}(\sqrt{\ell_i}-e_i)^2
 &\ge2\rho-(1+u)+\frac{1}{4}\\
 &=\rho+(u-\frac{1}{2})^2.
\end{align*}
If $e=e_4>1/2$, give the fourth interval its minimum length and divide the remainder equally, subject to $\ell_i\le1$. Thus
\[
 \ell_4=e^2,\qquad \ell_1=\ell_2=\ell_3=\ell=\min\Bigl(1,\frac{2\rho-e^2}{3}\Bigr).
\]
Here $3\ell+e^2\le2\rho$ and $\sqrt\ell\ge1/\sqrt2>1-e\ge e_i$ for $i\le3$. By Jensen,
\[
 \sum_{i=1}^4(\sqrt{\ell_i}-e_i)^2
 \ge\left(\sqrt{3\ell}-\frac{1-e}{\sqrt3}\right)^2.
\]
For $\ell=1$ this gives at least $25/12>2$. Otherwise concavity in $e$ gives
\[
 \sqrt{2\rho-e^2}-\frac{1-e}{\sqrt3}
 \ge\min\left\{\sqrt{2\rho-1},\sqrt{2\rho-\frac14}-\frac1{2\sqrt3}\right\}
 \ge\sqrt\rho,
\]
since $\rho\ge5/4$ and $(\rho-1/3)^2-\rho/3=\rho^2-\rho+1/9>0$.
\end{proof}
\begin{proof}[Proof of Theorem~\ref{thm:five-ordinary-squares}]
Write $\alpha=\underline d(A)$ and choose $\varepsilon>0$ with $\alpha>5/6+4\varepsilon$. Take $\rho=9/4$, $r=9/2$ and $\xi=\varepsilon/32$, allowing a loss of $4\xi$ on the first four coordinates. Suppose
\[
 \sum_{i=1}^4\lambda_N(E_i)\ge3+\varepsilon,\qquad
 \lambda_N(E_5)\ge\varepsilon.
\]
For $m=9N/4+O(1)$ apply Lemma~\ref{lem:ordinary-four-position} with $\delta=\varepsilon$ at $m-s$, uniformly for $s\in E_5$. Since $|E_5|\ge\varepsilon^2N$,
\[
 (\one_{E_1}*\cdots*\one_{E_5})(m)
 =\sum_{s\in E_5}(\one_{E_1}*\cdots*\one_{E_4})(m-s)
 \gg_\varepsilon |E_5|N^3\gg_\varepsilon N^4.
\]
Use this bound to choose the Fourier error in Proposition~\ref{lem:reference-point-transfer}. Apply Proposition~\ref{lem:ordinary-five-nu} with that error bound to choose $W,G$ with $\mu_W(R_W\setminus G)<\varepsilon/5$. Put $X=\sqrt{WN}$ and let $f_b$ be $\widetilde\nu_{W,b}$ restricted to roots in $A$. The fibre interval for roots has endpoints $\sqrt{W+b}$ and $\sqrt{WN+b}$. For fixed $W$, replacing it by $[1,X]$ changes the count by $O_W(1)$ uniformly in $b$, so
\[
 N^{-1}\sum_{u=1}^{N}f_b(u)=\frac{\#\{a\in A:a\le X,\ a^2\equiv b\pmod W\}}{X\mu_W(b)}+o(1).
\]
For the full fibre this ratio is $1+o(1)$. Lemma~\ref{lem:reference-array} therefore gives
\[
 \E_{\mu_W}F\ge\alpha-\frac15\varepsilon-o_W(1)>\frac56+\varepsilon.
\]
By Theorem~\ref{prop:ordinary-five-sym} we obtain $b_i\in G$ with $\sum_{i=1}^5 b_i\equiv n\pmod W$. For $\lambda_N(E_i)\ge F(b_i)-\xi$,
\[
 \sum_{i=1}^4\lambda_N(E_i)\ge3+6\varepsilon-4\xi>3+\varepsilon,
 \qquad \lambda_N(E_5)\ge6\varepsilon-\xi>\varepsilon.
\]
Thus Proposition~\ref{lem:reference-point-transfer} gives $(f_{b_1}*\cdots*f_{b_5})(m)>0$, whence $n\in5A^2$.
\end{proof}

\section{Fourier estimates and square weights}\label{sec:weights}
\subsection{Restriction estimates for squares}
The restriction estimate for square-supported weights is obtained from a fourth-moment bound and a rational-kernel capacity estimate in a large-spectrum argument. The auxiliary lemmas and their proofs are given in Appendix~\ref{sec:restriction}.

\subsection{Restriction for prime squares}

For the weights in Section~\ref{sec:prelim}, under the change of variable $u=(p^2-b)/W$ the factor $2p/W$ accounts for the Jacobian. With the prime weight $\log p$ this gives a flat reference measure. For five summands we remove the Jacobian by partial summation and so need the estimates on every sufficiently long initial interval.
\begin{proposition}\label{prop:prime-square-restriction}
For all sufficiently large $w$, uniformly for $b\in R_W^\times$ and $A\subseteq\PP$, the following hold.
\begin{enumerate}[label=(\arabic*),ref=\thetheorem(\arabic*),leftmargin=*,itemsep=3pt,topsep=3pt]
\item\label{prop:prime-square-restriction:part1} For $N\ge N_0(w)$,
\[
 \|\widehat{\nu_{W,b}^{\PP}}-\widehat{\one_{[N]}}\|_{L^\infty(\T)}\le Cw^{-1/4}N,
\]
where $C$ is absolute.
\item\label{prop:prime-square-restriction:part2} For fixed $r>4$ and $N\ge N_0(w,r)$,
\[
 \sup_{|g|\le\nu_{W,b}^{\PP}}\|\widehat g\|_{L^r(\T)}\le C_r N^{1-1/r},
\]
where $C_r$ is independent of $w,b$. In particular,
\[
 \|\widehat f_{A,b}\|_{L^5(\T)}^5\le MN^4
\]
for an absolute constant $M$ and $N\ge N_0(w)$, after increasing $N_0(w)$ if necessary.
\end{enumerate}
\end{proposition}

See Appendix~\ref{app:restriction-proof-4}.

\subsection{Unit and nonunit square classes}
Restricting to unit fibres excludes all roots divisible by any prime factor of $W$. We exclude only multiples of $p^t$ and divide out the remaining powers of $p$. Since the resulting modulus $U$ depends on the fibre, we need bounds uniform in its prime-power exponents. For positive roots $m$ put
\begin{equation}\label{eq:ordinary-nu}
 \nu_{U,b}(n)=\begin{cases}
 \displaystyle\frac{2m}{N_U(b)},&m^2=Un+b,\ m>0,\ n\in[N],\\0,&\text{otherwise}.
 \end{cases}
\end{equation}

We first estimate the Fourier transform on reduced quadratic residue classes.
\begin{proposition}\label{lem:deep-restriction}
Let $w\ge3$ and fix $U$ divisible by $8$ and by every prime $p\le w$. For $b\in R_U^\times$, the following hold.
\begin{enumerate}[label=(\arabic*),ref=\thetheorem(\arabic*),leftmargin=*,itemsep=3pt,topsep=3pt]
\item\label{lem:deep-restriction:part1} For $N\ge N_0(U)$,
\begin{equation}\label{eq:deep-pseudorandom}
 \begin{aligned}
 \|\widehat\nu_{U,b}-\widehat{\one_{[N]}}\|_{L^\infty(\T)}&\le C_1w^{-1/2}N+o_U(N),\\
 \sup_{|f|\le\nu_{U,b}}\|\widehat f\|_{L^5(\T)}^5&\le M_1N^4.
 \end{aligned}
\end{equation}
Here $C_1,M_1$ are absolute.
\item\label{lem:deep-restriction:part2} For fixed $r>4$ and $N\ge N_0(U,r)$,
\begin{equation}\label{eq:deep-general-restriction}
 \sup_{|f|\le\nu_{U,b}}\|\widehat f\|_{L^r(\T)}\le C_rN^{1-1/r},
\end{equation}
where $C_r$ depends only on $r$.
\end{enumerate}
\end{proposition}

See Appendix~\ref{app:restriction-proof-5}.

\begin{lemma}\label{lem:square-mass}
Fix $W$ and take the standard representative $0\le b<W$ of $b\in R_W$. Let $X\ge10W$, $N=\lfloor X^2/W\rfloor-1$, and let $f_b$ be the restriction of $\nu_{W,b}$ in~\eqref{eq:ordinary-nu} to a subset of positive roots. Write
\[
 r_b=\min\left\{1,\frac{\#\{m\text{ selected}:m^2=Wn+b,\ n\in[N]\}}{\mu_W(b)X}\right\},\quad
 a_b=\frac{1}{N}\sum_{n=1}^N f_b(n).
\]
Then
\[
 a_b\ge r_b^2-O\Bigl(\frac{W}{X}\Bigr),\qquad a_b\le1+O\Bigl(\frac{W}{X}\Bigr),
\]
with an absolute implicit constant.
\end{lemma}

\begin{proof}
We use the partial summation estimate~\eqref{eq:common-root-mass} proved in Section~\ref{pr:E1} below. Take $\lambda=\sum_{m>0,\ m^2\equiv b\,(W)}\delta_m$ and $\rho=\mu_W(b)$. Periodic counting gives
\[
 \begin{gathered}
 |\lambda([0,t])-\rho t|\le N_W(b)=W\rho\quad(0\le t\le X),\\
 W\le X^2-WN<2W.
 \end{gathered}
\]
Since $W\rho=N_W(b)$, the weight in~\eqref{eq:common-root-mass} is $f_b$. Take $\varepsilon_1=W/X$ and use $f_b\le\nu_{W,b}$ for the upper bound.
\end{proof}

We now show that the Fourier estimates hold on a set of quadratic residue classes of root measure arbitrarily close to one.
\begin{proposition}\label{prop:deep-usable}
Fix $0<\xi,\eta<1$ and $r>4$. There are a modulus $W$ and a set $G\subseteq R_W$ with $\mu_W(R_W\setminus G)\le\xi$ such that for $N\ge N_0(W,\eta,r)$ and all $b\in G$,
\[
 \|\widehat\nu_{W,b}-\widehat{\one_{[N]}}\|_{L^\infty(\T)}\le\eta N,
 \qquad \sup_{|f|\le\nu_{W,b}}\|\widehat f\|_{L^r(\T)}\le C_rN^{1-1/r}.
\]
\end{proposition}

\begin{proof}
Choose an integer $t\ge2$ with $\sum_{n=2}^\infty n^{-t}<\xi$ to bound the mass discarded, independently of the number of primes. Choose $w\ge3$ with $C_1 w^{-1/2}<\eta/2$ to bound the Fourier discrepancy on the retained fibres. Define
\[
 W=2^{2t+3}\prod_{3\le p\le w}p^{2t+1},\qquad
 G=\{b\in R_W:v_p(b)=2s_p,\ s_p\in\{0,\ldots,t-1\}\ (p\le w)\}.
\]
For uniform $x\in\Z_W$, the event $x^2\notin G$ implies $p^t\mid x$ for some $p\le w$. Hence
\[
 \mu_W(R_W\setminus G)\le\sum_{\substack{p\in\PP\\p\le w}}p^{-t}<\xi.
\]
For $b\in G$, put
\[
 d=\prod_{p\le w}p^{s_p},\quad U=\frac{W}{d^2},\quad b'=\frac{b}{d^2}.
\]
Since $s_p\le t-1$, we have $b'\in R_U^\times$ and
\[
 v_p(U)=v_p(W)-2s_p\ge
 \begin{cases}5,&p=2,\\3,&3\le p\le w.\end{cases}
\]
In particular $8\mid U$ and every prime up to $w$ divides $U$, as required in Proposition~\ref{lem:deep-restriction}. By~\eqref{eq:root-scale},
\[
 N_W(b)=dN_U(b'),\qquad
 m^2=Wn+b\iff \exists u\ (m=du,\ u^2=Un+b').
\]
Cancelling $d$ gives
\[
 \nu_{W,b}(n)=\nu_{U,b'}(n)\qquad(n\in[N]).
\]
By~\eqref{eq:deep-pseudorandom}, the discrepancy on each retained fibre is bounded by $C_1w^{-1/2}N+o_U(N)$. Take $N$ large enough to absorb the errors and apply~\eqref{eq:deep-general-restriction} for the finitely many $U$.
\end{proof}

\subsection{Square weights and counting mass}\label{pr:E1}
Removing the Jacobian introduces a decreasing factor $\ll(N/u)^{1/2}$. Partial summation using the estimates on initial intervals preserves both estimates since $1/2<1-1/r<1$ for $r>2$.
\begin{lemma}\label{lem:decreasing-weight-transfer}
Let $\nu:\mathbb N\to[0,\infty)$, $r>1$, $s=1-1/r$ and $0\le a<s$. Suppose that for some $\eta\ge0$, $C_r>0$ and all sufficiently large integers $L$,
\[
 \|\widehat{(\nu-1)\one_{[L]}}\|_{L^\infty(\T)}\le\eta L+o(L),\qquad
 \sup_{|g|\le\nu\one_{[L]}}\|\widehat g\|_{L^r(\T)}\le C_r L^s.
\]
If $H>0$ and $h_N$ is nonnegative decreasing on $[N]$, with $h_N(u)\le H(N/u)^a$, then
\[
 \begin{aligned}
 \|\widehat{h_N(\nu-1)\one_{[N]}}\|_{L^\infty(\T)}&\ll_{a,H}\eta N+o(N),\\
 \sup_{|f|\le h_N\nu\one_{[N]}}\|\widehat f\|_{L^r(\T)}&\ll_{a,H,r} C_r N^s+o(N^s).
 \end{aligned}
\]
For fixed arithmetic parameters the errors are uniform over any fixed finite set of fibres.
\end{lemma}
\begin{proof}
Set $h_N(N+1)=0$ and $d_L=h_N(L)-h_N(L+1)\ge0$. For $b>a$, partial summation gives
\begin{equation}\label{eq:abel-power}
 \sum_{L=1}^{N}d_L L^b
 =\sum_{L=1}^{N}h_N(L)(L^b-(L-1)^b)\le\frac{bH}{b-a}N^b.
\end{equation}
Here $h_N(L)(L^b-(L-1)^b)\le bHN^a\int_{L-1}^L x^{b-1-a}\,dx$. Given $\varepsilon>0$, take $L_0$ so that both hypotheses hold for $L\ge L_0$, with discrepancy at most $(\eta+\varepsilon)L$. Since
\[
 h_N\one_{[N]}=\sum_{L=1}^N d_L\one_{[L]},\qquad
 \sum_{1\le L<L_0}d_L\le h_N(1)\le HN^a,
\]
the triangle inequality gives, for $f=h_Ng$ with $|g|\le\nu$,
\[
 \begin{aligned}
 \|\widehat{h_N(\nu-1)\one_{[N]}}\|_{L^\infty(\T)}
 &\le(\eta+\varepsilon)\sum_{L=L_0}^{N}d_L L+O_{\nu,L_0,H}(N^a),\\
 \|\widehat f\|_{L^r(\T)}
 &\le C_r\sum_{L=L_0}^{N}d_L L^s+O_{\nu,L_0,H}(N^a).
 \end{aligned}
\]
Apply~\eqref{eq:abel-power} with $b=1,s$ and use $a<s<1$. Let $\varepsilon\downarrow0$ for the discrepancy.
\end{proof}

Fix $W,b$ with $0\le b<W$ and put
\[
 I=\{m\in\mathbb N:m^2=Wn+b,\ n\in[N]\}.
\]
Take $X^2-WN\in[W,2W]$, $X\ge10W$, and write $Y=\sqrt{WN}$. Suppose the measure $\lambda$ on positive roots is supported on the given root fibre, with $\rho>0$ and
\[
 |\lambda([0,t])-\rho t|\le \varepsilon_1\rho X\quad(0\le t\le X),\qquad \varepsilon_1\ge \frac{W}{X}.
\]
For a selected set $A$ of roots, put $r=\min(1,\lambda(A\cap I)/(\rho X))$ and take the weight $f(n)=2m\lambda(\{m\})/(W\rho)$ for $m\in A\cap I$, zero otherwise. Write $f_{\rm full}$ for the weight with all roots in $I$. The intervals omitted from $[0,X]$ have total length $O(W)$, hence mass $O(\rho W+\varepsilon_1\rho X)$. Apply Lemma~\ref{lem:first-moment} to the selected roots and to the full measure. Since $Y^2/X^2=1+O(W/X^2)$ and $W/X\le\varepsilon_1$, this gives
\begin{equation}\label{eq:common-root-mass}
 \frac{1}{N}\sum_{n=1}^{N}f(n)=\frac{1}{\rho Y^2}\int_{A\cap I}2t\,d\lambda(t)\ge r^2-O(\varepsilon_1),\qquad
 \frac{1}{N}\sum_{n=1}^{N}f_{\rm full}(n)=1+O(\varepsilon_1).
\end{equation}
For $u\in[N]$,
\[
 \int_u^{u+1}\frac{\sqrt N}{2\sqrt v}\,dv
 \le h_{W,N,b}(u)
 \le \frac12\sqrt{\frac{N}{u}}
 \le\omega_N(u).
\]
Consequently
\[
 \|\omega_N-h_{W,N,b}\|_{\ell^1(\Z)}
 =N-\sum_{u=1}^N h_{W,N,b}(u)
 \le N-\sqrt N(\sqrt{N+1}-1)\le\sqrt N.
\]
On the support of $f$, $h_{W,N,b}(n)=Y/(2m)$, so
\begin{equation}\label{eq:common-count-mass}
 \frac{1}{N}\sum_{n=1}^{N}h_{W,N,b}(n) f(n)=\frac{\lambda(A\cap I)}{\rho Y}.
\end{equation}
If the majorant $\nu$ satisfies the hypotheses on initial intervals in Lemma~\ref{lem:decreasing-weight-transfer} with error coefficient $\eta$ and restriction exponent $r>2$, the counting majorant $\widetilde\nu=h_{W,N,b}\nu$ satisfies
\begin{equation}\label{eq:common-count-fourier}
 \|\widehat{\widetilde\nu}-\widehat\omega_N\|_{L^\infty(\T)}\ll\eta N+o(N),\quad
 \sup_{|g|\le\widetilde\nu}\|\widehat g\|_{L^r(\T)}\ll_r C_r N^{1-1/r}+o(N^{1-1/r}).
\end{equation}
Apply Lemma~\ref{lem:decreasing-weight-transfer} with $a=H=1/2<1-1/r$. For the first estimate, extend $h_{W,N,b}$ by zero as in~\eqref{eq:square-count-weight} and use
\[
 \|\widehat{\widetilde\nu}-\widehat\omega_N\|_\infty
 \le\|\widehat{h_{W,N,b}(\nu-1)}\|_\infty+\|h_{W,N,b}-\omega_N\|_{\ell^1}.
\]

\begin{lemma}\label{lem:prime-square-mass}
Fix $W$ as above. For $A\subseteq\PP$ and $b\in R_W^\times$ put $N=\lfloor X^2/W\rfloor-1$ and write
\[
\begin{gathered}
 n_{A,b}=|\{p\in A:p^2=Wn+b,\ n\in[N]\}|,\\
 r_{A,b}=\min\left\{1,\frac{V_W\log X}{X}n_{A,b}\right\},\qquad
 a_{A,b}=\frac{1}{N}\sum_{n=1}^Nf_{A,b}(n).
\end{gathered}
\]
For some $\varepsilon_W(X)\to0$ as $X\to\infty$, uniformly in $A,b$,
\begin{gather*}
 a_{A,b}\ge r_{A,b}^2-\varepsilon_W(X),\qquad a_{A,b}\le1+\varepsilon_W(X),\\
 \frac{1}{V_W}\sum_{b\in R_W^\times}r_{A,b}
 \ge\frac{|A\cap[1,X]|}{\pi(X)}-\varepsilon_W(X).
\end{gather*}
For $A=\PP$, $a_{A,b}=1+o_W(1)$ uniformly in $b$.
\end{lemma}

\begin{proof}
Take
\[
 \lambda=\sum_{\substack{p\in\PP\\p^2\equiv b\,(W)}}(\log p)\delta_p,\qquad
 \rho=\frac{1}{V_W}.
\]
By~\eqref{eq:common-prime-prefix} take $\varepsilon_1=o_W(1)$ with $\varepsilon_1\ge W/X$. Uniformly in $A$,
\[
 0\le n_{A,b}\log X-\lambda(A\cap I)
 \le\sum_{\substack{p\le X\\p^2\equiv b\,(W)}}\log\Bigl(\frac{X}{p}\Bigr)=o_W(X).
\]
Hence $r=r_{A,b}+o_W(1)$ in~\eqref{eq:common-root-mass}, giving the fibre bounds. By Lemma~\ref{lem:pnt-ap}, $V_W n_{\PP,b}\log X/X=1+o_W(1)$, so truncation at one changes the average by $o_W(1)$ and
\[
 \frac{1}{V_W}\sum_{b\in R_W^\times} r_{A,b}\ge\frac{\log X}{X}\sum_{b\in R_W^\times} n_{A,b}-o_W(1)
 =\frac{|A\cap[1,X]|}{\pi(X)}-o_W(1).
\]
The count omits only the endpoint intervals and primes dividing $W$. The change of normalization uses $\pi(X)\log X/X\to1$, so all these errors are uniform in $A$.
\end{proof}

For prime squares we now remove the factor proportional to the root from the original weights and obtain the following estimates.
\begin{proposition}\label{prop:prime-count-weight}
Let $A\subseteq\PP$, $W=24Q$, $Q=\prod_{5\le p<w}p$, and choose representatives $1\le b<W$ for $b\in R_W^\times$. On $[N]$ define
\[
 \widetilde f_{A,b}(t)=\frac{V_W}{W}\sqrt{WN}\log p
 \quad (Wt+b=p^2,\ p\in A),
\]
with zero elsewhere. Write $\widetilde\nu_{W,b}^{\PP}=\widetilde f_{\PP,b}$ and $m_{A,b}=\E_{[N]}\widetilde f_{A,b}$. For sufficiently large fixed $w$, as $N\to\infty$,
\begin{gather*}
 0\le m_{A,b}\le1+o(1),\qquad
 \E_{R_W^\times}m_{A,b}\ge\underline d_{\PP}(A)-o(1),\\
 \|\widehat{\widetilde\nu_{W,b}^{\PP}}-\widehat\omega_N\|_{L^\infty(\T)}\ll w^{-1/4}N+o_W(N),\qquad
 \|\widehat{\widetilde f_{A,b}}\|_{L^r(\T)}\ll_r N^{1-1/r}\quad(4<r<5).
\end{gather*}
The errors are uniform over $b$ for fixed $W$. The restriction constants depend only on $r$.
\end{proposition}
\begin{proof}
The weights in~\cite[Section~6.1]{LaceyEtAl2026} satisfy
\[
 \widetilde f_{A,b}=h_{W,N,b}f_{A,b},\qquad
 \widetilde\nu_{W,b}^{\PP}=h_{W,N,b}\nu_{W,b}^{\PP}.
\]
For fixed $W$, Proposition~\ref{prop:prime-square-restriction} applies at every sufficiently large prefix length $L$. Thus~\eqref{eq:common-count-fourier} gives both Fourier estimates. Put $X=\sqrt{W(N+1)}$, $Y=\sqrt{WN}$, $\rho=1/V_W$ and $I=\{m\in\mathbb N:m^2=Wn+b,\ n\in[N]\}$. By~\eqref{eq:common-count-mass} and~\eqref{eq:common-prime-prefix},
\[
 m_{A,b}=\frac{V_W}{Y}\sum_{p\in A\cap I}\log p\le1+o_W(1).
\]
Averaging omits only the endpoints and primes dividing $W$. By~\eqref{eq:common-prime-prefix} with all prime classes,
\begin{align*}
 \E_{R_W^\times}m_{A,b}
 &=\frac1Y\sum_{\substack{p\in A\\p\le X}}\log p+o_W(1)\\
 &=\frac{|A\cap[1,X]|}{\pi(X)}+o_W(1)
 \ge\underline d_{\PP}(A)-o_W(1).\qedhere
\end{align*}
\end{proof}

The corresponding counting weights for ordinary squares satisfy the following estimates.
\begin{proposition}\label{lem:ordinary-five-nu}
Fix $\xi,\eta>0$ and $4<r<5$. There exist a fixed modulus $W$ and $G\subseteq R_W$ with $\mu_W(R_W\setminus G)<\xi$, such that for sufficiently large $N$ and $b\in G$ the weight
\[
 \widetilde\nu_{W,b}(u)=\frac{\sqrt{WN}}{N_W(b)}
 \one_{\{u\in[N],\ Wu+b=a^2,\ a\in\mathbb N\}}
\]
satisfies
\[
 \|\widehat{\widetilde\nu}_{W,b}-\widehat\omega_N\|_{L^\infty(\T)}\le\eta N,
 \qquad \sup_{|f|\le\widetilde\nu_{W,b}}\|\widehat f\|_{L^r(\T)}\le C_rN^{1-1/r},
\]
where $C_r$ is independent of $W$.
\end{proposition}
\begin{proof}
Let $C_*\ge1$ be the discrepancy constant in~\eqref{eq:common-count-fourier}. Apply Proposition~\ref{prop:deep-usable} with $\xi'=\min(1,\xi)/2$ and $\eta'=\min(1/2,\eta/(2C_*))$. On each retained fibre $\widetilde\nu_{W,b}=h_{W,N,b}\nu_{W,b}$, so~\eqref{eq:common-count-fourier} gives
\[
 \|\widehat{\widetilde\nu}_{W,b}-\widehat\omega_N\|_\infty
 \le C_*\eta'N+o_W(N)\le\frac12\eta N+o_W(N).
\]
For fixed $W$ absorb the errors in both estimates by increasing $N$.
\end{proof}

\section{Obstructions and further questions}\label{sec:obstructions}
For the lower bound on $d_5$ use the example in~\cite[Section~8]{LaceyEtAl2026}. By the Chinese remainder theorem identify $R_{385}^{\times}$ with $R_5^{\times}\times R_7^{\times}\times R_{11}^{\times}$. Put
\[
 S=(\{4\}\times R_7^{\times}\times R_{11}^{\times})
 \cup(\{1\}\times\{1\}\times R_{11}^{\times})
 \cup\{(1,4,1)\}.
\]
Suppose five elements of $S$ sum to $(3,3,3)$. Let $k$ count those with first coordinate $1$ and $r$ those equal to $(1,4,1)$. Reducing first modulo $5$ and then modulo $7$ gives
\begin{align*}
 k+4(5-k)\equiv3\pmod5 &\implies k=4,\\
 (3-(4+3r))\bmod7\in\{1,2,4\} &\implies r\in\{3,4\}.
\end{align*}
Removing three copies of $(1,4,1)$ leaves two reduced quadratic residues summing to zero modulo $11$, contrary to $-1\notin R_{11}^\times$.

Take $A=\{p\in\PP:p>11,\ p^2\bmod385\in S\}$. By Lemma~\ref{lem:pnt-ap}, $p^2\bmod385$ is equidistributed on $R_{385}^\times$. Since $773\equiv3\pmod{385}$ and $773\equiv5\pmod{24}$, we have
\[
 \underline d_{\PP}(A)=\frac{|S|}{|R_{385}^\times|}=\frac{15+5+1}{30}=\frac7{10},
 \qquad 5A^2\cap(773+9240\Z)=\varnothing.
\]

\paragraph{At most four ordinary squares.}
If $8\mid\sum_{i=1}^4x_i^2$, reduction modulo $4$ shows that the number of odd roots is divisible by four. Four odd roots would give $4\bmod8$, so all four roots are even. Dividing by four and iterating gives
\[
 \sum_{i=1}^4x_i^2\equiv0\pmod{2^{2j+1}}
 \quad\Longrightarrow\quad 2^j\mid x_i\quad(1\le i\le4).
\]
For $j\ge1$, put $A_j=\{a\in\mathbb N:2^j\nmid a\}$. Padding shorter sums with zeros gives
\[
 d(A_j)=1-2^{-j},\qquad
 kA_j^2\cap2^{2j+1}\mathbb N=\varnothing,\qquad
 \overline d(kA_j^2)\le1-2^{-2j-1}\quad(1\le k\le4).
\]
Given any $\delta<1$, choose $j$ with $d(A_j)>\delta$. Then $kA_j^2$ omits every multiple of $2^{2j+1}$ for each $1\le k\le4$. Thus no density threshold below one suffices for four or fewer ordinary square summands.

\paragraph{Integral and fractional hitting sets.}
Let $S$ be a nonempty finite set of residues, with a probability measure $\mu$ positive on $S$, and fix a target $t$ having a representation as a sum of five elements of $S$. Write $\mathcal H_t$ for the family of supports of such representations, with repeated entries counted only once. Put
\begin{align*}
 \tau_\mu&=\min\{\mu(B):B\subseteq S,\ B\cap E\ne\varnothing\ (E\in\mathcal H_t)\},\\
 \tau_\mu^*&=\min\Bigl\{\sum_{x\in S}\mu(x)w_x:w_x\ge0,\
             \sum_{x\in E}w_x\ge1\ (E\in\mathcal H_t)\Bigr\}.
\end{align*}
Since $t\notin5A$ exactly when $S\setminus A$ meets every support,
\[
 \max_{A\subseteq S,\ t\notin5A}\mu(A)=1-\tau_\mu,\qquad
 0<\tau_\mu^*\le\tau_\mu.
\]

Now choose a random representation with support $E$ and suppose
\[
 \Pr(x\in E)\le C\mu(x)\qquad(x\in S).
\]
By the union bound, $t\in5A$ if $C\mu(S\setminus A)<1$. Linear programming duality gives
\begin{equation}\label{eq:fractional-hitting-dual}
 \tau_\mu^*=\max\Bigl\{\sum_{E\in\mathcal H_t}u_E:u_E\ge0,\
                 \sum_{E\in\mathcal H_t:x\in E}u_E\le\mu(x)\ (x\in S)\Bigr\}.
\end{equation}
For support probabilities $p_E$, the choice $u_E=p_E/C$ is feasible in~\eqref{eq:fractional-hitting-dual}. Conversely, normalize an optimizer by $p_E=u_E/\tau_\mu^*$ and choose one representation per support. Thus
\[
 C_{\min}=\frac{1}{\tau_\mu^*},\qquad
 C_{\min}\mu(S\setminus A)<1\iff\mu(A)>1-\tau_\mu^*.
\]

For $S=R_{24}$ and $t=9$, the complement of $\{1,4,9,16\}$ is a hitting set of $\mu_{24}$-measure $1/6$ by Section~\ref{sec:intro}. Project the distribution of Appendix~\ref{sec:ordinary-five-check} for $9\bmod96$ by reduction $\pi$ modulo $24$. If $E'$ is the original support, then for $x\in R_{24}$
\[
 \Pr(x\in\pi(E'))\le\sum_{y\in R_{96}:\pi(y)=x}\Pr(y\in E')
 \le6\sum_{y\in R_{96}:\pi(y)=x}\mu_{96}(y)=6\mu_{24}(x).
\]
Hence
\[
 \frac16\le\tau_{\mu_{24}}^*\le\tau_{\mu_{24}}\le\frac16.
\]

\paragraph{\texorpdfstring{$q=35$.}{q = 35.}}
Now take $S=R_{35}^\times$ with uniform measure $\mu$ and $t=7$. Denote the elements of $S$ by $a,b,c,d,e,f$ in the order given by the Chinese remainder theorem
\[
 (1,1),(1,2),(1,4),(4,1),(4,2),(4,4).
\]
Reduction modulo $5$ forces one summand $x\in\{a,b,c\}$. If $d,e,f$ occur $i,j,k$ times, then
\[
 i+j+k=4,\qquad j+3k\equiv-4-x\pmod7,
\]
where $x$ is read modulo $7$. Taking $0\le k\le4$ and $0\le j\le4-k$ gives, up to permutation,
\[
 addee,\quad adfff,\quad bddde,\quad beeff,\quad cddff,\quad ceeef.
\]
Each $E\in\mathcal H_7$ contains two of $d,e,f$. Summing the six constraints for a fractional hitting set gives
\[
 6\le\sum_{E\in\mathcal H_7}\sum_{x\in E}w_x
 =2(w_a+w_b+w_c)+4(w_d+w_e+w_f)\le4\sum_{x\in S}w_x.
\]
Equality holds for $w_d=w_e=w_f=1/2$ and the other weights zero. The pair $\{d,e\}$ meets every support, but no singleton does. Thus
\[
 \tau_\mu=\frac13,\qquad \tau_\mu^*=\frac14,
 \qquad \tau_\mu-\tau_\mu^*=\frac1{12}.
\]
The uniform distribution on the six representations attains $C=4$. The union bound requires $|A|/6>3/4$, whereas the sharp threshold is $2/3$. Both strict inequalities give $|A|\ge5$ despite the gap $\tau_\mu-\tau_\mu^*=1/12$.

\paragraph{The two truncation conditions.}
At $\alpha=251/336$ the bounds in Theorem~\ref{prop:weightedlocal} are
\[
 \frac{19\alpha-14}{5}=\frac{13}{336}<\frac1{21},\qquad
 8\alpha-\frac32=\frac{94}{21}.
\]
If Lemma~\ref{lem:weightedtrim} holds with minimum $13/336$ and the same weighted threshold, then $d_5\le251/336$.

The local induction and interval estimates above fail to give the threshold $7/10$. At centre $c=7/10$ the obstruction modulo $5$ in Section~\ref{app:terminal} requires
\[
 \frac{3+\kappa}{3+2\kappa}\le\frac7{10}
 \quad\Longleftrightarrow\quad \kappa\ge\frac94.
\]
For the induction with this cone, the estimates modulo $p\ge11$ and modulo $35$ use the same $\kappa$, whereas Proposition~\ref{prop:coup} gives the local estimate for $1\le\kappa\le5/3$ by $h_\kappa\ge h_{5/3}$. Moreover the example modulo $5$ with target $2$ attains
\[
 \sum_{i=1}^5 f(x_i)+\frac32\max_{1\le i\le 5} f(x_i)=8\alpha-\frac32
 =\frac{41}{10}<\frac{94}{21}\qquad\Bigl(\alpha=\frac{7}{10}\Bigr).
\]
By continuity the strict inequality also holds in a right neighbourhood of $7/10$.

\appendix

\section{Finite covering systems and truncation estimates}\label{sec:integer}
The proofs reduce to the following $177\,705$ integer systems, all of which have integer solutions.
\begin{center}\small
\begin{tabular*}{\linewidth}{@{\extracolsep{\fill}}llllr@{}}\toprule
Section & Modulus & Index & $D$ & Systems\\\midrule
\ref{sec:root-numerical} & $5$ & Sorted $(z_i,h_i)$ and unit permutations & $60$ & $1\,320$\\
\ref{sec:root-numerical} & $7$ & Sorted $(z_i,h_i)$ and unit permutations & $840$ & $176\,256$\\
\ref{sec:ordinary-five-check} & $96$ & $0\le t<96$ & $4$ & $96$\\
\ref{sec:local-integer} & $p$ & $p\in\{11,13,17,19,23,29\}$ & see~\ref{sec:local-integer} & $6$\\
\ref{sec:terminal-integer} & $35$ & Support sizes $(s_1,\ldots,s_5)$ & $180$ & $27$\\\midrule
Total &&&& $177\,705$\\\bottomrule
\end{tabular*}
\end{center}

\subsection{\texorpdfstring{$p=5,7$}{p = 5, 7}}\label{sec:root-numerical}
Suppose that a function $V$ has a lower bound $Q_e$ on each of several sets $C_e$. If the sets intersect, the sum of $|C_e|Q_e$ counts some elements more than once. To obtain a lower bound we use the following lemma.
\begin{lemma}\label{lem:rank-hall}
Let $G$ be a finite abelian group of order $q$, $V:G\to[0,\infty)$ and $\mathcal E$ a finite set. For $e\in\mathcal E$ let $C_e\subseteq G$ and $0\le Q_e\le V(t)$ for all $t\in C_e$. Let $D>0$ and $m_e\ge0$. We call the inequalities
\begin{equation}\label{eq:rank-hall}
 \sum_{\substack{e\in\mathcal E\\C_e\subseteq T}}m_e\le D|T|\qquad(T\subseteq G)
\end{equation}
the Hall condition for the weights $m_e$ and $D$. It requires that the total weight of the sets contained in any $T$ be at most $D|T|$.
\begin{enumerate}[label=(\arabic*),ref=\thetheorem(\arabic*),leftmargin=*,itemsep=3pt,topsep=3pt]
\item\label{lem:rank-hall:part1} If the Hall condition holds, then
\[
 \E_{t\in G} V(t)\ge\frac{1}{qD}\sum_{e\in\mathcal E} m_eQ_e.
\]
\item\label{lem:rank-hall:part2} If $|C_e|\ge c_e$, it suffices to check $\sum_{\substack{e\in\mathcal E\\c_e\le h}}m_e\le Dh$ for integers $0\le h\le q$.
\item\label{lem:rank-hall:part3} Write $P$ for the set of nonnegative vectors satisfying \eqref{eq:rank-hall} with $D=1$. Then
\[
 \max_{x\in P}\sum_{e\in\mathcal E} x_e Q_e=\sum_{t\in G}\max_{e\in\mathcal E:t\in C_e}Q_e,
\]
where an empty maximum is zero.
\end{enumerate}
\end{lemma}
\begin{proof}
For $u\ge0$ take $T=\{t\in G:V(t)>u\}$. Since $Q_e>u$ implies $C_e\subseteq T$, \eqref{eq:rank-hall} gives
\[
 \begin{aligned}
 D\sum_{t\in G} V(t)&=D\int_0^\infty|\{t\in G:V(t)>u\}|\,du\\
 &\ge\int_0^\infty\sum_{\substack{e\in\mathcal E\\Q_e>u}}m_e\,du=\sum_{e\in\mathcal E} m_eQ_e.
 \end{aligned}
\]
The sufficient condition follows from $C_e\subseteq T\Rightarrow c_e\le|T|$.
For the equality apply the bound to $V(t)=\max_{e\in\mathcal E:t\in C_e}Q_e$. Conversely, assign each covered target to a covering set attaining the maximum, and let $x_e$ count the targets assigned to $e$. Then $x\in P$ and equality follows.
\end{proof}
\begin{optimalnote}
The Hall condition is the condition for a flow of $m_e$ from each $e$ to the elements $t\in C_e$, with capacity $D$ at each $t$. By the max-flow min-cut theorem (see~\cite{Schrijver2003}), feasibility is equivalent to
\[
 \sum_{e\in F}m_e\le D\left|\bigcup_{e\in F}C_e\right|\qquad(F\subseteq\mathcal E).
\]
Indeed, \eqref{eq:rank-hall} implies this on taking $T=\bigcup_{e\in F}C_e$; conversely, take $F=\{e:C_e\subseteq T\}$. In (3) we maximize a linear function subject to these inequalities. In the proof of Lemma~\ref{lem:root-small-sharp} the same weights must work at all vertices of each region of ordered function values. Fixing $D$ gives an integer system; the extra vertex inequalities need not preserve integrality.
\end{optimalnote}

Partition $[0,1]$ at $0=a_0<\cdots<a_m=1$. For $1=v_1\ge\cdots\ge v_n\ge0$, prescribe a closed subinterval $[a_{j-1},a_j]$ with $1\le j\le m$ for each of $v_2,\ldots,v_n$, with the indices $j$ nonincreasing. For each $j$, the consecutive entries assigned to $[a_{j-1},a_j]$ can be written as $a_{j-1}+(a_j-a_{j-1})y_i$ ($1\le i\le l$), where $1=y_0\ge y_1\ge\cdots\ge y_l\ge y_{l+1}=0$. Then
\[
 y_i=\sum_{r=0}^l(y_r-y_{r+1})\one_{i\le r}\qquad(1\le i\le l).
\]
The coefficients $y_r-y_{r+1}$ are nonnegative and sum to one. Thus $(y_1,\ldots,y_l)$ is a convex combination of the vectors with $r$ initial entries equal to one and the other entries equal to zero ($0\le r\le l$). Combining these decompositions for the separate intervals gives a convex combination of vectors with entries in $\{a_0,\ldots,a_m\}$. In particular, partitioning at $\eta\in(0,1)$ gives the regions $v_h\ge\eta\ge v_{h+1}$, with $1\le h\le n$ and $v_{n+1}=0$.

We use the following lemma to handle the powers of $\lambda_j\ge1$ in the sum.
\begin{lemma}\label{lem:marked-capacity}
Fix integers $k\ge1$, $l\ge0$ and a finite index set $\mathcal E$. Let $K_i=\operatorname{conv}(V_i)$, with $V_i$ finite, let $N_i$ be nonnegative convex functions on $K_i$, and for $e\in\mathcal E$ let $a_e(\boldsymbol v)\ge0$ be separately affine on $\prod_{i=1}^k K_i$. For each $e\in\mathcal E$ fix $\boldsymbol E_e=(E_{e1},\ldots,E_{el})\in\R^l$, and fix $C\ge0$. Vector inequalities are understood coordinatewise. Suppose that on $\prod_{i=1}^k V_i$,
\[
 L:=\sum_{e\in\mathcal E} a_e(\boldsymbol v)\ge C\prod_{i=1}^k N_i(v_i),\qquad
 \sum_{e\in\mathcal E} a_e(\boldsymbol v)\boldsymbol E_e\ge\boldsymbol 0.
\]
Then for all $\boldsymbol v\in\prod_{i=1}^k K_i$ and $\lambda_j\ge1$ $(1\le j\le l)$,
\[
 \sum_{e\in\mathcal E} a_e(\boldsymbol v)\prod_{j=1}^l\lambda_j^{E_{ej}}
 \ge C\prod_{i=1}^k N_i(v_i).
\]
\end{lemma}
\begin{proof}
For $v_i\in V_i$ with $L>0$, the weighted arithmetic--geometric mean inequality bounds the left side below by
\[
 L\prod_{j=1}^l\lambda_j^{L^{-1}\sum_{e\in\mathcal E} a_e(\boldsymbol v)E_{ej}}\ge L.
\]
If $L=0$, the right side is zero. For fixed $\lambda_j$, the difference of the two sides is separately concave, so Lemma~\ref{lem:finite-concave-comparison} completes the proof.
\end{proof}

For the integer systems let $p=5$ or $7$ and $n=(p+1)/2$. For $1\le i\le3$ order $R_p$ as $a_{i,1},\ldots,a_{i,n}$ with $z_i\in[n]$ and $a_{i,z_i}=0$. Take $(b_0,D)=(20,60)$ at $5$ and $(14,840)$ at $7$. For $\boldsymbol j=(j_1,j_2,j_3)\in[n]^3$ put $a_i=a_{i,j_i}$ and $j=|\{i\in[3]:a_i\ne0\}|$. At $5$ let $\lambda_1,\ldots,\lambda_6$ denote the parameters $\lambda_i(a)$, indexed by the six pairs $(i,a)$ with $i\in[3]$ and $a\in R_5^\times$ in a fixed order. The pairs $(B,\boldsymbol E)$ used below are given by
\begin{center}\small
\begin{tabular}{@{}cll@{}}\toprule
$j$&$B$ at $5$&$\prod_{l=1}^6 \lambda_l^{E_l}$ at $5$\\\midrule
0&4&1\\
1&11&1\\
1&20&$\lambda_i(a_i)^{-2}$\\
2,3&20&$\prod_{i\in[3]:a_i\ne0}\lambda_i(a_i)$\\\bottomrule
\end{tabular}
\end{center}
For $j=1$ we have $11/20<6^{-1/3}$, since $6\cdot11^3<20^3$. For $p=7$ take $B=2,7,14,14$ for $j=0,1,2,3$, respectively, and $\boldsymbol E$ is empty.

By the convex decomposition above, the decreasing vectors with $h_i\in[n]$, $v_i(1)=16$ and $v_i(h_i)\ge9\ge v_i(h_i+1)$, where $v_i(n+1)=0$, are convex combinations of the vectors
\[
 (\underbrace{16,\ldots,16}_{s},\underbrace{9,\ldots,9}_{t-s},
  \underbrace{0,\ldots,0}_{n-t}),\qquad 1\le s\le h_i\le t\le n.
\]
Permute the functions so that $(z_1,h_1)\le(z_2,h_2)\le(z_3,h_3)$ in lexicographic order on $[1,n]^2$. In each row permute $R_p^\times$ independently in the remaining positions, even when pairs coincide. The number of systems is
\[
 \binom{n^2+2}{3}\bigl((n-1)!\bigr)^3
 =\begin{cases}1\,320,&p=5,\\176\,256,&p=7.\end{cases}
\]
Let $\mathcal W(\boldsymbol j)$ denote the admissible pairs for $\boldsymbol j$. In $\mathcal E$ take all triples $e=(\boldsymbol r_e,B_e,\boldsymbol E_e)$ with $\boldsymbol r_e=(r_{e1},r_{e2},r_{e3})\in[n]^3$, $B_e$ any listed coefficient for $p$, and $\boldsymbol E_e=(E_{e1},\ldots,E_{e6})\in\{-2,0,1\}^6$ at $5$ or the empty tuple at $7$. With vector inequalities read coordinatewise, let $C_e$ be the set
\begin{equation}\label{eq:marked-branch-union}
 \left\{\sum_{i=1}^3 a_{i,j_i}:1\le j_i\le r_{ei},\ \exists (B,\boldsymbol E)\in\mathcal W(\boldsymbol j): B\ge B_e,\ \boldsymbol E\ge\boldsymbol E_e\right\}.
\end{equation}
For each such choice the unknowns are integers $0\le m_e\le pD$ $(e\in\mathcal E)$ satisfying
\begin{gather*}
 \sum_{\substack{e\in\mathcal E\\C_e\subseteq T}}m_e\le D|T|\qquad(T\subseteq\Z_p),\\
 pL\ge K,\qquad \sum_{e\in\mathcal E} A_e\boldsymbol E_e\ge\boldsymbol 0,
\end{gather*}
where the last two inequalities hold simultaneously for all triples of the vectors with entries $0,9,16$ listed above, with
\begin{equation}\label{eq:root-int-common}
 \begin{aligned}
 S_i&=\sum_{j=1}^n(2-\one_{j=z_i})v_i(j)^{3/2},\\
 A_e&=m_eB_e\prod_{i=1}^{3} v_i(r_{ei}),\qquad L=\sum_{e\in\mathcal E} A_e,\\
 K&=\min\{j\in\Z_{\ge0}:j^3\ge(Db_0)^3(S_1S_2S_3)^2\}.
 \end{aligned}
\end{equation}
\begin{proof}[Proof of Lemma~\ref{lem:root-small-sharp}]
Let $p\in\{5,7\}$ and $r=3/2$. If any function vanishes identically, both sides are zero. By homogeneity, normalize each maximum to one with the norm ratios $\lambda_i(a)$ fixed. Order the residues as $a_{i,1},\ldots,a_{i,n}$ by decreasing $F_i$, where $n=(p+1)/2$, and put
\[
 v_i(j)=16F_i(a_{i,j}),\qquad a_{i,z_i}=0.
\]
Choose $h_i\in[n]$ with $v_i(h_i)\ge9\ge v_i(h_i+1)$, taking $v_i(n+1)=0$. Permute the functions together with their norm ratios so that the pairs $(z_i,h_i)$ are in lexicographic order. Take an integer solution $(m_e)_{e\in\mathcal E}$ of the corresponding system. Its inequalities hold for every choice of the three vertex vectors $v_1,v_2,v_3$.

Put $l=6$ at $5$ and $l=0$ at $7$. At $5$ write $\lambda_1,\ldots,\lambda_6$ for the six numbers $\lambda_i(a)$ with $i\in[3]$ and $a\in R_5^\times$, in the order used above; at $7$ the products over these ratios are empty. Each admissible pair $(B,\boldsymbol E)$ gives a lower bound $(B/b_0)\prod_{j=1}^l\lambda_j^{E_j}$ for the corresponding weight.

Let $V(t)$ denote the maximum at $t$ for the scaled functions in $T_5^\sharp$ or $T_7$. For $t\in C_e$, choose $j_i,B,\boldsymbol E$ as in~\eqref{eq:marked-branch-union}. Then $j_i\le r_{ei}$, while $B\ge B_e$ and $\boldsymbol E\ge\boldsymbol E_e$. Since $v_i$ decreases and $\lambda_j\ge1$,
\[
 V(t)\ge \frac{B_e}{b_0}\prod_{i=1}^3 v_i(r_{ei})\prod_{j=1}^l\lambda_j^{E_{ej}}\qquad(t\in C_e).
\]
Use Lemma~\ref{lem:rank-hall} and the notation $A_e,L,S_i,K$ of~\eqref{eq:root-int-common}. Then
\[
 \frac{\E_{t\in\Z_p}V(t)}{16^3}\ge
 \frac{1}{16^3pDb_0}\sum_{e\in\mathcal E} A_e\prod_{j=1}^l\lambda_j^{E_{ej}},\qquad
 \prod_{i=1}^3\|F_i\|_{L^r(\mu_p)}=\frac{(S_1S_2S_3)^{2/3}}{16^3p^2}.
\]
At each triple of vertices the system requires
\[
 L\ge \frac{K}{p}\ge \frac{Db_0}{p}\prod_{i=1}^3 S_i^{2/3},
 \qquad \sum_{e\in\mathcal E} A_e\boldsymbol E_e\ge\boldsymbol0.
\]
Since $A_e$ is multilinear and $S_i^{2/3}$ is a weighted $\ell^{3/2}$ norm, Lemma~\ref{lem:marked-capacity} with $a_e=A_e$, $N_i=S_i^{2/3}$ and $C=Db_0/p$ gives the comparison throughout the region.
\end{proof}

\subsection{\texorpdfstring{$q=96$}{q = 96}}\label{sec:ordinary-five-check}
For representations modulo $96$ we use the following lemma on probability distributions.
\begin{lemma}\label{lem:active-capacity}
Let $S$ be a finite nonempty set, $\mu$ a probability measure on $S$, $(X_1,\ldots,X_k)$ a random vector in $S^k$, and $I\subseteq[k]$. Suppose that for some $C>0$ and all $A\subseteq S$,
\[
 \Lambda(A):=\E\sum_{i\in I}\one_{X_i\in A}\le C\mu(A),\qquad
 \Xi(A):=\Pr(\exists i\in[k]:X_i\in A)\le C\mu(A).
\]
If $d:S\to[0,1]$ and $D=C\E_\mu d<1$, some realization satisfies $d(X_i)<1$ for every $i\in[k]$ and $\sum_{i\in I}d(X_i)\le D$.
\end{lemma}
\begin{proof}
Put $B=\{x\in S:d(x)=1\}$, $b=\mu(B)$ and $T=\{X_i\notin B\text{ for all }i\in[k]\}$. Then $\Pr(T)\ge1-Cb\ge1-D>0$. By the bound for $\Lambda$ on singletons,
\[
 \E\Bigl(\one_T\sum_{i\in I}d(X_i)\Bigr)
 \le\sum_{a\in S\setminus B}d(a)\Lambda(\{a\})\le C\int_{S\setminus B}d\,d\mu.
\]
Consequently,
\[
 \E\Bigl(\sum_{i\in I}d(X_i)\,\Bigm|\,T\Bigr)
 \le\frac{D-Cb}{1-Cb}\le D.
\]
Some outcome in $T$ attains a value at most $D$, as required.
\end{proof}

For each $t\in\Z_{96}$, take $\mathcal A_t$ as defined in Lemma~\ref{lem:selection96}. There are $96$ systems, one for each $t\in\Z_{96}$. The unknowns $m_{\boldsymbol a}\in\Z_{\ge0}$ $(\boldsymbol a\in\mathcal A_t)$ satisfy, for every $b\in R_{96}$,
\begin{gather*}
 \sum_{\boldsymbol a\in\mathcal A_t}m_{\boldsymbol a}=4,\\
 4\sum_{\boldsymbol a\in\mathcal A_t}m_{\boldsymbol a}\sum_{i=1}^4\one_{a_i=b}\le N_{96}(b),\\
 4\sum_{\boldsymbol a\in\mathcal A_t}m_{\boldsymbol a}\one_{\exists i\in[5]:a_i=b}\le N_{96}(b).
\end{gather*}

\begin{optimalnote}
For a fixed target $t$, assign probabilities $p_{\boldsymbol a}\ge0$ to its admissible representations $\boldsymbol a\in\mathcal A_t$, with $\sum_{\boldsymbol a\in\mathcal A_t}p_{\boldsymbol a}=1$. For $S=R_{96}$, $I=[4]$ and $\mu=\mu_{96}$, the hypotheses of Lemma~\ref{lem:active-capacity} reduce to the linear inequalities
\[
 \begin{aligned}
 \sum_{\boldsymbol a\in\mathcal A_t}p_{\boldsymbol a}\sum_{i\in I}\one_{a_i=b}&\le C\mu(b),\\
 \sum_{\boldsymbol a\in\mathcal A_t}p_{\boldsymbol a}\one_{\exists i\in[5]:a_i=b}&\le C\mu(b)\qquad(b\in S).
 \end{aligned}
\]
For a function $g:S\to[0,1]$, the first inequality bounds the expected sum of $1-g(a_i)$ over $i\in I$, and the second bounds the probability that some $g(a_i)$ vanishes. Here $C=6$ and $p_{\boldsymbol a}=m_{\boldsymbol a}/4$.
\end{optimalnote}

\begin{proof}[Proof of Lemma~\ref{lem:selection96}]
Take a solution of the system for $t$ and choose $(X_1,\ldots,X_5)=\boldsymbol a$ with probability $m_{\boldsymbol a}/4$. Define $\Lambda,\Xi$ as in Lemma~\ref{lem:active-capacity}, with $I=[4]$. Dividing the two capacity bounds by $16$ gives
\[
 \max\{\Lambda(\{b\}),\Xi(\{b\})\}\le \frac{N_{96}(b)}{16}=6\mu_{96}(b)\qquad(b\in R_{96}).
\]
By additivity of $\Lambda$ and subadditivity of $\Xi$ the bounds hold for every subset of $R_{96}$. Lemma~\ref{lem:active-capacity} with $I=[4]$, $d=1-g$ and $C=6$ gives a representation $\sum_{i=1}^{5} a_i\equiv t\pmod{96}$ with
\[
 g(a_i)>0\quad(1\le i\le5),\qquad \sum_{i=1}^4(1-g(a_i))\le6(1-\alpha)<1.
\]
\end{proof}

\subsection{\texorpdfstring{$p\in\{11,13,17,19,23,29\}$}{p = 11, 13, 17, 19, 23, 29}}\label{sec:local-integer}
With $\mathcal C_k(S)$ as in Section~\ref{sec:ranktransport}, take $S=R_p^\times$, $n=|S|$ and $k=5$, with $D$ chosen as follows.
\[
 \begin{array}{@{}c|rrrrrr@{}}
 p & 11 & 13 & 17 & 19 & 23 & 29\\
 D & 14 & 4 & 16 & 6 & 4 & 6
 \end{array}
\]
There are six systems. For each prime the unknowns are $m_{\boldsymbol r}\in\Z_{\ge0}$ for $\boldsymbol r\in\mathcal C_5^\uparrow(S)$, that is, the tuples in $\mathcal C_5(S)$ with $r_1\le\cdots\le r_5$. The constraints are
\begin{gather*}
 \sum_{\boldsymbol r\in\mathcal C_5^{\uparrow}(S)}m_{\boldsymbol r}=D,\\
 (3n+2j)\sum_{\boldsymbol r\in\mathcal C_5^{\uparrow}(S)}m_{\boldsymbol r}\sum_{i=1}^5\one_{r_i\le j}
 \ge25Dj\qquad(1\le j<n).
\end{gather*}

Let us now complete the proof of Proposition~\ref{prop:coup}. Take a solution of the system for $p$. Choose $\boldsymbol r$ with probability $m_{\boldsymbol r}/D$ and permute its coordinates uniformly to obtain $\boldsymbol J$. Each tuple belongs to $\mathcal C_5(S)$, since the covering condition is invariant under permutation. For each $i\in[5]$ and $1\le j<n$, the last inequality above gives
\[
 \Pr(J_i\le j)=\frac1{5D}\sum_{\boldsymbol r\in\mathcal C_5^\uparrow(S)}m_{\boldsymbol r}\sum_{l=1}^5\one_{r_l\le j}\ge\frac{5j}{3n+2j}.
\]
For the functions and target in Proposition~\ref{prop:coup}, order each copy of $S$ by decreasing function values. The covering condition ensures that the selected sets contain a representation of the target. Lemma~\ref{lem:weightedselection} gives the assertion for these primes.

\subsection{\texorpdfstring{$q=35$}{q = 35}}\label{sec:terminal-integer}
To prove Lemma~\ref{lem:terminal-small} we need the following sufficient condition.
\begin{lemma}\label{lem:weightedselection:part2}
Let $G$ be a finite abelian group, $k\ge1$, $t\in G$ and $\kappa\ge1$. For $i\in[k]$ let $f_i:S_i\to[0,1]$, where $S_i$ is a nonempty subset of $G$. Order $S_i=\{a_{i,1},\ldots,a_{i,n_i}\}$, with $n_i=|S_i|$, so that $f_i(a_{i,1})\ge\cdots\ge f_i(a_{i,n_i})$, and put $A_i(r)=\{a_{i,1},\ldots,a_{i,r}\}$ for $r\in[n_i]$. Suppose that random integers $J_i\in[|S_i|]$ satisfy $t\in A_1(J_1)+\cdots+A_k(J_k)$ with probability one.
Put $s_i=|\supp f_i|$ and $u_{i,r}=f_i(a_{i,r})$ for $1\le r\le s_i$. Put $F_i=\sum_{x\in S_i}f_i(x)$ and fix $c_*\in\R$. Suppose
\[
 \sum_{i=1}^{k}h_\kappa(F_i-c_*)>0.
\]
Suppose $J_i\le s_i$ with probability one and let $w_i$ be nonnegative random variables on the same probability space. If $B,\lambda_1,\ldots,\lambda_k\in\R$ satisfy
\begin{equation}\label{eq:terminalweights}
 \begin{gathered}
 \E(w_i\one_{J_i\ge r})\le\lambda_i(s_i-r+1)\quad(1\le r\le s_i),\\
 0<\min_{1\le i\le k}\lambda_i,\qquad\max_{1\le i\le k}\lambda_i\le\kappa\min_{1\le i\le k}\lambda_i,\qquad
 \sum_{i=1}^{k}\lambda_i(s_i-c_*)\le B,
 \end{gathered}
\end{equation}
then for some outcome there exist points $x_i\in A_i(J_i)$ with
\[
 \sum_{i=1}^{k}x_i=t,\qquad
 \sum_{i=1}^{k} w_i(1-f_i(x_i))<B.
\]
\end{lemma}
\begin{proof}
Put $d_{i,r}=1-u_{i,r}$ and $d_{i,0}=0$. By~\eqref{eq:terminalweights},
\begin{align*}
 \E\sum_{i=1}^k w_i d_{i,J_i}
 &=\sum_{i=1}^k \sum_{r=1}^{s_i}(d_{i,r}-d_{i,r-1})\E(w_i\one_{J_i\ge r})\\
 &\le\sum_{i=1}^k \lambda_i\sum_{r=1}^{s_i}(d_{i,r}-d_{i,r-1})(s_i-r+1)\\
 &=\sum_{i=1}^k \lambda_i(s_i-F_i)<\sum_{i=1}^k \lambda_i(s_i-c_*)\le B.
\end{align*}
For the strict inequality, put $\lambda_*=\min_{1\le i\le k}\lambda_i>0$. Since $1\le\lambda_i/\lambda_*\le\kappa$,
\[
 \sum_{i=1}^{k}\lambda_i(F_i-c_*)
 \ge\lambda_*\sum_{i=1}^{k} h_\kappa(F_i-c_*)>0.
\]

Choose an outcome with $\sum_{i=1}^k w_i d_{i,J_i}<B$ for which the covering condition holds. For a representation with $x_i\in A_i(J_i)$, we have $1-f_i(x_i)\le d_{i,J_i}$. The assertion follows since $w_i\ge0$.
\end{proof}
\begin{optimalnote}
For a fixed finite set of pairs of vectors $(r_1,\ldots,r_k)$ and $(w_1,\ldots,w_k)$, \eqref{eq:terminalweights} gives linear inequalities in their probabilities and the $\lambda_i$, since the ratio condition is $\lambda_i\le\kappa\lambda_j$ for all $i,j$. Fixing denominators gives the integer systems below.
\end{optimalnote}

Take $S=R_{35}^\times$, $n=6$ and $k=5$. For each $0\le s_1\le\cdots\le s_5\le6$ satisfying
\[
 \sum_{i=1}^5\min\{3(19s_i-84),5(19s_i-84)\}>0,
\]
we have $s_1\ge1$, since otherwise the sum is at most $-420+4\cdot90<0$. There are $27$ such tuples, each defining one system.
For each tuple take $D=180$, write $\boldsymbol r_e=(r_{e1},\ldots,r_{e5})$ and put
\[
 \mathcal E=\{e=(\boldsymbol r_e,I_e):\boldsymbol r_e\in\mathcal C_5(S),\
 r_{ei}\le s_i\ (1\le i\le5),\ I_e\in[1,5]\}.
\]
The variables $m_e\in\Z_{\ge0}$ $(e\in\mathcal E)$ and $L_i\in\Z$ $(i\in[5])$ satisfy
\begin{gather*}
 \sum_{e\in\mathcal E} m_e=D,\qquad 1\le L_i\le1500,\qquad 3L_i\le5L_j\quad(1\le i,j\le5),\\
 300\sum_{e\in\mathcal E} m_e(2+3\one_{I_e=i})\one_{r_{ei}\ge r}
 \le DL_i(s_i-r+1)\quad(1\le i\le5,\ 1\le r\le s_i),\\
 \sum_{i=1}^{5} L_i(19s_i-84)\le24000.
\end{gather*}
\begin{proof}[Proof of Lemma~\ref{lem:terminal-small}]
Put $n=|S|=6$, $c=14/19$ and $c_*=nc=84/19$. Put $s_i=|\supp f_i|$ and relabel the functions so that $s_1\le\cdots\le s_5$. Since $F_i=\sum_{x\in S}f_i(x)=n\beta_i\le s_i$,
\[
 \sum_{i=1}^5 \min\{3(19s_i-84),5(19s_i-84)\}
 =57\sum_{i=1}^5 h_{5/3}(s_i-c_*)\ge57n\sum_{i=1}^5 h_{5/3}(\beta_i-c)>0.
\]
For this tuple take a solution of the corresponding system. Choose $e\in\mathcal E$ with probability $m_e/D$. Put $I=I_e$, $J_i=r_{ei}$, $w_i=1+(3/2)\one_{i=I}$ and $\lambda_i=L_i/600$. Dividing the inequalities involving $\one_{r_{ei}\ge r}$ by $600D$ and the last inequality by $600\cdot19$ gives~\eqref{eq:terminalweights}, since $24000/(600\cdot19)=40/19$. Lemma~\ref{lem:weightedselection:part2} gives a representation with $d_i=1-f_i(x_i)$ and
\[
 \mathcal D(d_1,\ldots,d_5)\le\sum_{i=1}^5 d_i+\frac32d_I
 =\sum_{i=1}^5 w_i d_i<\frac{40}{19}.\qedhere
\]
\end{proof}

\subsection{An elementary proof of the truncation estimate}\label{sec:trim-integer}
\begin{proof}[Proof of Lemma~\ref{lem:weightedtrim}]
Take $\rho=27/14$ and $\Delta=1/1000$. Put $y=20/21$, so $1-y<\delta_0$. Relabel the sets and their densities by $0\le i\le4$ so that $\alpha_0=\max_{0\le i\le4}\alpha_i$. On changing to the root variable, put
\[
 F_i=\bigcup_{j\in E_i}\Bigl(\frac{j-1}{N},\frac{j}{N}\Bigr],\quad
 \lambda(F)=\int_F\frac{du}{2\sqrt u},\quad
 H_i=\{v\in[0,1]:v^2\in F_i\}.
\]
Then $|H_i|=\lambda(F_i)=\alpha_i$ and $|F_i|=\int_{H_i}2v\,dv$. For $0\le a\le b\le1$, every measurable $f:[a,b]\to[0,1]$ satisfies
\begin{equation}\label{eq:prefix-mass}
 \int_a^b 2v f(v)\,dv\ge (a+x)^2-a^2,\qquad x=\int_a^b f(v)\,dv.
\end{equation}
Indeed, for $g=\one_{[a,a+x]}$ we have $\int_a^b(f-g)=0$, and $(v-a-x)(f(v)-g(v))\ge0$ on $[a,b]$. Integrating gives $\int_a^b2v f(v)\,dv\ge\int_a^{a+x}2v\,dv$.

Choose $\varepsilon>0$ with $3\varepsilon<\delta_0+y-1$ and $8\varepsilon<\xi$. Put
\[
 (z_0,z_1,z_2,z_3,z_4)=(0,\frac{1}{2},\frac{3}{4},y,1).
\]
For $1\le i\le4$, $|H_i\cap[0,y]|\ge\delta_0+y-1>3\varepsilon$. Let $t_i$ be the first $j\in\{0,1,2\}$ with $|H_i\cap[z_j,z_{j+1}]|\ge\varepsilon$. Put
\[
 H'_i=H_i\cap[z_{t_i},1],\qquad
 g_t=\#\{i\in[4]:t_i=t\},\qquad
 \sum_{i=1}^4|H_i\setminus H'_i|\le8\varepsilon<\xi.
\]
Write $\mathcal J=\{(t,j):0\le t\le2,\ g_t>0,\ t\le j\le3\}$.
For each nonempty group put
\[
 x_{tj}=\frac{1}{g_t}\sum_{\substack{1\le i\le4\\t_i=t}}|H'_i\cap[z_j,z_{j+1}]|,
 \quad t\le j\le3,\qquad x_0=\alpha_0.
\]
Thus $5x_0/2+\sum_{(t,j)\in\mathcal J}g_t x_{tj}>\mathcal B(\boldsymbol\alpha)-\xi$, whence
\begin{equation}\label{eq:trim-mass}
 0\le x_0\le1,\quad 0\le x_{tj}\le z_{j+1}-z_j,\qquad
 5x_0+2\sum_{(t,j)\in\mathcal J}g_t x_{tj}>\frac{188}{21}.
\end{equation}

Put $\ell_0=1$, and for each $i\in[4]$ in group $t=t_i$, choose $\ell_i=z_{j+1}^2$ with $t\le j\le3$. Retain the squares of the points in $H_i'\cap[0,\sqrt{\ell_i}]$ for $i\in[4]$, and retain $F_0$. Let $n_{tj}$ count the sets in group $t$ with $\ell_i=z_{j+1}^2$, so $\sum_{j=t}^3n_{tj}=g_t$, and put
\[
 c_0=1,\qquad c_{tj}=\sum_{l=j}^3n_{tl},\qquad L_{\boldsymbol c}=1+\sum_{(t,j)\in\mathcal J}n_{tj}z_{j+1}^2.
\]

Suppose every assignment gives total Lebesgue measure at most $\max(\rho,L_{\boldsymbol c}-\rho)+\Delta$. For fixed counts permute the lengths uniformly within each group. Put $x_{ij}'=|H'_i\cap[z_j,z_{j+1}]|$. For each set in group $t$, its intersection with $[z_j,z_{j+1}]$ is retained with probability $c_{tj}/g_t$, so by~\eqref{eq:prefix-mass} and Jensen its expected contribution in group $t$ is at least
\[
 \frac{c_{tj}}{g_t}\sum_{i\in[4]:t_i=t}\bigl((z_j+x_{ij}')^2-z_j^2\bigr)
 \ge c_{tj}\bigl((z_j+x_{tj})^2-z_j^2\bigr).
\]
For the set $F_0$, \eqref{eq:prefix-mass} gives $|F_0|\ge x_0^2$. Hence for each choice of counts,
\begin{equation}\label{eq:trim-fail}
 x_0^2+\sum_{(t,j)\in\mathcal J}c_{tj}\bigl((z_j+x_{tj})^2-z_j^2\bigr)
 \le\max(\rho,L_{\boldsymbol c}-\rho)+\Delta.
\end{equation}
We show that~\eqref{eq:trim-mass} and~\eqref{eq:trim-fail} are incompatible. Put $H=188/21$.
By the upper bounds in~\eqref{eq:trim-mass},
\[
 5x_0+2\sum_{(t,j)\in\mathcal J}g_tx_{tj}
 \le5+2\sum_{t=0}^2g_t(1-z_t)
 =13-g_1-\frac{3}{2}g_2.
\]
Thus $2g_1+3g_2<170/21$, so $2g_1+3g_2\le8$. This leaves ten of the fifteen triples with $g_0+g_1+g_2=4$.

Put $\mathcal I=\{0\}\cup\mathcal J$. The hypotheses imply
\[
 0\le x_i\le u_i\quad(i\in\mathcal I),\qquad \sum_{i\in\mathcal I}w_ix_i\ge H,
\]
where
\[
 (a_0,u_0,w_0)=(0,1,5),\qquad
 (a_{tj},u_{tj},w_{tj})=(z_j,z_{j+1}-z_j,2g_t).
\]
Let $\mathcal C$ be the set of vectors $\boldsymbol c$ with coordinates $c_0$ and $c_{tj}$ for $(t,j)\in\mathcal J$, arising from the choices of the counts $n_{tj}$ in~\eqref{eq:trim-fail}. All vectors in the following calculation have coordinates indexed by $\mathcal I$ in the same order. For $\boldsymbol c\in\mathcal C$, put
\[
 Q_{\boldsymbol c}(\boldsymbol x)=\sum_{i\in\mathcal I}c_i(x_i^2+2a_ix_i),\qquad
 M_{\boldsymbol c}=\max\{\rho,L_{\boldsymbol c}-\rho\}+\Delta.
\]
Average $Q_{\boldsymbol c}(\boldsymbol x)\le M_{\boldsymbol c}$ over the permitted truncations with probabilities $\lambda_{\boldsymbol c}$ and put, for $i\in\mathcal I$,
\[
 b_i=\sum_{\boldsymbol c\in\mathcal C}\lambda_{\boldsymbol c}c_i,\qquad M=\sum_{\boldsymbol c\in\mathcal C}\lambda_{\boldsymbol c}M_{\boldsymbol c}.
\]
For any $\theta>0$, the weighted upper bound and $\sum_{i\in\mathcal I} w_ix_i\ge H$ give
\begin{align*}
 0&\ge\sum_{i\in\mathcal I} b_i(x_i^2+2a_ix_i)-M\\
 &\ge\theta H-M+\sum_{i\in\mathcal I}\bigl(b_i(x_i^2+2a_ix_i)-\theta w_ix_i\bigr)\\
 &\ge\theta H-M+\sum_{i\in\mathcal I}\bigl(b_i(v_i^2+2a_iv_i)-\theta w_iv_i\bigr)=:\mathcal R,
\end{align*}
where the minimum of the $i$th quadratic on $[0,u_i]$ occurs at
\begin{equation}\label{eq:trim-integer-box}
 v_i=\begin{cases}
 \min\{u_i,(\frac{\theta w_i}{2b_i}-a_i)_+\},&b_i>0,\\
 u_i,&b_i=0.
 \end{cases}
\end{equation}
It remains to make $\mathcal R>0$.

\Needspace{5\baselineskip}
In each truncation the $t$th list consists of the $g_t$ indices $j$ of the lengths $z_{j+1}^2$ in group $t$ ($0\le t\le2$), with $\varnothing$ for an empty group. For example, $1123$ denotes the list $(1,1,2,3)$. Give the two truncations probabilities $\lambda,1-\lambda$, taking only the first when a dash occurs. The last column follows from~\eqref{eq:trim-integer-box}.
\begin{center}
\small
\setlength{\tabcolsep}{4pt}
\renewcommand{\arraystretch}{1.35}
\begin{tabular}{@{}c cc c c c@{}}\toprule
$(g_0,g_1,g_2)$&First truncation&Second truncation&$\lambda$&$\theta$&$\mathcal R$\\\midrule
$(0,4,0)$&$(\varnothing;1123;\varnothing)$&--&$1$&$3/4$&$6243/7000$\\
$(1,1,2)$&$(1;1;23)$&--&$1$&$9/10$&$55591/110250$\\
$(1,2,1)$&$(1;13;2)$&--&$1$&$7/10$&$364303/882000$\\
$(1,3,0)$&$(1;123;\varnothing)$&--&$1$&$5/8$&$3244819/7056000$\\
$(2,0,2)$&$(02;\varnothing;22)$&$(11;\varnothing;23)$&$9/10$&$37/84$&$19/12250$\\
$(2,1,1)$&$(03;1;3)$&--&$1$&$9/20$&$59/1000$\\
$(2,2,0)$&$(03;13;\varnothing)$&--&$1$&$9/20$&$523/2000$\\
$(3,0,1)$&$(013;\varnothing;3)$&$(023;\varnothing;2)$&$2/3$&$2/5$&$41137/1323000$\\
$(3,1,0)$&$(013;3;\varnothing)$&$(033;1;\varnothing)$&$1/2$&$5/12$&$38123/252000$\\
$(4,0,0)$&$(0133;\varnothing;\varnothing)$&--&$1$&$2/5$&$8/2625$\\\bottomrule
\end{tabular}
\end{center}
For example, when $(g_0,g_1,g_2)=(2,0,2)$, use the order
\[
 0,\ (0,0),\ (0,1),\ (0,2),\ (0,3),\ (2,2),\ (2,3).
\]
The two truncations in the table give
\[
 \boldsymbol b=\Bigl(1,2,\frac{11}{10},\frac{9}{10},0,2,\frac{1}{10}\Bigr),\qquad
 \boldsymbol w=(5,4,4,4,4,4,4),\qquad M=\frac{36893}{18000}.
\]
By~\eqref{eq:trim-integer-box}, with $\theta=37/84$,
\[
 \boldsymbol v=\Bigl(1,\frac{37}{84},\frac{1}{4},\frac{17}{84},\frac{1}{21},0,\frac{1}{21}\Bigr).
\]
Substitution gives
\[
 \frac{37}{84}\frac{188}{21}-\frac{36893}{18000}
 +\sum_{i\in\mathcal I}\bigl(b_i(v_i^2+2a_iv_i)-\frac{37}{84}w_iv_i\bigr)
 =\frac{19}{12250}>0.
\]
The positive values of $\mathcal R$ contradict the assumed upper bound in each remaining case. Thus not every assignment can satisfy the assumed upper bound.

Take an assignment for which the total measure exceeds $\max(\rho,\sum_{i=0}^4 \ell_i-\rho)+\Delta$, with $\ell_0=1$. Its retained measures are each at least $\min(\delta_0^2,\varepsilon^2)$ by~\eqref{eq:prefix-mass} at $a=0$.

Put $L_i=\lceil N\ell_i\rceil$ and $E'_i=E_i\cap[L_i]$. Every cell $((j-1)/N,j/N]$ of $F_i$ meeting the retained interval in positive measure has $j\in E'_i$. Since $m=\rho N+O(1)$ and $\rho>1$,
\begin{align*}
 \min_{0\le i\le 4}|E'_i|&\ge N\min(\delta_0^2,\varepsilon^2),\\
 \sum_{i=0}^4 |E'_i|&>N\max\Bigl(\rho,\sum_{i=0}^4 \ell_i-\rho\Bigr)+\Delta N\\
 &\ge\max\Bigl(m,\sum_{i=0}^4 L_i-m,N\Bigr)+\frac12\Delta N
\end{align*}
for large $N$. Lemma~\ref{lem:unequal} gives
\[
 (\one_{E_0}*\cdots*\one_{E_4})(m)
 \ge(\one_{E'_0}*\cdots*\one_{E'_4})(m)\gg_{\delta_0,\xi}N^4.\qedhere
\]
\end{proof}

\section{Uniform restriction estimates}\label{sec:restriction}
\subsection{Fourth moments on square support}\label{app:restriction-proof-1}
\begin{lemma}\label{lem:common-square-fourth}
Fix integers $U\ge1$, $0\le b<U$ and $j\in\{0,1\}$. Fix $C>0$ and let $\nu\ge0$ be supported on
\[
 \{n\in[N]:Un+b=m^2,\ m\in\mathbb N\}
\]
and satisfy $\nu(n)\le C\sqrt{UN}(\log(2UN))^j$. For sufficiently large $N$ and any $|f|\le\nu$,
\begin{equation}\label{eq:common-square-fourth}
 \|\widehat f\|_{L^4(\T)}^4\ll_C N^3(\log(2N))^8.
\end{equation}
The lower bound on $N$ depends on $U$ and $C$; the implicit constant is independent of $U$ and $b$.
\end{lemma}
\begin{proof}[Proof of Lemma~\ref{lem:common-square-fourth}]
For $h\in\Z$ put $A(h)=\sum_{n\in\Z} f(n+h)\overline{f(n)}$.
For $h\ne0$, each nonzero term gives $(m_1-m_2)(m_1+m_2)=Uh$, hence at most $\tau(U)\tau(|h|)$ terms. For $h=0$ there are at most $\sqrt{U(N+1)}$. By the prime-power formula for the divisor functions, we have $\tau^2\le\tau_4$ by $(a+1)^2\le\binom{a+3}{3}$ on prime powers. Thus
\[
 \sum_{1\le h\le N}\tau(h)^2\le\sum_{a,b,c,d\ge1,\ abcd\le N}1
 \le N\sum_{1\le a,b,c\le N}(abc)^{-1}\ll N(\log(2N))^3.
\]
Plancherel now gives
\begin{align*}
 \|\widehat f\|_{L^4(\T)}^4&=\sum_{|h|<N}|A(h)|^2\\
 &\ll_C U^2N^3(\log(2UN))^{4j}\bigl(U+\tau(U)^2(\log(2N))^3\bigr).
\end{align*}
For fixed $U$ take $N$ so large that $U^2(U+\tau(U)^2)\le\log(2N)$. Then $\log(2UN)\le2\log(2N)$ and $4j+3+1\le8$, giving~\eqref{eq:common-square-fourth} uniformly in $U$.
\end{proof}

\subsection{Rational kernels and separated frequencies}\label{app:restriction-proof-2}
\begin{lemma}\label{lem:rational-kernel-capacity}
For integers $N,Q\ge2$ and $\theta\in\T$, define
\[
 F_N(\theta)=(1+N\|\theta\|_{\T})^{-2},\qquad
 G_Q(\theta)=\sum_{q=1}^{Q}\frac{1}{q}\sum_{a\bmod q}F_N(\theta-\frac{a}{q}).
\]
Suppose $\theta_1,\ldots,\theta_R\in\T$ are pairwise separated by at least $1/N$, and
\[
 \sum_{i,l=1}^{R}G_Q(\theta_i-\theta_l)\ge\eta R^2,\quad
 0<\eta\le1,\quad \frac{Q}{N}\le c\eta,
\]
where $c>0$ is a sufficiently small absolute constant. For integers $m\ge2$,
\begin{equation}\label{eq:rational-kernel-capacity}
 R\ll_m\eta^{-1-1/(m-1)}(1+\log(2Q))^{2^m/(m-1)}.
\end{equation}
\end{lemma}
\begin{proof}[Proof of Lemma~\ref{lem:rational-kernel-capacity}]
For $\theta\in\T$ let
\[
 \psi(\theta)=\Bigl|\frac{1}{N}\sum_{j=0}^{N-1}e(j\theta)\Bigr|^2,\qquad
 \sigma(\theta)=\sum_{i=1}^{R}\psi(\theta-\theta_i).
\]
Since $\psi\ll F_N$, by separation and $\int_{\T}\psi(\theta)\,d\theta=1/N$,
\[
 \|\sigma\|_{L^1(\T)}=\frac{R}{N},\quad \|\sigma\|_{L^\infty(\T)}\ll1,\quad \|\sigma\|_{L^2(\T)}^2\ll \frac{R}{N}.
\]
On the interval of radius $c_1/N$, $\psi\gg1$, hence $\psi*\psi^\vee\gg1/N$ on a smaller interval of the same scale. The values of $G_Q$ within that scale differ by at most an absolute factor. Integrate for each pair $(i,l)\in[R]^2$ and sum to get
\begin{align*}
 \eta R^2&\ll N^2\int_{\T}G_Q(\theta)(\sigma*\sigma^\vee)(\theta)\,d\theta\\
 &\ll N\sum_{|k|<N}d_Q(k)|\widehat\sigma(k)|^2,
 \qquad d_Q(k)=\sum_{\substack{1\le q\le Q\\q\mid k}}1.
\end{align*}
The Fourier transform of $\sigma*\sigma^\vee$ is $|\widehat\sigma|^2$, supported on $|k|<N$. Also
\[
 \widehat G_Q(k)=d_Q(k)\widehat F_N(k),\qquad
 |\widehat F_N(k)|\ll N^{-1}.
\]
The zero-frequency term $O(QR^2/N)$ is absorbed using $Q/N\le c\eta$. For nonzero frequencies, writing $[q_1,\ldots,q_m]$ for the least common multiple,
\begin{align*}
 \sum_{1\le k<N}d_Q(k)^m
 &\le N\sum_{1\le q_1,\ldots,q_m\le Q}\frac{1}{[q_1,\ldots,q_m]}\\
 &\le N\sum_{l=1}^{Q^m}\frac{\tau(l)^m}{l}
 \ll_m N(1+\log(2Q))^{2^m}.
\end{align*}
Indeed, for integers $a\ge0$ and $0\le a_i\le a$ $(1\le i\le m)$ put $S_j=\{i\in[m]:a_i\ge j\}$ for $1\le j\le a$. The multiplicities $n_S=\#\{j\in[1,a]:S_j=S\}$ determine $a_i=\sum_{S\subseteq[m]:i\in S}n_S$ and sum to $a$. Hence
\[
 (a+1)^m\le\binom{a+2^m-1}{2^m-1},\qquad
 \sum_{1\le l\le Q^m}\frac{\tau(l)^m}{l}
 \le\sum_{1\le l\le Q^m}\frac{\tau_{2^m}(l)}l
 \le\left(\sum_{1\le j\le Q^m}j^{-1}\right)^{2^m}.
\]
For $d_Q(k)\le L$ use Plancherel, and otherwise use $d_Q(k)\le L^{1-m}d_Q(k)^m$ and $|\widehat\sigma(k)|\le R/N$. Thus
\[
 \eta R^2\ll_m LR+R^2L^{1-m}(1+\log(2Q))^{2^m}.
\]
Take $L$ to be a sufficiently large multiple of $[\eta^{-1}(1+\log(2Q))^{2^m}]^{1/(m-1)}$ so that the second term is at most half the left-hand side. If $R>0$, dividing by $\eta R$ gives~\eqref{eq:rational-kernel-capacity}.
\end{proof}

\subsection{Restriction from square major arcs}\label{app:restriction-proof-3}
We combine Lemma~\ref{lem:rational-kernel-capacity} with Bourgain's large-spectrum argument~\cite{Bourgain1989}.
\begin{lemma}\label{lem:common-square-restriction}
Let $\nu\ge0$ be supported on $[N]$, with $\sum_{n=1}^{N}\nu(n)\ll N$, and suppose every $|f|\le\nu$ satisfies~\eqref{eq:common-square-fourth}. For each $A_0>0$ and $0<\delta<1/2$, assume that for all sufficiently large $N$ and each $\theta\in\T$, either $N^{-1}|\widehat\nu(\theta)|\ll_{A_0,\delta}(\log(2N))^{-A_0}$ or there is a reduced fraction $a/q$ such that
\begin{equation}\label{eq:common-square-arc}
 N^{-1}|\widehat\nu(\theta)|\ll_{A_0,\delta}
 q^{-1/2+\delta}(1+N\|\theta-\frac{a}{q}\|_{\T})^{-1}+(\log(2N))^{-A_0}.
\end{equation}
Assume that the mass, fourth-moment and arc bounds are uniform in the arithmetic modulus. Then for fixed $r>4$ and all sufficiently large $N$,
\[
 \sup_{|f|\le\nu}\|\widehat f\|_{L^r(\T)}\le C_rN^{1-1/r}.
\]
Here $C_r$ depends only on $r$ and the constants in the hypotheses. The threshold for $N$ also depends on the modulus.
\end{lemma}
\begin{proof}[Proof of Lemma~\ref{lem:common-square-restriction}]
For $u>0$ write $D(u)=|\{\theta\in\T:|\widehat f(\theta)|\ge uN\}|$ and $T=\log(2N)$. Take $0<\varepsilon<\min(1,r-4)$ for integrability, $B>16/\varepsilon$ and $A_0>2B+1$. For $u\le T^{-B}$ we have $T^8\le u^{-\varepsilon/2}$, whereas for $u>T^{-B}$ we have $T^{-A_0}=o(u^2)$. By Chebyshev and~\eqref{eq:common-square-fourth},
\[
 D(u)\ll N^{-1}u^{-4}T^8\ll N^{-1}u^{-4-\varepsilon}\qquad(0<u\le T^{-B}).
\]
Now let $T^{-B}<u\le1$ and take a maximal $1/N$-separated set $\{\theta_i\}_{i=1}^R$ in $\{|\widehat f|\ge uN\}$. If $R=0$ there is nothing to prove. Choose $z_i\in\mathbb C$ with $|z_i|=1$ so $z_i\widehat f(\theta_i)=|\widehat f(\theta_i)|$ and write $f=\nu g$, $|g|\le1$. Weighted Cauchy--Schwarz gives
\begin{align*}
 u^2N^2R^2&\le\left|\sum_{n=1}^{N} f(n)\sum_{i=1}^{R} z_ie(n\theta_i)\right|^2\\
 &\le\Bigl(\sum_{n=1}^{N}\nu(n)\Bigr)\sum_{n=1}^{N}\nu(n)\left|\sum_{i=1}^{R} z_ie(n\theta_i)\right|^2\\
 &\ll N\sum_{i,l=1}^{R}|\widehat\nu(\theta_i-\theta_l)|.
\end{align*}
To compare the major-arc bound with $G_Q$ and obtain an exponent less than $4+\varepsilon$, choose in order
\[
 2<\gamma<2+\frac{\varepsilon}{8},\qquad
 d=\frac12-\delta\ge\frac{1}{\gamma}\quad(\delta>0),\qquad L_0>\frac{2}{d}.
\]
For $Q=\max(2,\lceil C_*u^{-L_0}\rceil)$ the discarded terms satisfy
\[
 q^{-d}+T^{-A_0}\le C_*^{-d}u^{dL_0}+o(u^2)\qquad(q>Q).
\]
Taking $C_*$ sufficiently large and then $N$ sufficiently large, absorb their contribution and the minor-arc error into the left side. Put
\[
 H(\theta)=\max_{\substack{1\le q\le Q,\ 0\le a<q\\(a,q)=1}}
 q^{-1/2+\delta}(1+N\|\theta-\frac{a}{q}\|_{\T})^{-1}.
\]
Writing $\theta_{il}=\theta_i-\theta_l$, we have $\sum_{i,l=1}^RH(\theta_{il})\gg u^2R^2$. Since $\gamma d\ge1$ and $\gamma>2$, H\"older gives
\[
 \sum_{i,l=1}^RG_Q(\theta_{il})\ge\sum_{i,l=1}^RH(\theta_{il})^\gamma
 \ge R^{2-2\gamma}\Bigl(\sum_{i,l=1}^RH(\theta_{il})\Bigr)^\gamma
 \gg u^{2\gamma}R^2.
\]
In this range $Q/(Nu^{2\gamma})\ll(\log(2N))^{B(L_0+2\gamma)}/N=o(1)$. Thus Lemma~\ref{lem:rational-kernel-capacity} applies with $\eta$ a fixed small multiple of $u^{2\gamma}$, and
\begin{align*}
 R&\ll_{\gamma,m} u^{-2\gamma(1+1/(m-1))}\Bigl(1+\log\frac{2}{u}\Bigr)^{2^m/(m-1)}\\
 &\ll_\varepsilon u^{-4-\varepsilon}.
\end{align*}
Here $2\gamma(1+1/(m-1))<4+\varepsilon/2$ for sufficiently large $m$, leaving $u^{-\varepsilon/2}$ to absorb the logarithm. Maximality gives $D(u)\le2R/N$. Combining both ranges and using $\sum_{n=1}^N\nu(n)\le CN$, with $C\ge1$, we obtain
\[
 D(u)\ll_\varepsilon N^{-1}u^{-4-\varepsilon}\quad(0<u\le1),\qquad
 D(u)\le D(1)\one_{u\le C}\quad(u>1).
\]
Integration gives
\[
 \|\widehat f\|_{L^r(\T)}^r\ll_r N^{r-1}\left(1+\int_0^1u^{r-5-\varepsilon}\,du\right)\ll_r N^{r-1}.
\]
These choices depend only on $r$ and the constants in the hypotheses; only the lower bound on $N$ depends on the modulus.
\end{proof}

\subsection{Restriction for prime squares}\label{app:restriction-proof-4}
\begin{lemma}\label{lem:zhao-square-arcs}
For all sufficiently large fixed $w$, uniformly for $b\in R_W^\times$, the following hold.
\begin{enumerate}[label=(\arabic*),ref=\thetheorem(\arabic*),leftmargin=*,itemsep=3pt,topsep=3pt]
\item For $N$ sufficiently large in terms of $w$,
\[
 \|\widehat{\nu_{W,b}^{\PP}}-\widehat{\one_{[N]}}\|_{L^\infty(\T)}\ll w^{-1/4}N,
 \qquad \sum_{n=1}^N\nu_{W,b}^{\PP}(n)\ll N.
\]
\item For $A_0>0$, $0<\delta<1/2$ and $N$ sufficiently large in terms of $w,A_0,\delta$, every $\theta\in\T$ either satisfies
\[
 N^{-1}|\widehat{\nu_{W,b}^{\PP}}(\theta)|\ll_{A_0,\delta}(\log(2N))^{-A_0},
\]
or there is a reduced fraction $a/q$ such that
\[
 N^{-1}|\widehat{\nu_{W,b}^{\PP}}(\theta)|\ll_{A_0,\delta}
 q^{-1/2+\delta}(1+N\|\theta-a/q\|_{\T})^{-1}+(\log(2N))^{-A_0}.
\]
\end{enumerate}
The implicit constants are independent of $w$ and $b$.
\end{lemma}
\begin{proof}
For fixed nonintegral $w$, use the sieve parameter $\lfloor w\rfloor+1$ in~\cite{Zhao2025} and take $N$ large enough for the growth condition $w=O(\log\log\log N)$. The modulus $8\prod_{2<p<\lfloor w\rfloor+1}p$ then equals $W$. The nonempty fibres of squaring on $U_W$ have equal size $N_W(b)=\varphi(W)/V_W$, and
\[
 \frac{V_W}{W}\,2p\log p=\frac{\varphi(W)}{WN_W(b)}\,2p\log p.
\]
Thus the weights agree. With $\varepsilon=1/4$, the estimates in~\cite[(5) and Proposition~3.2]{Zhao2025} give (1) and, at zero frequency, $\sum_{n=1}^{N}\nu_{W,b}^{\PP}(n)\ll N$.

For fixed $A_0,\delta$ take $A$ sufficiently large in terms of $A_0$ in~\cite[Proposition~4.6]{Zhao2025}, with $2A\ge A_0$. Put $Q_0=(\log N)^A$. For $N>2Q_0^2$, the major arcs are the intervals $\theta=a/q+\beta$ with $(a,q)=1$, $1\le q\le Q_0$ and $|\beta|\le Q_0/(qN)$, taken modulo one; the minor arcs are their complement in $\T$. On a major arc combine the bound in~\cite[Corollary~4.3]{Zhao2025} with
\[
 q^{1/2+\delta/2}\frac{\varphi(W)}{\varphi(Wq)}
 \le\frac{q^{1/2+\delta/2}}{\varphi(q)}\ll_\delta q^{-1/2+\delta}.
\]
Then~\cite[Proposition~4.1]{Zhao2025} gives
\[
 N^{-1}|\widehat{\nu_{W,b}^{\PP}}\Bigl(\frac{a}{q}+\beta\Bigr)|\ll_{A,\delta}
 q^{-1/2+\delta}(1+N|\beta|)^{-1}+(\log N)^{-2A},
\]
while the minor arcs satisfy
\[
 N^{-1}|\widehat{\nu_{W,b}^{\PP}}|\ll_{A_0}(\log N)^{-A_0}.
\]
These estimates give (2): on the major arcs take the indicated reduced fraction, and on the minor arcs use the second bound. For fixed $W$ the size conditions in~\cite[Lemma~4.5 and Proposition~4.6]{Zhao2025} hold for large $N$, since $W=(\log N)^{o(1)}$. The implied constants are uniform in $W$ and $b$.
\end{proof}

\begin{proof}[Proof of Proposition~\ref{prop:prime-square-restriction}]
Lemma~\ref{lem:zhao-square-arcs} gives the discrepancy, mass and arc estimates. Apply Lemma~\ref{lem:common-square-fourth} with $U=W$, $j=1$, since $V_W/W\le1$. Lemma~\ref{lem:common-square-restriction} now applies, in particular with $r=5$.
\end{proof}

\subsection{Restriction for ordinary squares}\label{app:restriction-proof-5}
\begin{lemma}\label{lem:weyl-quadratic}
Let $U,q\ge1$ be integers, $z,a\in\Z$, $(a,q)=1$, $\theta\in\R$ with $\|q\theta\|_{\T}=|q\theta-a|$, and $Y\ge1$. Put
\[
 S(Y)=\sum_{0\le j\le Y}e(\theta(Uj^2+2zj)).
\]
Then
\[
 \begin{aligned}
 |S(Y)|^2\ll Y^2\log(2Y)\bigg(&Y^{-1}+U\|q\theta\|_{\T}+qY^{-2}\\
 &+\min\{\frac{U}{q},(Y^2\|q\theta\|_{\T})^{-1}\}\bigg),
 \end{aligned}
\]
where a vanishing denominator gives $+\infty$.
\end{lemma}
This is the Weyl differencing bound in the proof of Browning and Prendiville~\cite[Lemma~5.4, following (5.2)]{BrowningPrendiville}.

\begin{proof}[Proof of Proposition~\ref{lem:deep-restriction}]
For $(a,q)=1$ define the normalized complete exponential sum
\[
 C_{U,b}(a,q):=\frac{1}{N_U(b)q}\sum_{v\bmod q}N_{Uq}(b+Uv)e\Bigl(\frac{av}{q}\Bigr).
\]
This is the average of $e(a(m^2-b)/(Uq))$ over $m\bmod Uq$ with $m^2\equiv b\pmod U$, obtained by grouping the roots according to $(m^2-b)/U\bmod q$. Factor $q=q_0q_1$, with every prime divisor of $q_0$ dividing $U$ and $(q_1,U)=1$. By the Chinese remainder theorem and~\eqref{eq:root-flat-lift} ($s=0$, $8\mid U$),
\[
 N_{Uq}(b+Uv)=N_U(b)N_{q_1}(b+Uv).
\]
If $q_0>1$, the right side depends only on $v\bmod q_1$. The primitive additive character sums to zero on each fibre modulo $q_1$. If $q_0=1$, then $q$ is odd. For $(c,q)=1$, the invertible substitution $(x,y)\mapsto(u,v)=(x-y,x+y)$ and orthogonality give
\[
 \left|\sum_{x\bmod q}e\Bigl(\frac{cx^2}{q}\Bigr)\right|^2
 =\sum_{u,v\bmod q}e\Bigl(\frac{cuv}{q}\Bigr)=q.
\]
Writing $\bar U U\equiv1\pmod q$, change variables and apply the last identity to get
\[
 C_{U,b}(a,q)=\frac{e\left(-\frac{a\bar U b}{q}\right)}{q}\sum_{m\bmod q}e\left(\frac{a\bar U m^2}{q}\right).
\]
Consequently
\begin{equation}\label{eq:complete-bound}
 C_{U,b}(a,q)=0\quad((q,U)>1),\qquad
 |C_{U,b}(a,q)|=q^{-1/2}\quad((q,U)=1).
\end{equation}
In particular $C_{U,b}(0,1)=1$, and a nonzero nontrivial major-arc coefficient requires $q>w$.

Set $I(\beta)=\int_0^N e(\beta t)\,dt$. Split each root class $m=z+Ur$ according to $r\bmod q$. On each progression the rational phase is constant, and the integral for the remaining factor is
\[
 \frac1{Uq}\int_{\sqrt b}^{\sqrt{UN+b}}
 \frac{2x}{N_U(b)}e\Bigl(\frac{\beta(x^2-b)}{U}\Bigr)\,dx
 =\frac{I(\beta)}{qN_U(b)}.
\]
The supremum and total variation of the integrand are $\ll\sqrt{UN}(1+N|\beta|)/N_U(b)$. Summing the progression errors over $qN_U(b)$ classes gives
\begin{equation}\label{eq:major-arc}
 \widehat{\nu_{U,b}}\Bigl(\frac{a}{q}+\beta\Bigr)=C_{U,b}(a,q)I(\beta)
 +O\!\left(q\sqrt{UN}(1+N|\beta|)+Uq\right).
\end{equation}
The constant is absolute.

Take $\tau=1/100$, so $1/2+3\tau<1$, and $N$ large enough that $U\le N^{\tau/4}$. On the major arcs $q\le N^\tau$, $|\beta|\le N^{-1+\tau}$, the error in~\eqref{eq:major-arc} is $O(N^{1/2+3\tau})$. By~\eqref{eq:complete-bound} and $|I(\beta)|\ll N/(1+N|\beta|)$,
\[
 |\widehat{\nu_{U,b}}\Bigl(\frac{a}{q}+\beta\Bigr)|\ll
 \frac{N}{\sqrt q(1+N|\beta|)}+N^{1/2+3\tau}.
\]
For the minor arcs, put $X_0=\sqrt{U(N+1)}$. Split into the root classes $m=z+Uj$ with $0\le z<U$ and sum by parts to remove the weight. Summing over the $N_U(b)$ classes gives
\[
 |\widehat{\nu_{U,b}}(\theta)|\ll X_0\max_{\substack{0\le z<U\\z^2\equiv b\,(U)}}\sup_{1\le Y\le X_0/U+1}
 \left|\sum_{0\le j\le Y}e(\theta(Uj^2+2zj))\right|.
\]
For a reduced fraction $a/q$ with $\|q\theta\|_{\T}=|q\theta-a|$, the right-hand side of the estimate in Lemma~\ref{lem:weyl-quadratic} is nondecreasing in $Y$, so we may evaluate it at $X_0/U+1\asymp\sqrt{N/U}$. Thus
\begin{equation}\label{eq:weyl}
 |\widehat{\nu_{U,b}}(\theta)|\ll N\left[U\log N\left((UN)^{-1/2}+\|q\theta\|_{\T}
 +\frac{q}{N}+\min\left\{q^{-1},\frac{1}{N\|q\theta\|_{\T}}\right\}
 \right)\right]^{1/2}.
\end{equation}
Dirichlet approximation and exclusion of the major arcs give a reduced fraction with
\[
 q\le N^\tau,\qquad qN^{-1+\tau}<\|q\theta\|_{\T}\ll N^{-\tau},
 \qquad (N\|q\theta\|_{\T})^{-1}<q^{-1}N^{-\tau}.
\]
Thus the parentheses in~\eqref{eq:weyl} are $O(N^{-\tau})$. Since $U\le N^{\tau/4}$,
\[
 |\widehat{\nu_{U,b}}(\theta)|\ll N^{1-3\tau/8}(\log N)^{1/2}
 \ll N^{1-\tau/4}.
\]
On minor arcs the geometric series also gives
$|\widehat{\one_{[N]}}(\theta)|\ll q\|q\theta\|_{\T}^{-1}\ll N^{1-\tau}$.
On major arcs,
\[
 \widehat{\one_{[N]}}\Bigl(\frac{a}{q}+\beta\Bigr)=O(N^{2\tau})\quad(q>1),
 \qquad \widehat{\one_{[N]}}(\beta)=I(\beta)+O(1).
\]
For $q=1$ the main integrals cancel. For $q>1$, \eqref{eq:complete-bound} gives $|C_{U,b}(a,q)I(\beta)|\le Nw^{-1/2}$, since a nonzero coefficient requires $q>w$. This gives~\eqref{eq:deep-pseudorandom} with the $o_U(N)$ errors above.

The arc $q=1$ at $\beta=0$ gives the mass bound. The pointwise bound $\nu_{U,b}\le2\sqrt{U(N+1)}$ permits Lemma~\ref{lem:common-square-fourth} with $j=0$. The normalized arc errors are bounded by negative powers of $N$, and hence satisfy~\eqref{eq:common-square-arc} for every fixed $A_0,\delta$. Apply Lemma~\ref{lem:common-square-restriction}, taking $r=5$ for the fifth-moment bound.
\end{proof}

\end{document}